\documentclass[10pt,english]{amsart}
\usepackage{graphicx} 

\usepackage[
  a4paper,
  top    = 3cm,
  bottom = 3cm,
  left   = 2.75cm,
  right  = 2.75cm,
  headheight = 14pt
]{geometry}

\usepackage[english]{babel}
\usepackage{microtype}
\usepackage{amsmath}
\usepackage{amssymb}
\usepackage{amsthm}
\usepackage{graphicx}
\usepackage{lmodern} 
\usepackage{tikz-cd}
\tikzcdset{scale cd/.style={every label/.append style={scale=#1},
    cells={nodes={scale=#1}}}}
\usepackage{adjustbox}
\usepackage{enumerate}
\usepackage{mathpazo} 
\usepackage{mathtools}
\usepackage{mathrsfs}
\title{$p$-adic higher Green functions and heights on Shimura curves}
\author{Paolo Bordignon, Hazem Hassan}
\date{December 2026}

\email{p.bordignon@math.leidenuniv.nl}
\email{hazem.hassan@iwr.uni-heidelberg.de}

\newtheorem{theo}{Theorem}[section]
\newtheorem*{theo*}{Theorem}
\newtheorem{lemm}[theo]{Lemma}
\newtheorem{defi}[theo]{Definition}
\newtheorem{prop}[theo]{Proposition}
\newtheorem{rema}[theo]{Remark}
\newtheorem{coro}[theo]{Corollary}
\newtheorem{hypo}[theo]{Hypothesis}
\newtheorem{mainthm}{Theorem}
\newtheorem{exam}[theo]{Example}

\newcommand{\Hdr}{H^1_{\mathrm{dR}}}
\newcommand{\Het}{H^1_{\mathrm{\acute{e}t}}}
\newcommand{\Hst}{H^1_{\mathrm{st}}}
\newcommand{\End}{\mathrm{End}}
\newcommand{\Sym}{\mathrm{Sym}}
\newcommand{\ZZ}{\mathbb{Z}}
\newcommand{\QQ}{\mathbb{Q}}
\newcommand{\Qp}{\mathbb{Q}_p}
\newcommand{\Cp}{\mathbb{C}_p}
\newcommand{\Gal}{\mathrm{Gal}}
\newcommand{\coker}{\mathrm{coker}}
\newcommand{\Fil}{\mathrm{Fil}}

\usepackage[dvipsnames]{xcolor}

\usepackage[
  colorlinks = true,
  linkcolor  = black,
  citecolor  = black,
  urlcolor   = black,
  bookmarks  = true,
  pdfusetitle
  ]{hyperref}
\usepackage[nameinlink, capitalize]{cleveref}

\numberwithin{equation}{subsection}

\begin{document}

\begin{abstract}
In this article, we apply the Cerednik--Drinfeld uniformization of Shimura curves to give an explicit description of the $p$-adic height of Heegner cycles. We define a $p$-adic higher Green's function on the $p$-adic upper half-plane as an explicit infinite sum of Legendre functions of the second kind and show that it computes the local contributions above $p$. As a corollary, we prove a Gross--Kohnen--Zagier type result that the averaged values of $p$-adic higher Green's functions at the Galois orbit of a pair of CM-points are proportional to the logarithm of a rational number.
\end{abstract}

\maketitle


\tableofcontents

\section{Introduction}\label{Sec_0Introduction}

In \cite{GZ86} and \cite{GrossKohnenZagier1987}, Gross, Kohnen and Zagier relate the heights of Heegner points on modular curves to derivatives of $L$-series and coefficients of modular forms. Their result is highly influential in the study of the arithmetic of elliptic curves and of imaginary quadratic fields, and has inspired numerous generalizations, including the extension to Heegner cycles \cite{Nekovar1995,ZhangHeight97}, which are higher-dimensional analogues of Heegner divisors. The archimedean contribution of the height is computed using special analytic functions. Let $k\geq 4$ be an even integer, and let $\Gamma\subseteq \mathrm{SL}_2(\mathbb{Z})$ be a congruence subgroup. The \emph{higher Green function} of weight $k$ is the $\Gamma$-invariant function on $\mathcal{H}\times\mathcal{H}$ given by
\begin{equation}\label{eq: analytic higher green functions}
    \mathcal{G}_{k/2}^{(\infty)}(z,w)=\sum_{\gamma\in \Gamma}Q^{(\infty)}_{k/2-1}\left(1+\frac{|\gamma z-w|^2}{2\mathrm{Im}(\gamma z)\mathrm{Im}(w)}\right),
\end{equation}
where $Q^{(\infty)}_{k/2-1}$ is the \emph{Legendre function of the second kind}, a solution of Legendre's differential equation. These latter functions have the form \begin{equation} Q_m^{(\infty)}(x) = \frac{1}{2}\mathcal{P}_m(x) \log\left(\frac{x+1}{x-1}\right) + W_{m-1}(x),\end{equation} where $P_m$ is a polynomial of degree $m$ and $W_{m-1}$ is a polynomial of degree $m-1$ (see Appendix \ref{appendix: Legendre functions}). For example, \begin{equation}Q_{0}^{(\infty)}(x) = \frac{1}{2}\log\left(\frac{x+1}{x-1} \right), \quad Q_{1}^{(\infty)}(x) = \frac{x}{2}\log\left(\frac{x+1}{x-1} \right) -1. \end{equation}

Gross, Kohnen, and Zagier made the following conjecture. For a Hecke operator $T$ that annihilates cusp forms of weight $k$, the value of $T\cdot\mathcal{G}_{k/2}(z_1,z_2)$ at a pair of CM points is proportional to a logarithm of an algebraic number. This conjecture has been proved in \cite{Yingkunalgebraicity23, Bruinier_Li_Yang_2025} using the theory of Borcherds' lifts and harmonic Maa\ss{} forms. This proof was preceded by several developments regarding this conjecture \cite{ZhangHeight97, Mellit2008HigherGF,viazovska2011cmvalueshighergreens,BruinierStephan21}. More recently, Brown and Fonseca \cite{brown2025singlevaluedperiodsmeromorphicmodular} gave an interpretation of higher Green functions as single-valued periods of motives associated with modular curves; therefore, their interpretation gives a proof of the algebraicity conjecture that is conditional on the standard conjectures on algebraic cycles.

In this paper, we study the $p$-adic heights of Heegner cycles on Shimura curves that admit a $p$-adic uniformization $\Gamma \backslash \mathcal{H}_p$, where $\mathcal{H}_p = \mathbb{P}^1(\mathbb{C}_p) - \mathbb{P}^1(\mathbb{Q}_p)$ is the Drinfeld upper half-plane and $\Gamma\subset \mathrm{GL}_2(\QQ_p)$ is a suitable arithmetic subgroup. Define the \emph{higher $p$-adic Green function}, for $z,w\in \mathbb{Q}_{p^2}\setminus\QQ_p$, by
\begin{equation}
    \mathcal{G}_{k/2}^{(p)}(z,w) =-2 \sum_{\gamma \in \Gamma}Q_{k/2-1}^{(p)}\left(1 - 2 \frac{(\gamma z-w)(\gamma \overline{z}-\overline{w})}{(\gamma z-\gamma \overline{z})(w-\overline{w})} \right),
\end{equation}
where  
\begin{equation}
    Q^{(p)}_m(x)\;=\; \frac{1}{2}\mathcal P_m(x)\,\log_p\!\left(\frac{x+1}{x-1}\right)+W_{m-1}(x).
\end{equation} 

The results of this paper can be summarized as follows:
\begin{enumerate}
    \item we provide an explicit formula for the  local $p$-adic height of Heegner cycles, and prove that it coincides with the value of $\mathcal{G}_{k/2}^{(p)}(z,w)$ at CM points in $\mathcal{H}_p.$ This is directly analogous to the results of Zhang and Brown--Fonseca \cite{ZhangHeight97,brown2025singlevaluedperiodsmeromorphicmodular}.
    \item we prove that certain averaged sums of higher $p$-adic Green functions evaluated on a Galois orbit of a pair of CM points are proportional to the logarithm of a rational number.
\end{enumerate}

 Specifically, fix a prime $p$ and a positive even integer $k$. Let $N=pN^{-}N^{+}$, where $N^{-}$ is squarefree with an odd number of prime divisors, and $p$, $N^{-}$, $N^+$ are pairwise coprime. Let $B/\mathbb{Q}$ be a definite quaternion algebra of discriminant $N^{-}$. Let $R$ be an Eichler $\mathbb{Z}[1/p]$-order of level $N^{+}$ in $B$, and let $\Gamma\subset R^{\times}$ be the subgroup of units of norm 1. Fix an embedding of $B$ into $M_2(\mathbb{Q}_p)$. Let $z_0,w_0\in \mathcal{H}_p$ be CM points, i.e. points which are fixed by embeddings \begin{equation}\psi_1\in \mathrm{emb}(\mathcal{O}_{K_1}, R), \text{ and } \psi_{2}\in \mathrm{emb}(\mathcal{O}_{K_2},R),\end{equation} for $K_1,K_2$ imaginary quadratic fields with coprime discriminants satisfying the Heegner hypothesis, with Hilbert class fields $H_1, H_2,$ respectively.
 Let $\pi\in R$ be an element of reduced norm $p$ that normalizes $\Gamma$ in $R^{\times}.$
\begin{mainthm}\label{theorem: A}
    Let $T$ be a combination of Hecke operators annihilating the space of newforms $S_{k}(\Gamma_0(N))^{pN^{-}-new}$. Let $z_0,w_0\in \mathcal{H}_p$ be the CM points corresponding to the optimal embeddings $\psi_i$ as above. Then 
    \begin{equation}
       \sum_{\sigma,\tau}\left[T\cdot\mathcal{G}_{k/2}({}^\sigma z_0,{}^\tau w_0)-T\cdot \mathcal{G}_{k/2}({}^\sigma z_0,\pi({}^\tau w_0))\right]=C(D_{K_1}D_{K_2})^{(k-2)/4}\log_p(\alpha_T),
    \end{equation}
    where the sum runs over $\sigma\in\Gal(H_1/K_1)$, $\tau\in\Gal(H_2/K_2)$, $C$ is a rational number and $\alpha_T\in \mathbb{Q}^\times$.
\end{mainthm}
In the archimedean setting, the analogous result is proved by Gross, Kohnen and Zagier; see the discussion following \cite[Theorem 2]{GrossKohnenZagier1987}.

\subsection*{Setting} Let $p$ be a prime and fix an even non-negative integer $n=2m=k-2$. Throughout the paper we fix an algebraic closure $\mathbb{Q}\subset\overline{\mathbb{Q}}$ and an embedding $i_v:\overline{\mathbb{Q}}\hookrightarrow\mathbb{C}_p$. We fix the Iwasawa branch of the $p$-adic logarithm, with $\log_p(p)=0$; for every finite extension $F/\mathbb{Q}_p$ we have
\begin{equation}
    \log_v=\log_p\circ N_{F/\mathbb{Q}_p}.
\end{equation} 

Let $N=pN^{-}N^{+}$, where $N^{-}$ is squarefree with an odd number of prime divisors, and $p$, $N^{-}$, $N^+$ are pairwise coprime. Then let $X$ be the Shimura curve attached to an Eichler order $\mathcal{R}$ of level $N^+$ in the indefinite quaternion algebra $\mathcal{B}$ of discriminant $pN^-$. This curve is the coarse moduli space of fake elliptic curves with an action of $\mathcal{B}$ and extra level structure at $N^+$. By the work of \v{C}erednik--Drinfeld \cite{Boutot1991UniformisationPD}, the rigid analytic space attached to $X$ admits a $p$-adic uniformization $X^{\mathrm{an}}=\Gamma\backslash \mathcal{H}_p$ over $\QQ_{p^2}$ for the group $\Gamma$ described above.

In order to work with representable problems, we will consider a finite cover of $X$ with Galois group $G$, obtaining a fine moduli space $X_M$. We consider the Chow motive $\mathcal{M}_n$ over $X_M$ cut out from $\mathcal{A}^m$, the $m$-fold fiber product of the universal QM abelian surface over $X_M$. Out of this object we can consider its $p$-adic realization and its corresponding filtered $(\varphi,N)$-module given by the étale cohomology of a lisse $p$-adic sheaf $\mathbb{L}_n$ and the Hyodo--Kato cohomology of the $F$-isocrystal $\mathcal{V}_n$
\begin{equation}\label{eq: V DstV introduction}
    V=H^1_{\mathrm{\acute{e}t}}(X_M\otimes\overline{\mathbb Q},\mathbb L_n(m+1))^G,\qquad D_{\mathrm{st}}(V)= H^1_{\mathrm{dR}}(X,\mathcal{V}_n)[-m-1].
\end{equation}
The detailed study of these objects is contained in the work of Iovita--Spie\ss{} \cite{IovitaSpiess}.

We will consider $K_1,K_2$ imaginary quadratic fields with discriminants $D_{K_i}$ satisfying the \emph{Heegner hypothesis}:
 \begin{itemize}
        \item $(D_{K_i},N)=1$,
        \item all prime divisors of $N^-p$ are \emph{inert} in $K_i$,
        \item all prime divisors of $N^+$ are \emph{split} in $K_i$.
    \end{itemize}
Fix an inclusion of $H=H_1H_2\xhookrightarrow{v} \QQ_{p^2}$. An optimal embedding $\psi_i:\mathcal{O}_{K_i}\hookrightarrow R$ gives a pair of CM points $P_{i},P_{\bar{i}}\in X(H_i)$. To such an embedding $\psi_i$ there is an associated Heegner cycle (see Section \ref{Sec_Heegner_cycles})
\begin{equation}
y_{P_i}^{(n)}\in \mathrm{CH}^{m+1}((\mathcal{M}_n)_{H_i}).    
\end{equation}
The Abel--Jacobi images of $y_{P_i}^{(n)}$ define extensions of $\QQ_p$ by the $p$-adic Galois representation $V$, and hence classes in the Bloch--Kato Selmer groups $e_i\in H^1_f(H_i,V)$.
\subsection*{$p$-adic heights}
Neková\v{r} \cite{nekovavr1993p} developed a theory of $p$-adic heights to pair elements in Galois cohomology
\begin{equation}
    h:H^1_{f}(H,V)\times H^1_{f}(H,V^\vee(1))\rightarrow \QQ_p
\end{equation}
where $H/\QQ$ is a number field and $V$ is the $p$-adic Galois representation \eqref{eq: V DstV introduction}. This function depends on the choice of an idele character $l:\mathbb{A}_H^\times/H^\times\rightarrow \QQ_p$ and a suitable subspace of the filtered module $\mathrm{DR}(V_v)$ for every place $v|p$. For \begin{equation}
 e_1, e_2\in H_f^1(H,V)\cong \mathrm{Ext}^1_{\underline{\mathrm{Rep}}_{\mathrm{st}}(\Gal(\overline{H}/H))}(\QQ_p,V),  
\end{equation}which arise from the Abel--Jacobi image of \begin{equation}Q_i\in \left(\bigoplus_{z\in D_i} (\mathbb{L}_n(m))_z\right)^{\Gal(\overline{H}/H)}\end{equation} for divisors $D_1,D_2$ on $X$ defined over $H$  (see Section \ref{Subsec_biextensions}), we fix the biextension $E$ of $H^1_{\mathrm{\acute{e}t}}(X_M\otimes\overline{\mathbb Q},\mathbb L_n)^G$ by $e_1,e_2,$ which arises naturally from $H^1_{\mathrm{\acute{e}t}}((X_M-|D_1|)\otimes\overline{\mathbb Q},|D_2|,\mathbb L_n)^G$. The global height decomposes as a sum of local components over the finite places
\begin{equation}
    h(e_1,e_2^{\vee}(1))=\sum_{v<\infty}h(e_1,e_2^{\vee}(1))_{E,v}.
\end{equation}

Coleman and Gross \cite{ColemanGross1989} developed a theory of $p$-adic heights of divisors on curves using $p$-adic integration of normalized differentials of the third kind.  Besser proved that the Coleman--Gross and Nekov\'a\v{r} constructions agree for smooth curves \cite{Besser2004}; his later work extends this comparison to semistable reduction by means of Vologodsky integration \cite{BESSER2022273}. The advantage is that Coleman--Gross heights are more explicit than those of Nekov\'a\v{r}. 

In order to find an explicit form for Nekov\'a\v{r}'s $p$-adic height for divisor classes, we extend Besser's result realizing the height as $p$-adic integrals of differentials, \`a la Coleman--Gross, but with coefficients in the local system $\mathcal{V}_n$. Given a divisor $D$ on $X$ and residue data \begin{equation}
    Q\in \bigoplus_{z\in D}\left( \Fil^m\mathcal{V}_n\right)_z,
\end{equation} we define a \emph{Coleman--Gross} differential for $Q$ to be the unique class satisfying
\begin{equation}
    \Psi_{Q}\in\mathrm{Fil}^{m+1}H^1_{\mathrm{dR}}(X-D,\mathcal{V}_n),\quad \mathrm{Res}(\Psi_{Q})=Q,\text{ and }N(\Psi_Q)=0.
\end{equation}
\begin{mainthm}[Local height formula]
    Let $e_1,e_2\in H^1_f(H_v,V)$ be two extensions coming from the global classes above. Assume that $D_2$ reduces to a single vertex of $\Gamma\backslash\mathcal{T}_p$, and $\sum_{x\in D_2}Q_x/\#\Gamma_x=0$. Then 
    \begin{equation}
        h(e_1,e_2^{\vee}(1))_{E,v}=\mathrm{Tr}_{H_v/\Qp}\left(\int_{D_2}(\Psi_{Q_1},Q_2)dz\right)=\mathrm{Tr}_{H_v/\Qp}\left(\sum_{x\in D_2}\frac{(F_{\Psi_{Q_1}}(x),Q_{2,x})_{\Gamma}}{\#\Gamma_x}\right)
    \end{equation}
    where $F_{\Psi_{Q_1}}$ is any Coleman primitive of $\Psi_{Q_1}$ and $(\,,\,)_{\Gamma}$ is the pairing on $\mathcal{V}_n$. These hypotheses hold for the extensions induced by the Heegner cycles $y_{P_i}^{(n)}$.
\end{mainthm}

For $w,\overline{w}\in \mathcal{H}_p$ fixed by the optimal embedding $\psi_2$, the Coleman--Gross differential is a multiple of 
\begin{equation}
     \left(\sum_{\gamma \in \Gamma} \frac{1}{j(\gamma, z)^{2m+2}}\cdot \frac{(w-\overline{w})^{m+1}}{(\gamma z-w)^{m+1}(\gamma z-\overline{w})^{m+1}}\right) (X-zY)^n\; dz.
\end{equation}
This differential is the $p$-adic analytic analogue of the classical weight $k$ meromorphic Poincaré series whose periods are related to higher Green functions in  \cite{Mellit2008HigherGF,Bringmann_2019, brown2025singlevaluedperiodsmeromorphicmodular}. 

The following result provides the $p$-adic avatar of the results of \cite{ZhangHeight97,brown2025singlevaluedperiodsmeromorphicmodular}.

\begin{mainthm}[Higher Green function and $p$-adic heights]
    Let $z,\overline{z}$ and $w,\overline{w}$ be the fixed points in $\mathcal{H}_p$ of the optimal embeddings $\psi_i:K_i\hookrightarrow R$. Then the local height of the Heegner extensions $e_i$ is computed by
    \begin{equation}
        h(e_1,e_2^{\vee}(1))_{E,v}=\frac{(-1)^{m}\,2^{n+1}\,(D_{K_1}D_{K_2})^{m/2}}{\binom{n}{m}\,\#\Gamma_z\,\#\Gamma_w}\;\mathcal G_{k/2}^{(p)}(z,w).
    \end{equation}
\end{mainthm}
 Finally, Theorem \ref{theorem: A} follows from the explicit description of the height of Heegner cycles in terms of higher Green functions. The Hecke operator considered annihilates the global height; therefore the sum of local heights above $p$ is expressed in terms of local intersection multiplicities at places away from $p$. The twist by the Atkin--Lehner involution $\omega_p$ comes from the failure of the \v{C}erednik--Drinfeld uniformization to descend to $\QQ_p$.

\subsection*{Relation with previous work}

{ The $p$-adic heights of Heegner points and cycles have been studied in \cite{PerrinRiou1987,Nekovar1995,Shnidman2016,Disegni2017,Disegni2023}. In these, the height of Heegner cycles is related to values of $p$-adic L-functions of automorphic representations that are ordinary at $p$, and (apart from \cite{Disegni2023}) assume that $p$ is split in the CM-field. In \cite{BuyukbodukNeamti}, the ordinary condition is removed. In the setting of this paper, higher weight modular forms on Shimura curves are new at $p$ and therefore not ordinary. Further, the Heegner cycles we consider are associated to imaginary quadratic fields where $p$ is inert. The aim here is not to relate the heights to values of a $p$-adic $L$-function, but rather to give an explicit description of the heights in terms of higher Green's functions. As far as we are aware, this is the first such explicit description. }

{In \cite{IovitaSpiess, BDIS-TeitelbaumConjecture}, $p$-adic integration on $\mathcal{H}_p$ and the \v{C}erednik--Drinfeld uniformization are used to relate the value of the Abel--Jacobi images of Heegner cycles at an eigenform to values of $p$-adic $L$-functions. The technical heart of this paper relies on the description of the $p$-adic representations and their associated $(\phi,N)$-modules given in \cite{IovitaSpiess}. This paper follows closely the structure of loc. cit. with the main difference being that we pair two classes of Abel--Jacobi images of distinct Heegner cycles as opposed to a Heegner cycle and an eigenform. }

In \cite{WeiGreens, BoyaWen}, real valued Green's functions for Shimura curves are defined over the Bruhat--Tits tree and the $p$-adic upper half plane. There is a close resemblance between our $p$-adic functions and their real-valued functions, and it would certainly be interesting to connect these constructions more explicitly.

Theorem \ref{theorem: A} is a direct generalization of the main theorem of \cite{Daas} to higher weight. The algebraicity theorem of loc. cit. was conjectured in \cite{Giampietro--Darmon}. Daas gives two different proofs of this theorem for weight $k=2$. Our approach is distinct from those two proofs.

In the second author's thesis \cite{HazemThesis}, a $p$-adic higher Green's function $G_k$ is defined for the group $\mathrm{SL}_2(\mathbb{Z}[1/p])$ at real-quadratic points on $\mathcal{H}_p$. The $p$-adic higher Green's functions of this paper are the direct analogues of $$G_{k}([z] + (-1)^{m+1}[\overline{z}], [w] + (-1)^{m+1}[\overline{w}])$$ in the notation of loc. cit. In the setting of \cite{HazemThesis}, the higher Green's functions lack a clear interpretation as $p$-adic heights, although they appear to be related to the conjectured Stark--Heegner cycles.

\subsection*{Organization of the paper}
Section \ref{Sec_FilteredModules} recalls Fontaine's theory of filtered $(\varphi,N)$-modules and computes the extension groups we need. Section \ref{Sec_Motives} recalls the motivic description of Shimura curves, describes the attached $p$-adic representations, the $F$-isocrystals and the special Heegner cycles. Section \ref{Sec_phiNmod_BTcocycles} studies explicitly the relative de Rham cohomology through Bruhat--Tits cocycles. Section \ref{Sec_Nekovarheight} specializes Nekov\'a\v{r}'s height machinery and proves the local $p$-adic height formula. Section \ref{Sec_HigherGreen} constructs the Poincar\'e series and derives the analytic formula. Section \ref{Sec_GKZConjecture} proves that the sum of the Green functions over Heegner points is the $p$-adic logarithm of a rational number.

\subsection*{Acknowledgements}
The present project began in May 2026, when the authors attended the conference \emph{The Eisenstein Ideal and Galois Representations} in New York. We take this opportunity to thank the Simons Foundation for its hospitality and support, and the organizers, Carl Wang-Erickson and Preston Wake.
The first author thanks his supervisor Jan Vonk for many inspiring conversations on the project, and for his guidance and constant support. The second author learned much about this topic from Henri Darmon, Adrian Iovita and Hugo Chapdelaine and is grateful for their support. In particular, we are grateful to Hugo Chapdelaine for sharing his initial ideas on the construction of $p$-adic higher Green's functions and for pointing us to helpful references. Many of his insights are apparent in this paper. We also thank Mike Daas, Håvard Damm-Johnsen, Tiago Fonseca, Felix Kalker, Marti Roset, Peter Xu for several helpful discussions. The second author acknowledges support by Deutsche
Forschungsgemeinschaft (DFG) through the Collaborative Research Centre TRR
326 “Geometry and Arithmetic of Uniformized Structures”, project number
444845124.

\subsection*{AI Statement} 
The mathematical ideas and arguments were developed by the authors during summer and autumn 2026. The authors take full responsibility for the results and proofs presented here. ChatGPT (OpenAI) and Claude (Anthropic) were used to assist with literature review, language editing, review of successive drafts (notation consistency, signs, etc.) and study of background material. Claude identified a mistake in an earlier version of the local computation away from $p$ in Section \ref{Sec_Nekovarheight}, which the authors subsequently corrected. Several formulas in Section \ref{Sec_HigherGreen} were also numerically checked with the assistance of ChatGPT. 


\section{Filtered $(\varphi,N)$-modules and Galois representations}\label{Sec_FilteredModules}

\label{section: filtered phi N modules}
Before delving into the $p$-adic aspects of Shimura curves and their cohomology, we start by recalling some basic facts about $p$-adic Galois representations and the associated category of abstract linear algebra objects introduced by Fontaine \cite{FontainephiN}. This will help us set up the notation and already establish the categories where the realizations of certain motives will live. We will follow the exposition of \cite{nekovavr1993p}.

\subsection{Filtered $(\varphi,N)$-modules}
Let $F$ be a finite extension of $\Qp$ with ring of integers $\mathcal{O}_F$ and residue field $k$. Denote by $F_0\subseteq F$ the maximal unramified subextension that can be identified with the fraction field of the ring of Witt vectors $W(k)$. Let $\sigma:F_0\rightarrow F_0$ be the absolute Frobenius automorphism. Write $G_F$ for the absolute Galois group $G_F=\mathrm{Gal}(\bar{F}/F)$.

\begin{defi}
    Define the category $\mathrm{MF}_F(\varphi,N)$ of \emph{filtered $(\varphi,N)$-modules} over $F$ to be the category of finite-dimensional $F_0$-vector spaces $D$ equipped with:
\begin{itemize}
    \item a $\sigma$-semilinear bijective map $\varphi:D\rightarrow D$ called \emph{Frobenius},
    \item an $F_0$-linear map $N:D\rightarrow D$ satisfying $N\varphi=p\varphi N$ called \emph{monodromy operator},
    \item a decreasing \emph{filtration} $\mathrm{Fil}^iD_F$ on the vector space $D_F=D\otimes_{F_0}F$ satisfying $\bigcup \mathrm{Fil}^iD_F=D_F$ and $\bigcap \mathrm{Fil}^iD_F=0$.
\end{itemize}
Morphisms are $F_0$-linear maps compatible with $\varphi, N$ and $\mathrm{Fil}^\bullet$.
\end{defi}
The category $\mathrm{MF}_F(\varphi,N)$ is an additive tensor category admitting kernels and cokernels. Given a filtered $(\varphi,N)$-module $D=(D,\mathrm{Fil}^\bullet_D,\varphi_D,N_D)$ we can define its $j$-th \emph{Tate twist} to be the object 
\begin{equation}\label{Tatetwist_phiN}
    D[j]=(D,\mathrm{Fil}^{\bullet-j}_D,p^j\varphi_D,N_D).
\end{equation}

Let $D$ be a filtered $(\varphi,N)$-module. 
For a rational number $\lambda=n/m$ with $n,m\in \ZZ$ and $(n,m)=1$, denote by $D_{\lambda}$ the largest subspace of $D$ which has an $\mathcal{O}_{F_0}$-stable lattice $M$ satisfying
\begin{equation}
    \varphi^m(M)=p^n(M).
\end{equation}
The subspace $D_{\lambda}$ is called the \emph{isotypic component} of $D$ of \emph{slope} $\lambda$. By definition of the monodromy operator we have $N(D_{\lambda})\subseteq D_{\lambda-1}$ for all $\lambda\in\QQ$.

    A \emph{$p$-adic representation} $V$ of $G_F$ is a finite-dimensional vector space over $\Qp$ endowed with a continuous linear action of $G_F$. We denote by $\underline{\mathrm{Rep}}_{\Qp}(G_F)$ the category of such representations with obvious morphisms. It is an abelian tensor category with twists given by tensoring with the Tate representation $\Qp(1)$.

Fontaine \cite{FontainePeriodRings} constructed topological rings  endowed with a continuous $G_F$-action
\begin{equation}
    B_{\mathrm{cris}}\subset B_{\mathrm{st}}\subset B_{\mathrm{dR}}
\end{equation}
 and extra structure. The embedding $B_{\mathrm{st}}\hookrightarrow B_{dR}$ depends on the choice of a branch of a $p$-adic logarithm. 

Consider the following functors
\begin{align}
    D_{\mathrm{cris}}:\underline{\mathrm{Rep}}_{\Qp}(G_F)&\rightarrow \mathrm{MF}_F(\varphi,N)\nonumber\\
    V&\mapsto D_{\mathrm{cris}}(V):=(V\otimes B_{\mathrm{cris}})^{G_F},\\
    D_{\mathrm{st}}:\underline{\mathrm{Rep}}_{\Qp}(G_F)&\rightarrow \mathrm{MF}_F(\varphi,N)\nonumber\\
    V&\mapsto D_{\mathrm{st}}(V):=(V\otimes B_{\mathrm{st}})^{G_F},\\
    \mathrm{DR}:\underline{\mathrm{Rep}}_{\Qp}(G_F)&\rightarrow \mathrm{FilVec}_F\nonumber\\
    V&\mapsto \mathrm{DR}(V):=(V\otimes B_{\mathrm{dR}})^{G_F}
\end{align}
where $\mathrm{FilVec}_F$ denotes the category of \emph{filtered $F$-vector spaces}.

\begin{defi}
    A $p$-adic representation $V$ is called
    \begin{itemize}
    \item \emph{crystalline} if $\dim_{F_0}D_{\mathrm{cris}}(V)=\dim_{\Qp}(V)$,
        \item \emph{semistable} if $\dim_{F_0}D_{\mathrm{st}}(V)=\dim_{\Qp}(V)$,
    \item \emph{de Rham} if $\dim_{F}\mathrm{DR}(V)=\dim_{\Qp}(V)$.
    \end{itemize}
    The category of crystalline (resp. semistable, resp. de Rham) representations, denoted $\underline{\mathrm{Rep}}_{\mathrm{cris}}(G_F)$ (resp. $\underline{\mathrm{Rep}}_{\mathrm{st}}(G_F)$, resp. $\underline{\mathrm{Rep}}_{\mathrm{dR}}(G_F)$) is the full subcategory of $\underline{\mathrm{Rep}}_{\Qp}(G_F)$ of crystalline (resp. semistable, resp. de Rham) objects.
\end{defi}

The Tate twist $F_0[n]$ is given by
\begin{equation}\label{phiN_twist}
    F_0[n]:=D_{\mathrm{cris}}(\Qp(-n))=D_{\mathrm{st}}(\Qp(-n))=(F_0,\mathrm{Fil}^{-n},p^{n}\sigma,0)
\end{equation}
with the filtration concentrated in degree $-n$. The de Rham realization is the filtered vector space $\mathrm{DR}(\Qp(n))=(F,\mathrm{Fil}^{\bullet+n})$. The effect of tensoring by the Tate twist in $\underline{\mathrm{Rep}}_{\Qp}(G_F)$ corresponds to taking the tensor product by \eqref{phiN_twist} in the category of filtered $(\varphi,N)$-modules. In particular, according to our notation, for every $p$-adic representation $V$ we have the following relation:
\begin{equation}\label{Tate_twist_Dstfunctor}
    D_{\mathrm{st}
    }(V(n))=D_{\mathrm{st}
    }(V)[-n].
\end{equation}

\begin{defi}
    A filtered $(\varphi,N)$-module $D$ is called \emph{admissible} if it is isomorphic to $D_{\mathrm{st}}(V)$ for some semistable representation $V$ of $G_F$. The full subcategory of admissible filtered $(\varphi,N)$-modules is denoted $\mathrm{MF}_F^{\mathrm{ad}}(\varphi,N)$.
\end{defi}

\begin{theo}[\cite{ColmezFontainepadicsemistable}]\label{equivalence_categories_Representations_phinModules}
    The functor $D_{\mathrm{st}}$ gives an equivalence of categories between $\underline{\mathrm{Rep}}_{\mathrm{st}}(G_F)$ and $\mathrm{MF}_F^{\mathrm{ad}}(\varphi,N)$, which is compatible with exact sequences, tensor products and duality.
\end{theo}

This theorem will be fundamental in the construction of the $p$-adic height pairing à la Neková\v{r} since we can establish the following group isomorphism.

\begin{coro}
    The equivalence of categories induces a canonical group isomorphism
    \begin{equation}
        \mathrm{Ext}^1_{\underline{\mathrm{Rep}}_{\mathrm{st}}(G_F)}(V,W)\cong \mathrm{Ext}^1_{\mathrm{MF}^{\mathrm{ad}}_F(\varphi,N)}(D_{\mathrm{st}}(V),D_{\mathrm{st}}(W))
    \end{equation}
    for all semistable $p$-adic representations $V,W$ of $G_F$.
\end{coro}

\subsection{Extensions of $p$-adic Galois representations}

One of the advantages of working with the linear algebraic category of filtered $(\varphi,N)$-modules is the explicit description of the extension group $\mathrm{Ext}^1_{\mathrm{MF}^{\mathrm{ad}}_F(\varphi,N)}$.

\begin{lemm}\label{extension_phiN_modules}
Let $D$ be an admissible filtered $(\varphi,N)$-module and assume $N$ induces a bijection $N(D_0)=D_{-1}$. Then there is a canonical isomorphism
\begin{equation}\label{eq: Bloch-Kato exponential 1}
    \mathrm{Ext}^1_{\mathrm{MF}^{\mathrm{ad}}_F(\varphi,N)}(F_0,D)\cong D_F/\mathrm{Fil}^0D_F
\end{equation}
where $F_0$ denotes the filtered $(\varphi,N)$-module $D_{\mathrm{st}}(\Qp)=(F_0,\mathrm{Fil}^0,\sigma,0)$. The map is often referred to as the \emph{Bloch--Kato isomorphism}.
\end{lemm}
\begin{proof}
    See \cite[Lemma 2.1]{IovitaSpiess}, \cite[Lemma 4.6]{MasdeuCMcycles}. Note the difference of a Tate twist $[n+1]$ with loc.\ cit.
\end{proof}

It will be fundamental for our later computations to have a precise and explicit description of the isomorphism. We recall here the construction contained in the proof. Consider
\begin{equation}\label{es_lemma_extension}
    e:0\rightarrow D\xrightarrow{\iota}E\xrightarrow{p}F_0\rightarrow0
\end{equation}
an extension of filtered $(\varphi,N)$-modules whose class belongs to $\mathrm{Ext}^1_{\mathrm{MF}^{\mathrm{ad}}_F(\varphi,N)}(F_0,D)$ and satisfies the hypotheses of the lemma.
We have a decomposition $E_F\cong D_F\oplus F$ compatible with the filtration
\begin{equation}\label{eq: filtration stable decomposition}
    \mathrm{Fil}^iE_F\cong \begin{cases}
        \mathrm{Fil}^iD_F\oplus F& \text{for }i\leq0,\\
        \mathrm{Fil}^iD_F&\text{for }i>0
    \end{cases}
\end{equation}
and there exists a splitting of $p$ compatible with \emph{Frobenius and monodromy}
\begin{equation}
    s:F_0\rightarrow E_0
\end{equation}
where $E_0$ is the slope-0 part. We then define $\pi_{D_F}(s(1))+\mathrm{Fil}^0D_F\in D_F/\mathrm{Fil}^0D_F$ the element associated to the class $[e]$ of \eqref{es_lemma_extension}, where $\pi_{D_F}$ denotes the projection to $D_F$ under the decomposition $E_F\cong D_F\oplus F$.
 \begin{rema}
     Lemma \ref{extension_phiN_modules} fundamentally states that the class of a simple extension $[e]$ is characterized by the comparison between the Frobenius-monodromy data and the filtration of the vector spaces.
 \end{rema}

We will also need to characterize the extension groups for other filtered $(\varphi,N)$-modules not necessarily satisfying the hypotheses of Lemma \ref{extension_phiN_modules}. Consider the following exact sequence of admissible $(\varphi,N)$-modules
\begin{equation}\label{eq: simple extension admissible phiN module}
    0\rightarrow F_0[-1]\rightarrow E\rightarrow V\rightarrow0
\end{equation}
where $V$ satisfies the hypothesis above and $F_0[-1]$ denotes the filtered $(\varphi,N)$-module $D_{\mathrm{st}}(\Qp(1))$. Assume furthermore that $V$ satisfies the following property
\begin{equation}\label{eq: slope 0 monodromy 0 assumption}
    V^{\varphi=1,N=0}=(V^\vee[-1])^{\varphi=1,N=0}=0.
\end{equation}

 \begin{lemm}\label{extension_phiN_modules_general}
     Let $E$ be an admissible filtered $(\varphi,N)$-module defined by \eqref{eq: simple extension admissible phiN module}. Then there is a canonical isomorphism
\begin{equation}\label{eq: Bloch-Kato exponential 2}
    \mathrm{Ext}^1_{\mathrm{MF}^{\mathrm{ad}}_F(\varphi,N)}(F_0,E)\cong E_F/\mathrm{Fil}^0E_F\oplus \Qp
\end{equation}
where $F_0$ denotes the filtered $(\varphi,N)$-module $D_{\mathrm{st}}(\Qp)$ as before. The map is called the \emph{Bloch--Kato isomorphism}.
 \end{lemm}
 \begin{proof}
     We consider the complex $C_{\mathrm{st}}^\bullet(E)$ defined by
     \begin{equation}
         C_{\mathrm{st}}^\bullet(E)=[E\xrightarrow{(-i,\varphi-\mathrm{Id},N)}E_F/\mathrm{Fil}^0E_F\oplus E\oplus E[1]\xrightarrow{(0,N,\mathrm{Id}-\varphi)}E[1] ].
     \end{equation}
     By \cite[1.19]{nekovavr1993p} there is an isomorphism 
     \begin{equation}
         \mathrm{Ext}^1_{\mathrm{MF}^{\mathrm{ad}}_F(\varphi,N)}(F_0,E)\cong H^1(C_{\mathrm{st}}^\bullet(E)).
     \end{equation}
    Explicitly, let
    \begin{equation}
        0\rightarrow E\rightarrow D\rightarrow F_0\rightarrow 0
    \end{equation}
    be an extension of admissible $(\varphi,N)$-modules whose class belongs to $\mathrm{Ext}^1_{\mathrm{MF}^{\mathrm{ad}}_F(\varphi,N)}(F_0,E)$. Then we have a commutative diagram of the form 
    \begin{equation}\label{eq: extension by trivial and filtration}
        \begin{tikzcd}
0 \arrow[r] & E_{F} \arrow[r] \arrow[d]               & D_F \arrow[r] \arrow[d, "\pi"]  & F \arrow[r] \arrow[d] & 0 \\
0 \arrow[r] & E_F/\mathrm{Fil}^0E_F \arrow[r, "\sim"] & D_F/\mathrm{Fil}^0D_F \arrow[r] & 0 \arrow[r]           & 0.
\end{tikzcd}
    \end{equation}
    Pick an $F_0$-section $s:F_0\rightarrow D$ and define a triple
    \begin{equation}
        [-\pi\circ i (s(1)),(\varphi-\mathrm{Id})s(1),Ns(1))]\in  E_F/\mathrm{Fil}^0E_F \oplus E\oplus E[1]
    \end{equation}
    where $\pi$ is the vertical map from diagram \eqref{eq: extension by trivial and filtration} and the cohomology class $\rho(D)\in H^1(C_{\mathrm{st}}^\bullet(E))$ is independent of the choice of the section $s$.  
    We now need to show that $H^1(C_{\mathrm{st}}^\bullet(E))\cong \Qp\oplus E_F/\mathrm{Fil}^0E_F$. Consider the dual shifted sequence of \eqref{eq: simple extension admissible phiN module}
    \begin{equation}
        0\rightarrow V^\vee[-1]\rightarrow E^\vee[-1]\rightarrow F_0\rightarrow 0.
    \end{equation}
    Under the assumption \eqref{eq: slope 0 monodromy 0 assumption}, there exists a unique $(\varphi,N)$-equivariant decomposition of $E^{\vee}[-1]$ as in the proof of Lemma \ref{extension_phiN_modules} and then a decomposition
    \begin{equation}
        E=F_0[-1]\oplus V.
    \end{equation}
    We then have that \begin{align}
        \mathrm{Im}(E\xrightarrow{((\varphi-\mathrm{Id}),N)} E\oplus E[1])&=\mathrm{Im}(F_0[-1]\oplus V\rightarrow F_0[-1]\oplus V\oplus F_0\oplus V[1])=\\
        &=F_0[-1]\oplus \mathrm{Im}(V\xrightarrow{((\varphi-\mathrm{Id}),N)} V\oplus V[1])
    \end{align}
    since $\varphi$ and $N$ act respectively by $p^{-1}\sigma$ and trivially on $F_0[-1]$. On the other hand, 
    \begin{equation}
        \ker(E\oplus E[1]\xrightarrow{(N,(\mathrm{Id}-\varphi))} E\oplus E[1])=F_0[-1]\oplus \Qp\oplus \ker(V\oplus V[1]\xrightarrow{(N,(\mathrm{Id}-\varphi))} V[1]).
    \end{equation}
We can then express the cohomology group $H^1(C_{\mathrm{st}}^\bullet)$ as
    \begin{equation}\label{eq: H1(C_st) with three direct summand}
        H^1(C_{\mathrm{st}}^\bullet(E))=E_F/\mathrm{Fil}^0E_F \oplus \Qp\oplus \frac{\ker(V\oplus V[1]\xrightarrow{(N,(\mathrm{Id}-\varphi))} V[1])}{\mathrm{Im}(V\xrightarrow{((\varphi-\mathrm{Id}),N)} V\oplus V[1])}.
    \end{equation}
    Recall that under the assumption \eqref{eq: slope 0 monodromy 0 assumption}, every extension of $F_0$ by $V$ splits $(\varphi,N)$-equivariantly as $V\oplus F_0$, though not compatibly with the filtration. In particular, we have
    \begin{equation}
        \mathrm{Ext}^1_{\mathrm{MF}^{\mathrm{ad}}_F(\varphi,N)}(F_0,V)\cong H^1(C_{\mathrm{st}}^\bullet(V))\cong V_F/\mathrm{Fil}^0V_F
    \end{equation}
    which implies that the last summand in \eqref{eq: H1(C_st) with three direct summand} vanishes.
    We conclude $H^1(C_{\mathrm{st}}^\bullet(E))=E_F/\mathrm{Fil}^0E_F \oplus \Qp$.
 \end{proof}

 The explicit description of the \emph{Bloch--Kato isomorphism} \eqref{eq: Bloch-Kato exponential 2} is given as follows. First, fix the unique $(\varphi,N)$-equivariant decomposition $E=F_0[-1]\oplus V$. Then for every extension
 \begin{equation}
     0\rightarrow E\rightarrow D\rightarrow F_0\rightarrow0
 \end{equation}
 consider the $\varphi$-equivariant splitting $s:F_0\rightarrow D$ inducing a $\varphi$-equivariant decomposition 
 \begin{equation}\label{eq: phi-stable decomposition}
     D\cong F_0[-1]\oplus V\oplus F_0.
 \end{equation} Fix a decomposition $D_F\cong E_F\oplus F$ as in \eqref{eq: filtration stable decomposition}; we then define 
 \begin{equation}
     (\pi_{E_F}(s(1)),\pi_{F_0[-1]}(N(s(1))))\in E_F/\mathrm{Fil}^0E_F\oplus \Qp
 \end{equation}
 where $\pi_{E_F}$ denotes the projection under the decomposition $D_F\cong E_F\oplus F$, while $\pi_{F_0[-1]}$ denotes the projection on the first factor of the decomposition \eqref{eq: phi-stable decomposition}. In other words, the element $\pi_{E_F}(s(1))$ is computed as follows: let $e_{\varphi}$ be a $\varphi$-equivariant lift of $1\in F_0$ such that $N(e_{\varphi})\in F_0[-1]$, and let $e_{\mathrm{Fil}}\in \mathrm{Fil}^0D_F$ be another lift of $1\in F_0$. Then 
 \begin{equation}
     \pi_{E_F}(s(1)) = e_{\varphi} - e_{\mathrm{Fil}} \mod \mathrm{Fil}^0E_F.
 \end{equation}

\section{Motives, $p$-adic local systems and $F$-isocrystals}\label{Sec_Motives}

This section is devoted to recalling the geometric setting of Heegner cycles on Shimura curves. Most of the material is classical, and we quote the relevant results from the literature. Building on the previous section, our aim is to describe the Galois representations arising from the $p$-adic realization of the motive $\mathcal{M}_n$, constructed from fiber powers of the universal abelian variety above a fine Shimura curve. We also describe the filtered $(\varphi,N)$-modules associated to the Galois representations through the de Rham cohomology with coefficients in the associated $F$-isocrystal. We conclude with the construction of the Heegner cycles, the description of their classes under the realization map, and the extension and biextension diagrams associated with them. 

\subsection{Shimura curves and $p$-adic uniformization}\label{Sec_Shimuracurves}
Let $N$ be a positive integer that can be factored as $N=pN^-N^+$ with
\begin{itemize}
    \item $p$ prime;
    \item $N^-$ a positive squarefree integer with an odd number of prime divisors and $p\nmid N^{-}$;
    \item $N^+$ a positive integer relatively prime to $pN^-$.
\end{itemize}
Let $\mathcal{B}$ be the indefinite rational quaternion algebra of discriminant $pN^-$. Fix a maximal order $\mathcal{R}^{\mathrm{max}}\subset \mathcal{B}$ and $\mathcal{R}\subset\mathcal{R}^{\mathrm{max}}$ an Eichler order of level $N^+$.

\begin{defi}\label{definitionQM1}
    Let $S$ be a $\mathbb{Q}$-scheme. An abelian surface with \emph{quaternionic multiplication (QM)} by $\mathcal{R}^{\mathrm{max}}$, and level $N^+$ structure over S is a triple $(\mathcal{A},i,C)$ with
    \begin{enumerate}[(i)]
        \item $\mathcal{A}$ is a principally polarized abelian scheme over $S$ of relative dimension 2;
        \item $i:\mathcal{R}^{\mathrm{max}}\hookrightarrow\mathrm{End}_S(\mathcal{A})$ is an injective ring homomorphism;
        \item $C$ is a subgroup scheme of $\mathcal{A}$ which is étale locally isomorphic to $(\mathbb{Z}/N^+\mathbb{Z})^2$, stable and locally cyclic under the action of $\mathcal{R}$.
    \end{enumerate}
        
\end{defi}
\begin{defi}
    The Shimura curve $X:=X_{N^+,pN^-}/\mathbb{Q}$ is the coarse moduli scheme for the moduli problem over $\mathbb{Q}$
    \begin{align*}
        \underline{\mathrm{Sch}}/\mathbb{Q}&\rightarrow\underline{\mathrm{Sets}}\\
        S&\mapsto\{\text{Abelian surfaces with QM by $\mathcal{R}^{\mathrm{max}}$ and level $N^+$ structure over }S\}/\sim.
    \end{align*}
    The curve $X$ is smooth, projective, and geometrically connected over $\mathbb{Q}$.
\end{defi}
Let $B$ be the definite rational quaternion algebra of discriminant $N^-$. Let $R$ be an Eichler $\mathbb{Z}[1/p]$-order of level $N^+$ in $B$. Define the group $\Gamma$ to be
\begin{equation*}
    \Gamma:=\{x\in R^\times : \mathrm{nrd}(x)=1\}.
\end{equation*}
Since the quaternion algebra $B$ splits at $p$, fix an isomorphism
\begin{equation*}
    \iota_p:B_p=B\otimes_{\mathbb{Q}}\mathbb{Q}_p\xrightarrow{\sim}M_2(\mathbb{Q}_p).
\end{equation*}
The isomorphism $\iota_p$ identifies $\Gamma$ with a discrete cocompact subgroup of $SL_2(\mathbb{Q}_p)$. 

\begin{theo}[\v{C}erednik--Drinfeld]\label{CerednikDrinfeld_padic_uniformization_1}
    There is an isomorphism of rigid analytic varieties over $\mathbb{Q}_{p^2}.$
    \begin{equation*}
        (X_{\mathbb{Q}_{p^2}})^{\mathrm{an}}\cong X_{\Gamma}:=\Gamma\setminus\mathcal{H}_{p}.
    \end{equation*}
\end{theo}
\begin{proof}
    See \cite[Section 5.3]{Boutot1991UniformisationPD}.
\end{proof}

In order to proceed with our construction we need to work with a moduli problem represented by a fine moduli scheme and with the associated universal abelian scheme. To do this, we rigidify the problem by adding full level structure.
\begin{defi}\label{definitionQM2}
    Let $M\geq 3$ be an integer relatively prime to $N$. An abelian surface with \emph{quaternionic multiplication (QM)} by $\mathcal{R}^{\mathrm{max}}$, level $N^+$ structure and full level $M$ over S is a quadruple $(\mathcal{A},i,C,\nu)$ such that $(\mathcal{A},i,C)$ satisfies the properties of Definition \ref{definitionQM1} and $\nu$ is an $\mathcal{R}^{\mathrm{max}}$-equivariant isomorphism
    \begin{equation*}
        \nu:(\mathcal{R}^{\mathrm{max}}/M\mathcal{R}^{\mathrm{max}})_S\xrightarrow{\sim}A[M]
    \end{equation*}
    from the constant group scheme $(\mathcal{R}^{\mathrm{max}}/M\mathcal{R}^{\mathrm{max}})_S$ to the group scheme of $M$-torsion points.
\end{defi}

The corresponding moduli problem admits a fine moduli scheme over $\mathbb{Q}$ which we denote by $X_M$. This is a smooth projective curve over $\mathbb{Q}$ but it is not geometrically connected. The map induced by forgetting the full level structure
\begin{equation*}
    q:X_M\rightarrow X
\end{equation*}
is a Galois covering with Galois group $G/\{\pm 1\}$ with
\begin{equation}\label{galoiscoverX_M}
    G:=G_M:=(\mathcal{R}^{\mathrm{max}}/M\mathcal{R}^{\mathrm{max}})^{\times}\cong (\mathcal{R}/M\mathcal{R})^\times\cong GL_2(\mathbb{Z}/M\mathbb{Z})\cong (R/MR)^\times.
\end{equation}
Let $\Gamma_M$ be the group
\begin{equation*}
    \Gamma_{M}:=\{\gamma\in \Gamma:\gamma\equiv1\mod MR\}
\end{equation*}
\begin{theo}[\v{C}erednik--Drinfeld]\label{CerednikDrinfeld_padic_uniformization_2}
    There is an isomorphism of rigid analytic varieties over $\mathbb{Q}_{p^f}$ for a suitable finite unramified extension
    \begin{equation*}
        (X_{M,\mathbb{Q}_{p^f}})^{\mathrm{an}}\cong \Gamma\setminus\left(\mathcal{H}_{p}\times (R/MR)^\times\right)\cong\coprod_{(\mathbb{Z}/M\mathbb{Z})^\times}\Gamma_{M}\setminus\mathcal{H}_p.
    \end{equation*}
    In particular, $(X_{M,\mathbb{Q}_{p^f}})^{\mathrm{an}}$ is the disjoint union of Mumford curves $X_{\Gamma_M}:=\Gamma_{M}\setminus\mathcal{H}_p$.
\end{theo}
\begin{proof}
    See \cite[Section 5.3]{Boutot1991UniformisationPD}.
\end{proof}

\subsection{Chow motives and abelian schemes}\label{Sec_Galoisrep_motives}
In this section we recall some of the main constructions and properties of motives and Galois representations attached to $p$-adic sheaves on Shimura curves. In \cite[Appendix 10.1]{IovitaSpiess}, Iovita and Spie{\ss} generalized the construction of \cite{SchollMotivesMF90} to the case of Shimura curves. We briefly recall some of their main results.

Let $\pi:\mathcal{A}\rightarrow X_M$ be the universal abelian scheme associated with the moduli problem of Definition \ref{definitionQM2}. The category $\mathrm{Mot}(X_M)$ of \emph{relative Chow motives} is an additive pseudo-abelian $\QQ$-linear rigid tensor category. The objects of $\mathrm{Mot}(X_M)$ are triples $(Y,p,e)$ where 
\begin{itemize}
    \item $Y$ is a smooth projective $X_M$-scheme,
    \item $p$ is an idempotent element in the ring of relative correspondences $$\mathrm{Corr}_{X_M}(Y\times Y):=\bigoplus_iCH^1(Y_i\times_{X_M} Y)$$ where $Y_i$ are the connected components of $Y$,
    \item $e$ is an integer.
\end{itemize}
For a general motive $\mathcal{M}$, we can define its associated \emph{Chow group} $\mathrm{CH}^i(\mathcal{M})$ to be
\begin{equation}
    \mathrm{CH}^i(\mathcal{M}):=\mathrm{Hom}_{\mathrm{Mot}(X_M)}(\mathbb{1},\mathcal{M}(i))
\end{equation}
where $\mathbb{1}$ is the unit motive associated to $X_M$.
For a smooth projective $X_M$-scheme $Y$ we denote by $h(Y)=(Y,\Delta_Y,0)$ its motive.
Thanks to a theorem of Deninger--Murre \cite{Deninger1991} and K\"unnemann \cite{kunnemann1994chow}, the motive associated to the abelian surface $\mathcal{A}$ decomposes into its graded pieces
\begin{equation}
    h(\mathcal{A})=h^0(\mathcal{A})\oplus h^1(\mathcal{A})\oplus 
h^2(\mathcal{A})\oplus h^3(\mathcal{A})\oplus h^4(\mathcal{A})
\end{equation}
such that 
\begin{equation}
    h^i(\mathcal{A})\cong \wedge^i h^1(\mathcal{A}),\quad h^i(\mathcal{A})^\vee\cong  h^{4-i}(\mathcal{A})(2).
\end{equation}
The $\mathcal{R}^{\mathrm{max}}$-action induces an embedding $\mathcal{B}\hookrightarrow \End(h^1(\mathcal{A}))$. Let $e_2$ be the unique nonzero idempotent in $\End(h^2(\mathcal{A}))=\End(\wedge^2h^1(\mathcal{A}))$ such that
\begin{equation}
    x\cdot e_2=N(x)e_2 \quad \text{for all }x\in\mathcal{B}
\end{equation}
where $N$ is the reduced norm. The projector $\epsilon_2\in \mathrm{Corr}_{X_M}(\mathcal{A},\mathcal{A})$ is defined by
\begin{equation}\label{motive_trivial_quaternion_action}
    (\mathcal{A},\epsilon_2)=h^2(\mathcal{A})_-:=\ker(1-e_2)=\mathrm{im}(e_2).
\end{equation}
This motive should be thought of as the \emph{non-quaternionic} piece inside $h^2(\mathcal{A})$.
Let 
\begin{equation}\label{symmetric_pairing_motive}
    (-,-):\Sym^2(h^2(\mathcal{A})_-)\rightarrow\QQ(-2)
\end{equation} be the restriction of the symmetric pairing
\begin{equation}
    h^2(\mathcal{A})\otimes h^2(\mathcal{A})\cong \wedge ^2h^1(\mathcal{A})\otimes \wedge ^2h^1(\mathcal{A})\rightarrow \wedge^4h^1(\mathcal{A})\cong \QQ(-2).
\end{equation}
This pairing induces the \emph{Laplace operator}
\begin{equation}\label{Laplace_motivic}
    \Delta_m:\Sym^m(h^2(\mathcal{A})_-)\rightarrow(\Sym^{m-2}(h^2(\mathcal{A})_-))(-2)
\end{equation}
given by
\begin{equation}
    \Delta_m(x_1x_2\cdots x_m)=\sum_{1\leq i<j\leq m}
(x_i,x_j)x_1\cdots\hat{x_i}\cdots \hat{x_j}\cdots x_m.
\end{equation}
Iovita and Spie{\ss} proved that $\ker(\Delta_m)$ exists as a motive and denote it by 
\begin{equation}\label{projector_en}
    (\mathcal{A}^m,\epsilon_{2m}):=\ker(\Delta_m).
\end{equation}

\begin{rema}\label{SchollvsIovita_motive_remark}
    In Scholl's original construction \cite{SchollMotivesMF90} for elliptic modular curves $X$, the motive of weight $k$ cusp forms sits directly inside $\Sym^{k-2}(h^1(\mathcal{E}))$ with $\mathcal{E}\rightarrow X$ the universal elliptic curve. In this case $h^1(\mathcal{E})$ is already the standard representation of rank 2. On our Shimura curve, parametrizing QM abelian surfaces, $h^1(\mathcal{A})$ is of rank 4 and decomposes as $V\otimes V'$ where $V$ is the piece we are interested in. Taking the wedge product gives
    \begin{equation*}
        \wedge^2 h^1(\mathcal{A})=h^2(\mathcal{A})=(\Sym^2(V)\otimes\wedge^2V')\oplus (\wedge^2 V\otimes \Sym^2V')
    \end{equation*}
    and consequently the idempotent $e_2$ isolates the piece $h^2(\mathcal{A})_-=\Sym^2V$. For this reason, the definition of $(\mathcal{A}^m,\epsilon_n)=\Sym^nV$ is extracted from $\Sym^m(h^2(\mathcal{A})_-)=\Sym^m(\Sym^2V)$ through the Laplace operator $\Delta_m$.
\end{rema}

The Galois group $G$ defined by \eqref{galoiscoverX_M} acts canonically as $X$-automorphisms on $X_M$ and $\mathcal{A}^m$.
In order to pass from the Shimura curve $X_M$ to $X$, we consider the projector
\begin{equation}
    p_G:=\frac{1}{|G|}\sum_{g\in G}g\in \mathbb{Q}[G]
\end{equation}
as an element in $\mathrm{Corr}_X(\mathcal{A}^m,\mathcal{A}^m)$. The Chow motive $\mathcal{M}_n$ in $\mathrm{Mot}(X)$ is then defined to be
\begin{equation}
    \mathcal{M}_n:=(\mathcal{A}^{m},p_G\circ \epsilon_n)
\end{equation}
for $m=n/2$.

\subsection{$p$-adic local systems}\label{Subsec: p-adic local systems}
We follow \cite[Sec.~5]{IovitaSpiess}. In order to determine the $p$-adic realization of the motive $\mathcal{M}_n$, we consider the $p$-adic local system $R^2\pi_*\Qp$ and mimic the construction in the light of Remark \ref{SchollvsIovita_motive_remark}. The action of $\mathcal{R}^{\mathrm{max}}$ on $\mathcal{A}$ induces an action of $\mathcal{B}^*$ on $R^2\pi_*\mathbb{Q}_p$ allowing us to define
\begin{equation}
    \mathbb{L}_2:=\bigcap_{b\in\mathcal{B}}\ker(b-N(b):R^2\pi_*\Qp\rightarrow R^2\pi_*\Qp)
\end{equation}
where $N(b)$ denotes the reduced norm of $b$. Consider the Laplace operator
\begin{equation}\label{Laplace_padic}
    \Delta_m:\mathrm{Sym}^m\mathbb{L}_2\rightarrow(\Sym^{m-2}\mathbb{L}_2)(-2)
\end{equation}
induced by the non-degenerate pairing
\begin{equation}\label{symmetric_pairing_p-adic_sheaf}
    (-,-):\mathbb{L}_2\otimes\mathbb{L}_2\hookrightarrow R^2\pi_*\Qp\otimes R^2\pi_*\Qp\rightarrow R^4\pi_*\mathbb{Q}_p\rightarrow \Qp(-2).
\end{equation}
For $n>2$, we define $\mathbb{L}_n$ to be the kernel of $\Delta_m$ where $m=n/2$.

\begin{lemm}[{\cite[Lemma 10.1]{IovitaSpiess}}]\label{padic_realization_motiveMn}
    Let $R_p:\mathrm{Mot}(X_M)\rightarrow D^b(X_M,\Qp)$ be the $p$-adic realization functor from $\mathrm{Mot}(X_M)$ to the bounded derived category of $\Qp$-sheaves. Let $m=n/2$. Then
    \begin{equation*}
    R_p(\mathcal{A}^m,\epsilon_{n})=\mathbb{L}_{n}[-n].
    \end{equation*}
    If we consider $\mathcal{M}_n$ as a Chow motive over $\mathbb{Q}$ under the canonical functor $\mathrm{Mot}(X)\rightarrow \mathrm{Mot}(\QQ)$ then its $p$-adic realization is given by
    \begin{equation}
        R\Gamma(X, R_p(\mathcal{M}_n))=\Het(X_M\otimes\overline{\QQ},\mathbb{L}_n)^G[-n-1].
    \end{equation}
\end{lemm}

The étale cohomology of the $p$-adic sheaf $\mathbb{L}_n$ will correspond, under the functor $D_{\mathrm{st}}$, to the de Rham cohomology of the $F$-isocrystal obtained from the relative de Rham cohomology.
In particular, we want to closely study the $p$-adic Galois representation
\begin{equation}
    V:=\Het(X_M\otimes\overline{\QQ},\mathbb{L}_n)^G.
\end{equation}

\subsection{Cycle map and $p$-adic Abel--Jacobi map}

In order to compute the $p$-adic height pairing of Heegner cycles, we will need to construct the associated extensions of $p$-adic Galois representations. To do this, recall that to every element in the Chow group of a Chow motive we can associate its cycle class
\begin{equation}\label{p-adic_cycle_class_map}
    cl:\mathrm{CH}^i(\mathcal{M})\rightarrow R^{2i}\Gamma (X,R_p(\mathcal{M})(i))
\end{equation}
given by the $p$-adic realization of $\mathrm{Hom}_{\mathrm{Mot}(X_M)}(\mathbb{1},\mathcal{M}(i))$.
For the motive $\mathcal{M}_n=(\mathcal{A}^m,p_G\circ \epsilon_n)$ we have
\begin{equation}
    cl:\mathrm{CH}^i(\mathcal{M}_n)\rightarrow (p_G\circ \epsilon_n)_*H^{2i}(\mathcal{A}^m\otimes \overline{\QQ},\Qp(i)).
\end{equation}
We denote the kernel of the cycle class map by $\mathrm{CH}^i(\mathcal{M})_0$. By Lemma \ref{padic_realization_motiveMn}, the codomain of the cycle map for the motive $\mathcal{M}_n$ vanishes for every $i$ and we then have $\mathrm{CH}^i(\mathcal{M}_n)=\mathrm{CH}^i(\mathcal{M}_n)_0$.

The \emph{$p$-adic Abel--Jacobi map}
\begin{equation}
    cl_0:\mathrm{CH}^i(\mathcal{M}_n)_0\rightarrow H^1_{\mathrm{cont}}(K,R^{2i-1}\Gamma (X,R_p(\mathcal{M})(i)))=\mathrm{Ext}^1_{\underline{\mathrm{Rep}}_{\Qp}(G_K)}(\mathbb{Q}_p,R^{2i-1}\Gamma (X,R_p(\mathcal{M})(i)))
\end{equation}
associates to every class $z\in CH^i(\mathcal{M})_0$ an extension
\begin{equation}
    0\rightarrow R^{2i-1}\Gamma (X,R_p(\mathcal{M})(i))\rightarrow E_{z}\rightarrow \Qp\rightarrow 0.
\end{equation}
The $p$-adic representation $E_z$ is defined as follows. Let $\mathcal{M}=(Y,p)$ be a relative motive over $X_M$. Let $z\in \mathrm{CH}^i(\mathcal{M})_0=p_*\mathrm{CH}^i(Y)_0$
and let $Z$ be a cycle in the Chow group $\mathrm{CH}^i(Y)_0$ such that $z=p_{*}[Z]$. Then we can first consider the Gysin sequence 
\begin{equation}
    0\rightarrow H^{2i-1}_{\mathrm{\acute{e}t}}(Y\otimes \overline{\QQ},\Qp(i))\rightarrow H^{2i-1}_{\mathrm{\acute{e}t}}((Y-|Z|)\otimes \overline{\QQ},\Qp(i))\rightarrow H^{2i}_{\mathrm{\acute{e}t},|Z|}(Y\otimes \overline{\QQ},\Qp(i))_0\rightarrow 0
\end{equation}
where 
\begin{equation}
    H^{2i}_{\mathrm{\acute{e}t},|Z|}(Y\otimes \overline{\QQ},\Qp(i))_0:=\ker(H^{2i}_{\mathrm{\acute{e}t},|Z|}(Y\otimes \overline{\QQ},\Qp(i))\rightarrow H^{2i}_{\mathrm{\acute{e}t}}(Y\otimes \overline{\QQ},\Qp(i)))
\end{equation}
and then apply the projector $p$ and take the pullback of the exact sequence by the map $\Qp\rightarrow p_*H^{2i}_{\mathrm{\acute{e}t},|Z|}(Y\otimes \overline{\QQ},\Qp(i))$ sending 1 to $cl(z)$
\begin{equation}
    \begin{tikzcd}[scale cd=0.8]
0 \arrow[r] & {R^{2i-1}\Gamma (X,R_p(\mathcal{M})(i))} \arrow[d,equal] \arrow[r]          & E_z \arrow[d] \arrow[r]                                                          & \Qp \arrow[d, "cl"] \arrow[r]                                                  & 0 \\
0 \arrow[r] & {p_*H^{2i-1}_{\mathrm{\acute{e}t}}(Y\otimes \overline{\QQ},\Qp(i))} \arrow[r] & {p_*H^{2i-1}_{\mathrm{\acute{e}t}}((Y-|Z|)\otimes \overline{\QQ},\Qp(i))} \arrow[r] & {p_*H^{2i}_{\mathrm{\acute{e}t},|Z|}(Y\otimes \overline{\QQ},\Qp(i))_0} \arrow[r] & 0.
\end{tikzcd}
\end{equation}

In the case of $\mathcal{M}_n=(\mathcal{A}^m,p_G\circ\epsilon_n)$, using once again the results of Lemma \ref{padic_realization_motiveMn}, we can associate to every $z\in \mathrm{CH}^{m+1}(\mathcal{M})$ an extension
\begin{equation}
    0\rightarrow\Het(X_M\otimes\overline{\QQ},\mathbb{L}_n(m+1))^G\rightarrow E_z\rightarrow\Qp\rightarrow 0.
\end{equation}

As discussed in Sec. 7 of \cite{IovitaSpiess}, the extensions obtained for the motive $\mathcal{M}_n$ are \emph{semistable}, implying that the $p$-adic Abel--Jacobi map factors through
\begin{equation}
     cl_0:\mathrm{CH}^{m+1}(\mathcal{M}_n)_0\rightarrow H^1_{\mathrm{st}}(K_v,\Het(X_M\otimes\overline{\QQ},\mathbb{L}_n(m+1))^G)
\end{equation}
 where $v$ is a place above $p$ and $H^1_{\mathrm{st}}$ denotes the Selmer group introduced by Neková\v{r} \cite{nekovavr1993p} given by
\begin{equation}
    H^1_{\mathrm{st}}(K_v,V):=\ker(H^1(K_v,V)\rightarrow H^1(K_v,V\otimes_{\mathbb{Q}_p} B_{\mathrm{st}}))
\end{equation}
for any $p$-adic representation $V$ of $G_{K_v}$. If $V$ is semistable, then $H^1_{\mathrm{st}}(K_v,V)$ can be identified with the group of extension classes of $\Qp$ by $V$. In our case we then have that the $p$-adic Abel--Jacobi map factors through
\begin{equation}
    cl_0:\mathrm{CH}^{m+1}(\mathcal{M}_n)\rightarrow \mathrm{Ext}_{\underline{\mathrm{Rep}}_{\mathrm{st}}(G_K)}^1(\Qp,\Het(X_M\otimes\overline{\QQ},\mathbb{L}_n(m+1))^G).
\end{equation}

\subsection{Biextensions}\label{Subsec_biextensions}
Let $D$ be a divisor on $X_M$ defined over $K$ such that $D$ is the pull-back of a reduced effective divisor on $X$ under the map $q:X_M\rightarrow X$. There is then an exact sequence of $G_K$-modules given by the Gysin sequence 
\begin{equation}\label{etale_gysin_sequence_effective_divisor}
0\rightarrow\Het(X_M\otimes\overline{\QQ},\mathbb{L}_n(m+1))^G\rightarrow\Het((X_M-|D|)\otimes\overline{\QQ},\mathbb{L}_n(m+1))^G\rightarrow \left(\bigoplus_{x\in D}(\mathbb{L}_n)_x(m)\right)^G\rightarrow 0
\end{equation}
where $G_x$ is the stabilizer of the point $x$.
It is important to note that the direct sum of the stalks of the $p$-adic sheaf $\mathbb{L}_n(m)$ is the $p$-adic realization of the motive
\begin{equation}\label{stalk_p-adic_realisation}
    R\Gamma^{2m}(X_{M,K}, R_p((\mathcal{A}^m_{D},\epsilon_n)_K)(m))=\bigoplus_{x\in D}(\mathbb{L}_n)_x(m)
\end{equation}
where $\mathcal{A}^m_{D}=\coprod_{x\in D}\mathcal{A}^m_x$ is the disjoint union of products of abelian surfaces associated with $x\in D$.
\begin{rema}
    For $k=2$ (i.e.\ $n=0$), the exact sequence needs to be modified by taking the degree-$0$ part of the direct sum of the stalks.
\end{rema}

    Its dual exact sequence of $p$-adic representations of $G_K$ is given by the relative cohomology sequence
    \begin{equation}
        0\rightarrow\bigoplus_{x\in D}(\mathbb{L}_n)^{G_x}_x(m)\rightarrow H^1_{\mathrm{\Acute{e}t}}(X_M\otimes\overline{\QQ},|D|,\mathbb{L}_n(m))^G\rightarrow\Het(X_M\otimes\overline{\QQ},\mathbb{L}_n(m))^G\rightarrow 0.
    \end{equation}

    The motives $\mathcal{M}_n$ come equipped with the symmetric pairing \eqref{symmetric_pairing_motive} and, at the level of $p$-adic realization $\mathbb{L}$, this descends to \eqref{symmetric_pairing_p-adic_sheaf} inducing Poincaré duality. In particular, we have
    \begin{equation*}
        (-,-):\mathbb{L}_n(m)\otimes\mathbb{L}_n(m)\rightarrow \Qp.
    \end{equation*}
    The pairing between the exact sequences is then given by
    \begin{equation}
\begin{tikzcd}[scale cd =0.8]
{\Het((X_M-|D|)\otimes\overline{\QQ},\mathbb{L}_n(m+1))^G\times H^1_{\mathrm{\Acute{e}t}}(X_M\otimes\overline{\QQ},|D|,\mathbb{L}_n(m))^G} \arrow[r] \arrow[d,shift left = 10] & {H^2_{\mathrm{\Acute{e}t}}(X_M\otimes\overline{\QQ},\Qp(1))^G} \arrow[r, "\sim"] \arrow[d, equal] & \Qp \\
{\Het(X_M\otimes\overline{\QQ},\mathbb{L}_n(m+1))^G\times \Het(X_M\otimes\overline{\QQ},\mathbb{L}_n(m))^G} \arrow[r] \arrow[u, shift left = 10]                              & {H^2_{\mathrm{\Acute{e}t}}(X_M\otimes\overline{\QQ},\Qp(1))^G} \arrow[r, "\sim"]                    & \Qp.
\end{tikzcd}
    \end{equation}
Consider now two effective reduced divisors $D_1,D_2$ on $X_M$ defined over $H_1,H_2$ with disjoint support. Consider the two short exact Gysin sequences 
\begin{align}
    \label{extension 1}e_{D_1}:0\rightarrow\Het(X_M\otimes\overline{\QQ},\mathbb{L}_n(m+1))^G\rightarrow\Het(U_1\otimes\overline{\QQ},\mathbb{L}_n(m+1))^G\rightarrow\left(\bigoplus_{x\in D_1}(\mathbb{L}_n)_x(m)\right)^G\rightarrow 0,\\ \label{extension 2}
e_{D_2}:0\rightarrow\Het(X_M\otimes\overline{\QQ},\mathbb{L}_n(m+1))^G\rightarrow\Het(U_2\otimes\overline{\QQ},\mathbb{L}_n(m+1))^G\rightarrow\left(\bigoplus_{x\in D_2}(\mathbb{L}_n)_x(m)\right)^G\rightarrow 0
\end{align}
where $U_i$ is the open subscheme of $X_M$ complementary to $D_i$ in $X_M$. 
The cohomology group
\begin{equation}
H^1_{\mathrm{\Acute{e}t}}(U_1\otimes\overline{\QQ},|D_2|,\mathbb{L}_n(m+1))^G
\end{equation}
represents a biextension of the exact sequence $e_{D_1}$ and of the twisted dual $e_{D_2}^\vee(1)$. In particular, we obtain a diagram with exact rows and exact columns of $p$-adic representations of the absolute Galois group $G_{H_1H_2}$ of the compositum
\begin{equation}
\begin{tikzcd}[scale cd = 0.8]
        &                                                        &                                                           0\arrow[d] & 0 \arrow[d]                                                            &   \\
           0 \arrow[r]     &     {\left(\bigoplus_{x\in D_2}(\mathbb{L}_n)_x(m+1)\right)^G} \arrow[r] \ar[equal]{d}                                                    &    {H^1_{\mathrm{\Acute{e}t}}(X_M\otimes\overline{\QQ},|D_2|,\mathbb{L}_n(m+1))^G} \arrow[r]  \arrow[d]                                                         & {\Het(X_M\otimes\overline{\QQ},\mathbb{L}_n(m+1))^G} \arrow[d] \arrow[r]                          &  0 \\
0 \arrow[r] & {\left(\bigoplus_{x\in D_2}(\mathbb{L}_n)_x(m+1)\right)^G} \arrow[r] & {H^1_{\mathrm{\Acute{e}t}}(U_1\otimes\overline{\QQ},|D_2|,\mathbb{L}_n(m+1))^G} \arrow[r] \arrow [d]& {\Het(U_1\otimes\overline{\QQ},\mathbb{L}_n(m+1))^G} \arrow[r] \arrow[d] & 0 \\
            &                                                         &                                                          {\bigoplus_{x\in D_1}(\mathbb{L}_n)^{G_x}_x(m)} \arrow[d]  \ar[equal]{r} & {\bigoplus_{x\in D_1}(\mathbb{L}_n)^{G_x}_x(m)} \arrow[d]                &   \\
            &                                                         &                                                            0  & 0                                                                      &  .
\end{tikzcd}\label{eqn: Gal biextension}
\end{equation}
Given maps of Galois representations \begin{equation} \varphi_i: \mathbb{Q}_p \rightarrow \left(\bigoplus_{x \in D_i} (\mathbb{L}_n)_x(m)\right)^G, \quad i \in \{1,2\},\end{equation} let \begin{equation}\varphi_2^{\vee} :\left(\bigoplus_{x\in D_2}(\mathbb{L}_n)_x(m+1)\right)^G \rightarrow \mathbb{Q}_p(1)\end{equation} be the dual map with a twist. The pull-back of the extension \eqref{extension 1} by $\varphi_1$ gives an extension \begin{equation}e_1: 0 \rightarrow H^1_{\mathrm{\Acute{e}t}}(X_M \otimes \overline{\mathbb{Q}},\mathbb{L}_n(m+1))^G \rightarrow E_1 \rightarrow \mathbb{Q}_p \rightarrow 0.\end{equation} Similarly, the dual to the pull-back by $\varphi_2$ (or the push-out by $\varphi_2^\vee$) gives an extension \begin{equation}e_2^{\vee}(1): 0 \rightarrow \mathbb{Q}_p(1) \rightarrow E_2^{\vee}(1) \rightarrow H_{\mathrm{\Acute{e}t}^1}(X_{M}\otimes \overline{\mathbb{Q}}, \mathbb{L}_n(m+1))^G \rightarrow 0.\end{equation}

\begin{defi} \label{defi: Gal biextension for two maps}
The biextension $E$ associated to $\varphi_1$ and $\varphi_2$ is the pull-back of \eqref{eqn: Gal biextension} by $\varphi_1$ followed by the push-out along $\varphi_2^{\vee}.$ This yields the following diagram of extensions 

\begin{equation}
\begin{tikzcd}
        &                                                        &                                                           0\arrow[d] & 0 \arrow[d]                                                            &   \\
           0 \arrow[r]     &     {\Qp(1)} \arrow[r] \ar[equal]{d}                                                    &    {E_2^\vee(1)} \arrow[r]  \arrow[d]                                                         & {V} \arrow[d] \arrow[r]                          &  0 \\
0 \arrow[r] & {\Qp(1)} \arrow[r] & {E} \arrow[r] \arrow [d]& {E_1} \arrow[r] \arrow[d] & 0 \\
            &                                                         &                                                          {\Qp} \arrow[d]  \ar[equal]{r} & {\Qp} \arrow[d]                &   \\
            &                                                         &                                                            0  & 0                                                                      &  .
\end{tikzcd}
\end{equation}
\end{defi}
\begin{rema}
    In light of equation \eqref{stalk_p-adic_realisation}, the problem of constructing trivial subobjects and quotients of $\bigoplus_{x\in D_1}(\mathbb{L}_n)_x(m)$ will be addressed from the motivic point of view in Section \ref{Sec_Heegner_cycles} where we will use the construction in \cite{IovitaSpiess} of suitable classes in $\mathrm{CH}^m((\mathcal{A}^m_{D},\epsilon_n))$ and associated trivial $p$-adic representations under the cycle class map \eqref{p-adic_cycle_class_map}.
\end{rema}

 This biextension diagram is going to be the starting point of our computations on the $p$-adic height pairing of Section \ref{Sec_Nekovarheight}.

 \subsection{$F$-Isocrystals on $\mathcal{H}_p$}
\label{Subsec: F-isocrystals}To explicitly describe the de Rham realization of the motives, we will use the $p$-adic upper half-plane $\mathcal{H}_p$ and the explicit $p$-adic uniformization of the curve $X_M$. 

Let $\hat{\mathcal{H}}_p$ denote the canonical formal model of $\mathcal{H}_p$ over $\mathbb{Z}_p$. We briefly recall the convergent filtered $F$-isocrystals associated to a $GL_2\times GL_2$ representation $(V,\rho)\in \underline{\mathrm{Rep}}_{\mathbb{Q}_p}(GL_2\times GL_2)$; see \cite[Section 4]{IovitaSpiess} for more details. 
We denote by $(V,\rho_1)$ and $(V,\rho_2)$ the elements of $\underline{\mathrm{Rep}}_{\mathbb{Q}_p}(GL_2)$ obtained by restricting $\rho$ to the first and second factor, respectively.
Conversely, for any $(V,\rho),(V',\rho')$ in $\underline{\mathrm{Rep}}_{\mathbb{Q}_p}(GL_2)$ we can form a $GL_2\times GL_2$ representation
\begin{equation*}
    (V,\rho)\odot(V',\rho')=(V\otimes V',\rho\otimes1_{V'},1_{V}\otimes \rho').
\end{equation*}
For $V$ in $\underline{\mathrm{Rep}}_{\mathbb{Q}_p}(GL_2)$ and $m\in \mathbb{Z}$ we define
\begin{equation*}
    V\{m\}:=V\odot{\det}^{\otimes m},\quad \{m\}V:={\det}^{\otimes m}\odot V.
\end{equation*}
For $n\geq 0$, let $\mathcal{P}_n$ denote the space of all polynomials in $x,y$ which are homogeneous of degree $n$ over $\mathbb{Q}_p$ with $GL_2$-action 
\begin{equation}
    P(x,y)\cdot \gamma = P(ax+by,cx+dy),\quad \text{for }\gamma=\left(\begin{matrix}
        a & b \\ c & d
    \end{matrix}\right).
\end{equation}
Denote the dual representation by $V_n:=\mathcal{P}_n^\vee=\mathrm{Hom}_{\mathbb{Q}_p}(\mathcal{P}_n,\mathbb{Q}_p)$.
\begin{itemize}
    \item As an \emph{isocrystal}, $\mathcal{E}(V):=V\otimes_{\mathbb{Q}_p}\mathcal{O}_{\widehat{\mathcal{H}}}$ is the isotrivial vector bundle over $\mathcal{H}_p$, with the connection induced by the usual derivation $d$;
    \item Consider the endomorphism
    \begin{equation}
        \varphi_V:=\rho_2\left(\begin{matrix}
            0 & p \\ 1 & 0
        \end{matrix}\right):V\rightarrow V.
    \end{equation}
    The \emph{Frobenius} is then given by 
    \begin{equation}
        \Phi=\varphi_V\otimes\Phi_{\mathcal{O}_{\mathcal{H}_p}}
    \end{equation}
    in particular, it only depends on the $GL_2$ representation $\rho_2$.
    \item The \emph{filtration} is only defined in terms of $\rho_1$. We describe it only for $n$ positive even and the representations $V_n\{n/2\}$
    \begin{equation}
        \mathrm{Fil}^k\mathcal{E}(V_n\{n/2\}) = \sum_{j=k}^{n}(X-zY)^jY^{n-j}\mathcal{O}_{\mathcal{H}_p}
    \end{equation}
    where $X,Y\in V_1$ is the dual basis corresponding to the basis $y,-x$ in $\mathcal{P}_1$. In particular, we have 
    \begin{equation}
        \mathrm{Fil}^0\mathcal{E}(V_n\{n/2\})=V_n\otimes_{\Qp}\mathcal{O}_{\hat{\mathcal{H}}},\quad \mathrm{Fil}^n\mathcal{E}(V_n\{n/2\})=(X-zY)^n\mathcal{O}_{\hat{\mathcal{H}}},\quad \mathrm{Fil}^{n+1}\mathcal{E}(V_n\{n/2\})=0.
    \end{equation}
\end{itemize}

In the case where $\Gamma\subseteq \mathrm{GL}_2$ is a discrete, cocompact, and \emph{torsion-free subgroup}, the filtered isocrystals $\mathcal{E}(V)$ descend to filtered isocrystals on the Mumford curve $X_{\Gamma}$. In particular, the action of $\mathrm{GL}_2$ on $\mathcal{E}(V)$ through $\rho_1$ is compatible with the action on $\mathcal{H}_p$.
We will denote these filtered isocrystals again by $\mathcal{E}(V)$ and denote their associated locally free $\mathcal{O}_{X_\Gamma}$-module with connection and filtration by $E(V)$.

Consider the $\mathrm{GL}_2\times \mathrm{GL}_2$-representation on $2\times 2$ matrices $(M_2,\rho_1,\rho_2)$ given by
\begin{equation}
    \rho_1(A)(B):=A\cdot B,\quad \rho_2(A)(B):=B\cdot\mathrm{adj}(A)
\end{equation}
for $A\in\mathrm{GL}_2$ and $B\in M_2$ where $\mathrm{adj}(A)$ is the adjugate matrix.

The following result explains why the $F$-isocrystals $\mathcal{E}(V_n\{n/2\})$ will be the correct object of study.
\begin{theo}\label{Theo: F-isoc realization}Consider the $F$-isocrystal obtained from $\pi :\mathcal{A}\rightarrow X_M$ by 
\begin{equation}
    R_{\mathrm{F-isoc}}(h^1(\mathcal{A}))=R^1\pi_*\Omega^\bullet_{\mathcal{A}/X_M}.
\end{equation}
    There exists a canonical (up to scaling) isomorphism of filtered isocrystals on $X_M$
    \begin{equation}
        R_{\mathrm{F-isoc}}(h^1(\mathcal{A}))\otimes \QQ_{p^{\mathrm{unr}}}\cong\mathcal{E}(M_2,\rho_1,\rho_2)\otimes \QQ_{p^{\mathrm{unr}}}.
    \end{equation}
    This implies that the de Rham cohomology $\mathcal{H}^1_{\mathrm{dR}}(\mathcal{A}/X_M)$ is isomorphic to the locally free $\mathcal{O}_{X_M}$-module $E(M_2)$ of rank 4.
\end{theo}
\begin{proof}
    See \cite[Lemma 5.10]{IovitaSpiess}. 
\end{proof}
 \begin{rema}
     It is important to note that the previous theorem establishes an isomorphism of isocrystals after passing to the maximal unramified extension of $\Qp$. In \cite{IovitaSpiess} this is needed because they explicitly use the moduli description of the formal model of the upper half-plane $\hat{\mathcal{H}_p}\otimes \mathbb{Z}_{p^{\mathrm{unr}}}$ in terms of special formal groups.
 \end{rema}
Now we can observe that $(M_2,\rho_1,\rho_2)$ is canonically isomorphic to $V_1\odot V_1$, giving
\begin{equation}
    (\wedge^2M_2,\wedge^2\rho_1,\wedge^2\rho_2)=\wedge^2V_1\odot\Sym^2V_1\oplus\Sym^2V_1 \odot\wedge^2V_1=\{1\}V_2\oplus V_2\{1\}.
\end{equation}
In particular, we obtain
\begin{equation}
    \mathcal{E}(V_2\{1\})\cong \bigcap_{b\in\mathcal{B}}\ker(b-N(b):\mathcal{E}(\wedge^2M_2)\rightarrow \mathcal{E}(\wedge^2M_2))
\end{equation}
where the action of $\mathcal{B}$ is given by the isomorphism $\mathcal{B}\otimes\mathbb{Q}_{p^2}\cong M_2(\mathbb{Q}_{p^2})$.
Observe that $\mathcal{E}(V_2)$ inherits a non-degenerate symmetric bilinear pairing by restriction to 
\begin{equation}\label{symmetric_pairing_Fisocrystal}
    (-,-):V_2\{1\}\otimes V_2\{1\}\hookrightarrow\wedge^2M_2\otimes \wedge^2M_2\rightarrow \wedge^4M_2\cong{\det}^{\otimes 2}\odot{\det}^{\otimes 2}=\{2\}\{2\}.
\end{equation}
Compare this once again with the pairings \eqref{symmetric_pairing_motive} and \eqref{symmetric_pairing_p-adic_sheaf}.
We will need an explicit and computable description of this pairing that will later be used to identify Heegner cycles.
We recall from \cite[Sec. 1.2]{BDIS-TeitelbaumConjecture} the construction using the following isomorphic description.

\begin{lemm}\label{Lemm_trace0_homogeneous_polynomials}
    Let $\mathcal{U}=\{U\in M_2:\mathrm{tr}(U)=0\}$ be endowed with the right $\mathrm{GL}_2$ action defined by
    \begin{equation}
        U\cdot A:=\overline{A}UA
    \end{equation}
    for $U\in\mathcal{U}$ and $A\in\mathrm{GL}_2$ where $A\overline{A}=\det(A)$. There is an isomorphism of right-$\mathrm{GL}_2$-modules defined by
    \begin{align}
        \mathcal{U}&\rightarrow \mathcal{P}_2\nonumber\\
        U&\mapsto P_U(x,y):=\mathrm{tr}\left(U\begin{pmatrix}
            x\\y
        \end{pmatrix}\begin{pmatrix}
            y & -x
        \end{pmatrix}\right).
    \end{align}
\end{lemm}

The pairing on $\mathcal{P}_2$ arises from the \emph{Cartan--Killing form} on $\mathcal{U}$ 
\begin{equation}\label{eq: Cartan-Killing forms}
    (P_{U_1},P_{U_2}):=-\mathrm{tr}(U_1\overline{U}_2)
\end{equation}
for every $U_1,U_2\in\mathcal{U}$. This induces an isomorphism
\begin{align}
    \mathcal{P}_2&\rightarrow V_2\nonumber \\
    P(x,y)&\mapsto (P(x,y),-)
\end{align}
and induces a non-degenerate symmetric pairing on $V_2$ coinciding with \eqref{symmetric_pairing_Fisocrystal}. Consider the Laplace operator
\begin{equation}
    \Delta_m:\Sym^mV_2\rightarrow\Sym^{m-2}V_2\otimes{\det}^{\otimes 2}
\end{equation}
defined analogously to \eqref{Laplace_motivic} and \eqref{Laplace_padic}. The $\mathrm{GL}_2$-subrepresentation $V_{2m}$ of $\Sym^mV_2$ is, unsurprisingly, the kernel of $\Delta_m$.

\subsection{$F$-isocrystals on $X_\Gamma$}\label{Subsec_Fisoc_on_Xgamma}
We now want to be able to compare the Galois representation side provided by the étale cohomology and the $(\varphi,N)$-structure on the $F$-isocrystal. In \cite{Fal89}, \cite{FaltingsCrystalline} and \cite{AST_2002__279__185_0} Faltings gave a proof of Fontaine's \emph{crystalline and semistable conjectures} based on the work of Fontaine--Messing \cite{FM87} using the theory of almost étale extensions, while Tsuji \cite{Tsuji99} gave a proof generalizing the syntomic cohomology approach of Kato--Messing \cite{Kato-Messing_Syntomic}. In our context we can summarize their results in the following theorem.

\begin{theo}[Fontaine's semistable conjecture]\label{Theo: Faltings comparison}
    Let $\mathbb{L}_n$ be the $p$-adic sheaf on $X_M$ defined in Section \ref{Subsec: p-adic local systems}. There exists an $F$-isocrystal $\mathcal{V}_n$ on $X_M$ such that
    \begin{equation}
        D_{\mathrm{st}}(\Het(X_M\otimes \overline{\QQ},\mathbb{L}_n)^G)=\Hdr(X_M\otimes\Qp,\mathcal{V}_n)^G.
    \end{equation}
\end{theo}
In particular, there is a functorial map associating to the lisse $p$-adic sheaf $R_p(h^1({\mathcal{A}}))$ the $F$-isocrystal given by the relative de Rham cohomology $R^1\pi_{*}\Omega^\bullet_{\mathcal{A}/X_M}$. This then gives us an explicit description of the $F$-isocrystal $\mathcal{V}_n$ when we pass to the maximal unramified extension.

\begin{coro}
    Under the  analytic isomorphism of Theorem \ref{CerednikDrinfeld_padic_uniformization_2}, the pullback of $\mathcal{V}_n\otimes \QQ_{p^\mathrm{unr}}$ on $\mathcal{H}_p$ is given by the $F$-isocrystal $\mathcal{E}(V_n\{n/2\})$.
\end{coro}
\begin{proof}
Recall that the \v{C}erednik--Drinfeld theorem gives an isomorphism 
\begin{equation}
    X_{M,\mathbb{Q}_{p^\mathrm{unr}}}\cong \Gamma\setminus\left(\mathcal{H}_{p}\times (R/MR)^\times\right)\cong\coprod_{(\mathbb{Z}/M\mathbb{Z})^\times}\Gamma_{M}\setminus\mathcal{H}_p.
\end{equation}
    Let $\pi_{\Gamma_M}:\mathcal{H}_p\rightarrow \Gamma_{M}\setminus\mathcal{H}_p$ be the projection map.
    By the previous theorem, we associate $R_p(h^1(\mathcal{A}))$ to $R^1\pi_{*}\Omega^\bullet_{\mathcal{A}/X_M}$ and by Theorem \ref{Theo: F-isoc realization} we have that the pullback to the upper half-plane is given by 
    \begin{equation}
        \pi_{\Gamma_M}^*(R^1\pi_{*}\Omega^\bullet_{\mathcal{A}/X_M})\cong\mathcal{E}(M_2).
    \end{equation} Under the non-degenerate bilinear symmetric pairing on the $F$-isocrystal \eqref{symmetric_pairing_Fisocrystal} descending from the motivic pairing \eqref{symmetric_pairing_motive} we have that the $F$-isocrystal $\mathcal{E}(V_n\{n/2\})$ is isomorphic to the one cut out of $\Sym^mR^1\pi_{*}\Omega^\bullet_{\mathcal{A}/X_M}$ and isomorphic to the pullback $\pi^*_{\Gamma_M}(\mathcal{V}_n)$.
\end{proof}

\begin{rema}
    It is important to note that the $F$-isocrystal on the upper half-plane $\mathcal{H}_p$ associated to $\mathcal{V}_n$ can be constructed by passing to a finite extension of $\mathbb{Q}_p$. This isocrystal becomes isomorphic to $\mathcal{E}(V_n\{n/2\})$ only after a base change to the maximal unramified extension. From the fact that $\mathcal{H}_p$ is a Stein space, we obtain that the isocrystal $\mathcal{V}_n$ is given by a free vector bundle. The unramified extension is then needed to obtain an explicit horizontal basis for the Frobenius action.
\end{rema}

We will from now on work on a finite unramified extension of $\QQ_p$ where the $p$-adic uniformization of \v{C}erednik--Drinfeld holds. When no confusion arises, we denote the isocrystal on $X_M$ and on the upper half-plane $\mathcal{H}_p$ by the same symbol.

Given such an object, we can define the de Rham cohomology of general quotients of the upper half-plane.

\begin{defi}
    Let $\Gamma\subseteq \mathrm{GL}_2$ be a discrete and cocompact subgroup. If $\Gamma$ is torsion-free we define 
    \begin{equation}
        H^1_{\mathrm{dR}}(X_{\Gamma},\mathcal{V}_n):=\mathbb{H}^1(X_{\Gamma}, \mathcal{V}_n\otimes\Omega_{X_{\Gamma}}^{\bullet})
    \end{equation}
    where the complex $(\mathcal{V}_n\otimes\Omega_{X_{\Gamma}}^{\bullet})$ is induced by the integrable connection. If $\Gamma$ is not torsion-free, we consider a normal torsion-free subgroup of finite index $\Gamma'\subseteq\Gamma$ and we define
    \begin{equation}
        H^1_{\mathrm{dR}}(X_{\Gamma},\mathcal{V}_n):=H^1_{\mathrm{dR}}(X_{\Gamma'},\mathcal{V}_n)^{\Gamma/\Gamma'}
    \end{equation}
\end{defi}
In Section \ref{Sec_phiNmod_BTcocycles}, we will study the properties of these cohomology groups. In particular, the $F$-isocrystal structure of $\mathcal{V}_n$ will induce the structure of a filtered $(\varphi,N)$-module on $H^1_{\mathrm{dR}}(X_{\Gamma},\mathcal{V}_n)$. 
We then have a comparison isomorphism between the $p$-adic representations attached to $\mathbb{L}_n$ and the hypercohomology of the vector bundle with connection $\mathcal{V}_n$.
\begin{theo}
    Let $\Gamma$ be the discrete cocompact subgroup of $\mathrm{GL}_2$ associated to $X$ as in Section \ref{Sec_Shimuracurves}. The $p$-adic representation $\Het(X_M\otimes\overline{\QQ},\mathbb{L}_n)^G$ is semistable and we have a canonical (up to scaling) isomorphism of filtered $(\varphi,N)$-modules
    \begin{equation}
        D_{\mathrm{st},\QQ_{p^f}}(\Het(X_M\otimes\overline{\QQ},\mathbb{L}_n)^G)=H^1_{\mathrm{dR}}(X_{\Gamma},\mathcal{V}_n).
    \end{equation}
\end{theo}
\begin{proof}
    It follows from Theorem \ref{Theo: Faltings comparison} and \cite[Theorem 5.9]{IovitaSpiess}.
\end{proof}

One important property of this theorem, and a key element of its proof, is the compatibility between the symmetric pairings on the $p$-adic local system $\mathbb{L}_n$ \eqref{symmetric_pairing_p-adic_sheaf} and the $F$
-isocrystal $\mathcal{V}_n$ coming from the relative de Rham cohomology. This has indeed a motivic nature and comes from the pairing \eqref{symmetric_pairing_motive}. One instance of this compatibility is the fact that the pairing
\begin{equation}
    \Het(X_M\otimes\overline{\QQ},\mathbb{L}_n)\otimes \Het(X_M\otimes\overline{\QQ},\mathbb{L}_n)\rightarrow\QQ_{p}(-n-1)
\end{equation}
is mapped under Fontaine's functor to the pairing
\begin{equation}
    H^1_{\mathrm{dR}}(X_{\Gamma},\mathcal{V}_n)\otimes H^1_{\mathrm{dR}}(X_{\Gamma},\mathcal{V}_n)\rightarrow H^2_{\mathrm{dR}}(X_{\Gamma},\mathcal{V}_n\otimes\mathcal{V}_n)\rightarrow H^2_{\mathrm{dR}}(X_{\Gamma},\mathcal{O}_{X_\Gamma})[n]\cong\mathbb{Q}_{p^2}[n+1].
\end{equation}
This property will be used later to pass from dual exact sequences in the category of $p$-adic representations to the dual of exact sequences in the de Rham realizations.

Let $D$ be an effective reduced divisor on $X$ defined over $K$. Assume that $K/\QQ$ is nontrivial and unramified at $p$, that all the closed points $x_1,x_2,\dots,x_r\in|D|$ are defined over $K$.
We then have a Gysin exact sequence of étale cohomology groups
\begin{equation}\label{exact_sequence_gysin_before_comparison_Dst}
    e_{\Acute{e}t}:0\rightarrow\Het(X_M\otimes\overline{\QQ},\mathbb{L}_n)^G\rightarrow\Het(U\otimes\overline{\QQ},\mathbb{L}_n)^G\rightarrow\left(\bigoplus_{x\in q^{-1}(D)}(\mathbb{L}_n)_x(-1)\right)^G\rightarrow 0.
\end{equation}
Let $z_1,z_2,\dots,z_r\in\mathcal{H}_p(K_p)$ be points on the $p$-adic upper half-plane such that $\Gamma z_i =x_i$ under the $p$-adic uniformization of $X$ (Theorem \ref{CerednikDrinfeld_padic_uniformization_1}). 

\begin{theo}\label{comparison_theorem_extension_sequence}
    Assume that $x_1,x_2,\dots,x_r$ specialize to smooth distinct points of the special fiber $X_{\mathbb{F}_{p^2}}$. The exact sequence obtained from \eqref{exact_sequence_gysin_before_comparison_Dst} by applying the functor $D_{\mathrm{st},\QQ_{p^f}}$ is isomorphic to the sequence of filtered $(\varphi,N)$-modules
    \begin{equation}
        e_{\mathrm{dR}}:0\rightarrow \Hdr(X_{\Gamma},\mathcal{V}_n)\rightarrow \Hdr(X_{\Gamma}-D_{\Gamma},\mathcal{V}_n)\rightarrow\bigoplus_{z\in D_\Gamma}(\mathcal{V}_n)_z^{\Gamma_z}[1]\rightarrow 0
    \end{equation}
    where $\Gamma_z$ is the stabilizer of the point $z$. 
\end{theo}
\begin{proof}
    See \cite[Theorem 7.6]{AST_2010__331__179_0} and \cite[Theorem 5.13]{IovitaSpiess}.
\end{proof}
\subsubsection{$\QQ_{p^2}$-points on $\mathcal{H}_p$}

It will be useful to identify the set of $\mathbb{Q}_{p^2}$-points on $\mathcal{H}_p$ with the set of $\Qp$-algebra homomorphisms $\mathrm{Hom}(\mathbb{Q}_{p^2},M_2(\Qp))$. This will be useful when we describe Heegner points geometrically on $X$ and $p$-adic analytically on $X_\Gamma$.
\begin{lemm}\label{Qp2_points_padic_upperhalf}
    There is a bijection between $\mathrm{Hom}(\mathbb{Q}_{p^2},M_2(\mathbb{Q}_p))$ and $\mathcal{H}_p(\mathbb{Q}_{p^2})$.
\end{lemm}
\begin{proof}
 Every $\Psi\in \mathrm{Hom}(\mathbb{Q}_{p^2},M_2(\mathbb{Q}_p))$ defines an action of $\mathbb{Q}_{p^2}^\times$ on $\mathcal{H}_p(\mathbb{Q}_{p^2})$. The corresponding point $z_{\Psi}\in \mathcal{H}_p(\mathbb{Q}_{p^2})$ is defined to be the unique point such that
 \begin{equation}
     \Psi(a)\cdot \begin{pmatrix}
         z\\1
     \end{pmatrix}=a\begin{pmatrix}
         z\\1
     \end{pmatrix}
 \end{equation}
 for every $a\in \mathbb{Q}_{p^2}$. Conversely, for every point $z\in \mathcal{H}_p(\mathbb{Q}_{p^2})$ we can define the associated homomorphism $\Psi_z\in \mathrm{Hom}(\mathbb{Q}_{p^2},M_2(\mathbb{Q}_p))$ to be the linear transformation associated to multiplication by $\mathbb{Q}_{p^2}^\times$ on the projective coordinates of $z$. These two maps can be easily checked to be inverse to each other.
\end{proof}

Consider now a point $z\in \mathcal{H}_p(\mathbb{Q}_{p^2})$ and let $\Psi_z\in \mathrm{Hom}(\mathbb{Q}_{p^2},M_2(\mathbb{Q}_p))$. We want to compute the stalk of the isocrystal $\mathcal{E}(V_n\{n/2\})_{\mathbb{Q}_{p^2}}$ at the point $z$. This in particular will have the structure of a \emph{filtered Frobenius module} and as a vector space this coincides with $V_{n,\mathbb{Q}_{p^2}}=V_n\otimes{\mathbb{Q}_{p^2}}$. Consider the element $\mathrm{ev}_{z}\in V_{n,\mathbb{Q}_{p^2}}=\mathrm{Hom}(\mathcal{P}_n,\mathbb{Q}_{p^2})$ given by
\begin{equation}
    \mathrm{ev}_{z}(P(x,y)):=(P(x,y),(X-zY)^n)=P(z,1)
\end{equation}
with the pairing previously defined from the Cartan--Killing form \eqref{eq: Cartan-Killing forms}. This has the property
\begin{equation}\label{eq: action Q_p^2 on evaluation}
    (\Psi_z(a)\cdot \mathrm{ev}_{z})(P(x,y))=a^nP(z,1).
\end{equation}
To define the filtration, consider first the subspaces
\begin{equation}
    (V_{n,\mathbb{Q}_{p^2}})_i:=\{v\in V_{n,\mathbb{Q}_{p^2}}:\rho_1(\Psi_z(a))(v)=a^i\sigma(a)^{n-i}v\quad\forall a\in\QQ_{p^2}\}
\end{equation}
and then define
\begin{equation}
    \mathrm{Fil}^i(V_{n,\mathbb{Q}_{p^2}})_z:=\bigoplus_{j\geq i}(V_{n,\mathbb{Q}_{p^2}})_j.
\end{equation}
By \eqref{eq: action Q_p^2 on evaluation} it is then clear that $\mathrm{Fil}^n(V_{n,\QQ_{p^2}})_z$ is spanned by $\mathrm{ev}_z$. The \emph{Frobenius endomorphism} is given by 
\begin{equation}
\varphi_V\otimes \sigma.    
\end{equation}

\subsection{Heegner points and special cycles}\label{Sec_Heegner_cycles}
In this section we will discuss special cycles in $\mathrm{CH}^{m+1}(\mathcal{M}_n)$ arising from abelian surfaces with complex multiplication. Under the \v{C}erednik--Drinfeld $p$-adic uniformization, we will also study their characterization on the $p$-adic upper half-plane. We will follow the construction of \cite[Sec.~8]{IovitaSpiess}.

Recall that we want to construct interesting classes in $\mathrm{CH}^{m+1}(\mathcal{M}_n)$ or, as explained in Section \ref{Subsec_biextensions}, construct trivial $p$-adic representations in the $p$-adic realization of motives $(\mathcal{A}_D^m,\varepsilon_n)$ for certain reduced effective divisors $D$ on $X_M$. We will define these classes using special CM abelian surfaces. 

\begin{defi}
    Let $A$ be an abelian surface with QM by $\mathcal{R}^{\mathrm{max}}$. The abelian surface is said to have \emph{complex multiplication} (CM) if $\mathrm{End}_{\mathcal{R}^{max}}(A)\neq \ZZ$. In this case $\mathrm{End}_{\mathcal{R}^{max}}(A)$ is an order $\mathcal{O}$ in an imaginary quadratic number field.
    A closed point on $X$ is called \emph{CM} if it can be represented by a triple $(A,\iota,C)$ where $A$ has complex multiplication. It is furthermore called a \emph{Heegner point} if $(A,\iota,C)$ is $CM$ by an order $\mathcal{O}$ and $C$ is $\mathcal{O}$-stable.
\end{defi}

We will now fix a number field $K$ satisfying certain prescribed properties that will be key in the construction of the Chow classes.

\begin{hypo}[Heegner]\label{hypo: heegner}
Let $K$ be an imaginary quadratic field of discriminant $D_K$ satisfying the following properties:
    \begin{itemize}
        \item $(D_K,N)=1$,
        \item all prime divisors of $N^-p$ are \emph{inert} in $K$,
        \item all prime divisors of $N+$ are \emph{split} in $K$.
    \end{itemize}
\end{hypo}

Consider now an abelian surface $A$ with CM by the maximal order $\mathcal{O}_K$. Thanks to the splitting behavior of the primes in $K$ we obtain
\begin{equation*}
    \mathrm{End}(A)\cong \mathcal{O}_K\otimes\mathcal{R}^{\max}\cong M_2(\mathcal{O}_K).
\end{equation*}
In particular, fixing an isomorphism $\mathrm{End}(A)\cong M_2(\mathcal{O}_K)$, we get an isomorphism
\begin{equation}
    A\cong E\times E
\end{equation}
where $E$ is an elliptic curve with CM, defined over the Hilbert class field $H$ of $K$, and $\mathrm{End}(E)\cong \mathcal{O}_K$. As usual, we fix an isomorphism between the endomorphism ring and the maximal order.
The special rigid structure of $A$ is reflected in its associated motive. 
From the identifications of $\mathrm{End}(A)_{\QQ}=K\otimes \mathcal{R}_{\mathrm{max}}=M_2(K)=K\otimes M_2(\QQ)$ and $A=E\times E$ we can explicitly describe the action of the endomorphisms on the motives. By the \emph{K\"unneth decomposition}
\begin{equation}
    h^1(A)=h^1(E\times E)=h^1(E)\otimes_{\QQ}\QQ^2,
\end{equation}
where $K$ acts on $h^1(E)$ and $M_2(\QQ)$ acts on $\QQ^2$. Considering the second piece of the motive of $A$ and applying the decomposition once again we obtain 
\begin{equation}
    h^2(A) = \wedge^2h^1(A) =\wedge^2 (h^1(E) \otimes_{\mathbb{Q}} \mathbb{Q}^2) =(h^2(E)\otimes \mathrm{Sym}^2(\mathbb{Q}^2) \oplus (\mathrm{Sym}^2 h^1(E) \otimes \wedge^2\mathbb{Q}^2).
\end{equation}
Here the matrix group $M_2$ acts on the last summand by the determinant, which shows how the action of $\mathcal{B}^*$ cuts out, in the notation of \eqref{motive_trivial_quaternion_action}, the part
\begin{equation}
    h^2(A)_-=\Sym^2(h^1(E)).
\end{equation}
Furthermore, since $E$ has CM by $\mathcal{O}_K$, $h^1(E)$ acquires an action of $K$ and in particular the base change to $K$ will decompose into two summands
\begin{equation}
    h^1(E)\otimes_{\mathbb{Q}}K=M(\psi)\oplus M(\bar{\psi})
\end{equation}
where $M(\psi),M(\bar{\psi})$ are the motives associated to the Hecke character $\psi$ of $H$ attached to $E$ and its conjugate as in \cite[Ch.~1]{Schappacher1988-br}. From the fact that $\psi\bar{\psi}=N_{K/\QQ}$, the symmetric square is then given by
\begin{equation}\label{motivic_decomposition_Symh1(E)}
    \Sym^2(h^1(E))\otimes_{\QQ}K=M(\psi^2)\oplus \mathbb{1}(-1)\oplus M(\bar{\psi}^2).
\end{equation}
Consider the cycle defined by
\begin{equation}
    y:=[\Gamma_{\sqrt{D_K}}]+D_K[\{O\}\otimes E]-[ E\times \{O\}]\in CH^1(E\times E)
\end{equation}
where $\Gamma_{\sqrt{D_K}}$ is the graph of the endomorphism $\sqrt{D_K}$ in $\mathrm{End}(E)$. \cite[Sec.~8]{IovitaSpiess} shows that $y\in \mathrm{CH}^1(A,\epsilon_2)$ and that it lands in the $\mathbb{1}$-part of \eqref{motivic_decomposition_Symh1(E)} under the cycle class map.

Let $t$ be the number of prime factors of $N$ and let $h$ be the class number of $K$. Consider the following groups:
\begin{itemize}
    \item $\mathcal{W}\cong(\ZZ/2\ZZ)^t$, the subgroup generated by the \emph{Atkin--Lehner involutions} $\omega_l\in \mathrm{Aut}(X_{H})$ for the primes $l\mid N$,
    \item $\Delta=\mathrm{Pic}(\mathcal{O}_K)$, identified with $\mathrm{Gal}(H/K)$ via the Artin map.
\end{itemize}
By \cite[Lemma 2.5]{BertoliniDarmon_HeegnerMumfordTate} there are precisely $2^th$ Heegner points with CM by $\mathcal{O}_K$ which are defined over the Hilbert class field $H$ of $K$ and the action of $\mathcal{W}\times\Delta$ on this set is free and transitive.

In order to construct the desired cycle classes in $\mathrm{CH}^{m+1}(\mathcal{M}_n)$ we need once again to pass through the fine moduli scheme $X_M$. Let $P$ be a closed Heegner point on $X_H$ and let $\Tilde{P}$ be a closed point in the fiber $q^{-1}(P)$ in $(X_M)_H$. The fiber $\mathcal{A}_{\Tilde{P}}$ above $\Tilde{P}$ is an abelian surface with CM by $\mathcal{O}_K$. We can then consider $y_{\Tilde{P}}\in \mathrm{CH}^1(\mathcal{A}_{\Tilde{P}},\epsilon_2)$ as defined above. For an abelian surface with CM, the cycle class map factors through algebraic equivalence; in particular we could modify the cycle $y_{\Tilde{P}}$ by any element in $\mathrm{Pic}^0(\mathcal{A}_{\Tilde{P}})$. We choose the representatives 
\begin{equation}
    z_{\Tilde{P}}\in[y_{\Tilde{P}}]\in \mathrm{NS(\mathcal{A}_{\Tilde{P}})}=\mathrm{Pic}(\mathcal{A}_{\Tilde{P}})/\mathrm{Pic}^0(\mathcal{A}_{\Tilde{P}})
\end{equation}
for every $\Tilde{P}$ in such a way that they are compatible with the $G$-action, i.e.
\begin{equation}\label{compatibility_Gaction}
    g_*(z_{\Tilde{P}})=z_{g(\Tilde{P})}.
\end{equation}
\begin{defi}\label{Defi_Heegner_classes}
    Define the cycle class $y_{P}=y_{P}^{(2)}\in \mathrm{CH}^2((\mathcal{M}_2)_H)$ to be the image of $z_{\Tilde{P}}$ under 
    \begin{equation}
        \mathrm{CH}^1(\mathcal{A}_{\Tilde{P}},\epsilon_2)\xrightarrow{(p_G\circ\iota_{\Tilde{P}})_*}\mathrm{CH}^2((\mathcal{M}_2)_H)
    \end{equation}
    where $\iota_{\Tilde{P}}:\mathcal{A}_{\Tilde{P}}\hookrightarrow \mathcal{A}_H$. For arbitrary even $n\geq 2$, first consider the $m$-fold product of cycles under the projector $\epsilon_n$ as defined in \eqref{projector_en} 
    \begin{equation}
        z_{\Tilde{P}}^{(n)}=({\epsilon_n})_*(z_{\Tilde{P}}\times\cdots\times z_{\Tilde{P}})
    \end{equation}
    and then we define the cycle class $y_{P}^{(n)}\in \mathrm{CH}^{m+1}((\mathcal{M}_n)_H)$ to be the image of $z_{\Tilde{P}}^{(n)}$ under 
    \begin{equation}
        \mathrm{CH}^m(\mathcal{A}_{\Tilde{P}}^m,\epsilon_n)\xrightarrow{(p_G\circ\iota_{\Tilde{P}})_*}\mathrm{CH}^{m+1}((\mathcal{M}_n)_H).
    \end{equation}
\end{defi}
Thanks to the compatibility under the $G$-action \eqref{compatibility_Gaction}, the definition of $y_{P}$ and $y_{P}^{(n)}$ is independent of the point $\Tilde{P}$, but still depends on the set of compatible classes $z_{\Tilde{P}}$. 

\subsubsection{Heegner points on $\mathcal{H}_p$}\label{Subsec: Heegner points}
We briefly recall the description of $p$-adic analytic Heegner points on $\mathcal{H}_p$ following \cite{BertoliniDarmon_Heegner_padicLfunctions} and \cite{IovitaSpiess}. 
\begin{defi}
    An embedding $\psi:K\rightarrow B$ is called \emph{optimal} if $\psi(K)\cap R=\psi(\mathcal{O}_K[1/p])$. The group $\Gamma$ acts by conjugation on the set of optimal embeddings and we denote by $\mathrm{emb}(\mathcal{O}_K,R)$ the set of conjugacy classes $[\psi]$.
\end{defi}
 The set $\mathrm{emb}(\mathcal{O}_K,R)$ is endowed with an action of $\Delta$ and \cite[Theorem 5.3]{BertoliniDarmon_Heegner_padicLfunctions} gives a bijection between the set of Heegner points on $X_H$ and $\mathrm{emb}(\mathcal{O}_K,R)$ compatible with the $\Delta$-action. Fix an embedding $H\hookrightarrow \Cp$ and let $v|p$ be the corresponding place of $H$. Since $p$ is inert in $K$ and $p\mathcal{O}_K$ is totally split in $H$, we then identify $K_p$ and $H_v$ with $\mathbb{Q}_{p^2}$. By Lemma \ref{Qp2_points_padic_upperhalf}, we can identify the classes in $\mathrm{emb}(\mathcal{O}_K,R)$ with $K_p$-points of $X$ via
 \begin{equation}
     \mathrm{emb}(\mathcal{O}_K,R)\hookrightarrow\Gamma\backslash\mathrm{Hom}(K_p,M_2(\Qp))=X_{\Gamma}(K_p).
 \end{equation}
 A Heegner point $P\in X_{\Gamma}(K_p)$ lies in the image of $\mathrm{emb}(\mathcal{O}_K,R)$ since the corresponding embedding $\Psi_{P}$ can be defined by looking at the endomorphism ring of the associated CM abelian surface and at its reduction modulo $p$
 \begin{equation}
     \psi_{P}:\mathcal{O}_K=\mathrm{End}_{R_{\mathrm{max}}}(\mathcal{A}_{P})\hookrightarrow \mathrm{End}(\mathcal{A}_{P}\otimes \mathbb{F}_{p^2}).
 \end{equation}
 By the work of \v{C}erednik--Drinfeld \cite{Boutot1991UniformisationPD}, we have $\mathrm{End}(\mathcal{A}_{P}\otimes \mathbb{F}_{p^2})[1/p]=R[1/p]$. This map is an optimal embedding by \cite[Prop. 7.3]{GZ86}. See \cite{BertoliniDarmon_Heegner_padicLfunctions} for the complete details.

 \subsection{Heegner biextension}\label{sec: Heegner biextension}
 
Let $P$ be a Heegner point on $X$ whose complex multiplication is given by the maximal order of an imaginary quadratic field $K$ of discriminant $D_K$. The point $P$ is defined over the Hilbert class field $H$ of $K$. We fix an embedding of $H$ into $\mathbb{Q}_{p^2}$; this fixes a choice of place $v\vert p$ of $H$, and identifies $P$ with a point of $X_{\Gamma}(\mathbb{Q}_{p^2}).$ Let $\psi:K\rightarrow B$ be an optimal embedding corresponding to a point in $\mathcal{H}_p$ above $P$ as in Lemma \ref{Qp2_points_padic_upperhalf}. Let $z_{\tilde{P}}\in \mathrm{CH}^m(\mathcal{A}^m_{\tilde{P}},\epsilon_n)$ be the Heegner class defined in Definition \ref{Defi_Heegner_classes}. Let $P_{\psi}(x,y)\in\mathcal{P}_2$ be the homogeneous polynomial in two variables defined by
\begin{equation}
    P_{\psi}(x,y)=P_{\psi(\sqrt{D_K})}(x,y)=\mathrm{tr}\left(\psi\left(\sqrt{D_K}\right)\begin{pmatrix}
       x \\ y 
    \end{pmatrix}\begin{pmatrix}
        y &-x
    \end{pmatrix}\right)
\end{equation}
as in the isomorphism described in Lemma \ref{Lemm_trace0_homogeneous_polynomials}.

\begin{lemm} \label{lemm: explicit polynomials}
    Let $w_{\psi}, \overline{w_{\psi}} $ be the two points in $\mathcal{H}_p(\mathbb{Q}_{p^2})$ fixed by the action of $\psi(K)$. Then
    \begin{equation}
        P_\psi(x,y) = -\frac{2\sqrt{D_K}}{w_{\psi}-\overline{w_{\psi}}}(x-w_{\psi}y)(x-\overline{w_{\psi}}y).
    \end{equation}
\end{lemm}
\begin{proof}
    This follows from the standard theory of quadratic forms. 
    Let $\psi(\sqrt{D_K})= \begin{pmatrix}
        a & b \\ c & d
    \end{pmatrix}$ be the matrix representation in $M_2(\Qp)$. We then have 
    \begin{equation}
        P_{\psi}(x,y)=-cx^2+(a-d)xy+by^2.
    \end{equation}
    The fixed points $w_{\psi},w_{\overline{\psi}}$ are the roots of $P_{\psi}$; they have eigenvalues $\pm\sqrt{D_K}$ and therefore
    \begin{equation}
        cw_{\psi}+d=\sqrt{D_K},\quad c\overline{w_{\psi}}+d=-\sqrt{D_K}.
    \end{equation} 
    The associated polynomial is equal to
    \begin{equation}
        P_\psi(x,y)=-\frac{\sqrt{D_K}-(-\sqrt{D_K})}{w_{\psi}-\overline{w_{\psi}}}(x-w_{\psi}y)(x-\overline{w_{\psi}}y).
    \end{equation}
\end{proof}
\begin{lemm}
The composition of the cycle class map
\begin{equation}
cl:\mathrm{CH}^m(\mathcal{A}^m_{\tilde{P}},\epsilon_n)\rightarrow \mathbb{L}_{n,P}(m)
\end{equation}
with the canonical isomorphisms of $(\varphi,N)$-modules 
\begin{equation}
    D_{\mathrm{st},\QQ_{p}^\mathrm{unr}}(\mathbb{L}_n(m)_{\tilde{P}})=(\mathcal{V}_n)_\psi[-m]
\end{equation}
sends $y_{P}^{(n)}$ to the element \begin{equation}(-,P^m_{\psi}(x,y)) = P_{\psi}^m(X,Y) \in V_n=\mathcal{P}_n^\vee.\end{equation}
\end{lemm}
\begin{proof}
    See \cite[Lemma 8.4]{IovitaSpiess}.
\end{proof}

We can now define the \emph{Heegner biextension} we will study. Let $K_1,K_2$ be two imaginary quadratic fields of coprime discriminants satisfying the Heegner hypothesis \ref{hypo: heegner} and let $\psi_i\in \mathrm{emb}(\mathcal{O}_{K_i},R)$, for $i=1,2$, be optimal embeddings, with corresponding Heegner points $P_{\psi_i}$. These points are defined over the Hilbert class fields $H_i$. Let $K=K_1K_2$ be the compositum of the two quadratic extensions and let $F$ be the totally real intermediate field
\begin{equation}
\begin{tikzcd}
& H \arrow[d, no head] \arrow[rd, no head] &                                          \\
H_1 \arrow[d, no head] \arrow[ru, no head]  & K \arrow[d, no head]                     & H_2 \arrow[d, no head]                      \\
K_1 \arrow[ru, no head] \arrow[rd, no head] & F \arrow[d, no head]                     & K_2 \arrow[lu, no head] \arrow[ld, no head] \\
    & \QQ   &   
\end{tikzcd}
\end{equation}
where $[H_i:K_i]=h_i$ and $[H:F]=2h_1h_2$. Complex conjugation gives a dihedral action on $\Gal(H_i/K_i)$
\begin{equation}
    \Gal(H_i/\QQ)\cong\Gal(H_i/K_i)\rtimes\Gal(K_i/\QQ)
\end{equation}
By the Heegner hypothesis, $p$ is inert in $K_i$; this implies that $p\mathcal{O}_{K_i}$ is totally split in the Hilbert class field $H_i$. The total number of places above $p$ in $H$ is $2h_1h_2$ and the Galois group $\Gal(H/\QQ)$ acts transitively on the set of places above $p$, giving an orbit decomposition
\begin{equation}\label{eq: orbit decomposition}
    \{v|p\; \text{in }H\}=\Gal(H/K)\cdot v\sqcup \Gal(H/K)\tau\cdot v
\end{equation}
for any $\tau\in \Gal(H/\QQ)$ that does not act trivially on $F$. There are two places of $F$ above $p$, and $\tau_{|F}$ swaps them. Observe that exactly one of $\tau_{|K_1},\tau_{|K_2}$ is nontrivial. 

The $p$-adic uniformization of \v{C}erednik--Drinfeld relies on the choice of a place $v$ above $p$ among the $2h_1h_2$ described.

Consider now the Heegner classes $z_{\overline{P}_i}\in \mathrm{CH}^m(\mathcal{A}^m_{\tilde{P}},\epsilon_n)$.
We take the divisors
\begin{equation}\label{eq: support heegner divisor}
    D_{\psi_i}=(P_{\psi_i})+(P_{\overline{\psi}_i})\quad \text{for }i=1,2
\end{equation}
and the cycle class maps
\begin{align}\label{eq: cycle class heegner divisors}
    \operatorname{cl}_{\psi_i}:\Qp&\rightarrow \left(\mathbb{L}_n\right)_{P_{\psi_i}}(m)\oplus\left(\mathbb{L}_n\right)_{P_{{\overline{\psi}_i}}}(m)\\
    1&\mapsto \left(\mathrm{cl}(z_{P_{\psi_i}}^{(n)}),(-1)^{m+1}\mathrm{cl}(z_{P_{\overline{\psi}_i}}^{(n)})\right)\qquad\text{for }i=1,2.\nonumber
\end{align}
The interplay between complex conjugation and the Atkin--Lehner involution will play an important role in Section \ref{Sec_GKZConjecture}. 
\begin{rema}\label{rem: atkin-lehner and complex conjugation}
    The point $P_{\overline{\psi}_i}$ corresponds to $\omega_p(\overline{P}_{\psi_i})$ where $\omega_p$ is the Atkin--Lehner involution and $\overline{P}_{\psi_i}$ denotes its complex conjugate. See \cite{Boutot1991UniformisationPD}. To see this, consider the fixed place $v$ above $p$ in $H_i$, which gives
    \begin{equation*}
    X(H_i)\xhookrightarrow{v}X(H_{i,v})^{an}\cong ( \Gamma\backslash\mathcal{H}_p)(\QQ_{p^2}).
    \end{equation*}
    Let $\tau\in D_v\subset \Gal(H_i/\QQ)\cong \Gal(H_i/K_i)\rtimes\Gal(K_i/\QQ)$ be the nontrivial element of the decomposition group of $v$, which has order 2. In particular, $\tau$ projects to complex conjugation on $\Gal(K_i/\QQ)$. Let $P\in X(H_i)$, and let $P_v$ be its image in $( \Gamma\backslash\mathcal{H}_p)(\QQ_{p^2})$. We have the following relation
    \begin{equation}
        ({}^\tau P)_v=\omega_p{}^{\sigma}(P_v)
    \end{equation}
    where $\sigma\in \Gal(\QQ_{p^2}/\QQ_p)$ is the nontrivial automorphism. The action on the divisor $D_{\psi_i}$ is then given by
    \begin{equation}
        {}^\tau D_{\psi_i}=\omega_p(P_{\overline{\psi}_i}+P_{\psi_i}).
    \end{equation}
\end{rema}

\begin{lemm}
    Let $z_i,\overline{z}_i$ be the points on $\mathcal{H}_p$ corresponding to the optimal embeddings $\psi_i,\overline{\psi}_i$. Under the reduction map modulo $p$, the two points specialize to the same vertex and the cycle class map defines a morphism of filtered $\varphi$-modules
    \begin{align}
        \mathrm{cl}_{\psi_i}:\QQ_{p}^\mathrm{unr}&\rightarrow \left(V_n\right)_{z_i}[-m]\oplus\left(V_n\right)_{\overline{z}_i}[-m]
    \end{align}
    such that $Q_i:=\mathrm{cl}_{\psi_i}(1)$ satisfies
    \begin{equation}
        (Q_i)_{z_i}+(Q_i)_{\overline{z}_i}=0.
    \end{equation}
\end{lemm}
\begin{proof}
    See \cite[Theorem 9.2]{IovitaSpiess}.
\end{proof}
We can finally define the \emph{Heegner biextension} arising from the cycle classes just described, which will play a pivotal role in the definition of the $p$-adic higher Green functions.
\begin{defi}
    Let $E_{\psi_1,\psi_2}$ be the biextension associated to the points $P_{\psi_1}$ and $P_{\psi_2}$, i.e., the biextension defined in Definition \ref{defi: Gal biextension for two maps} by taking $\varphi_i = \mathrm{cl}_{\psi_i},$ for $i \in \{1,2\}.$ We call $E_{\psi_1,\psi_2}$ the \emph{Heegner biextension}.
\end{defi}

\section{de Rham cohomology and Bruhat--Tits cocycles}\label{Sec_phiNmod_BTcocycles}

The computation of the local $p$-adic contribution to the height of Heegner cycles is given in terms of the explicit filtered $(\varphi, N)$-structure on the cohomology of Mumford curves. As before, let $\Gamma$ be the units of norm $1$ in $R$, and $X_{\Gamma}$ be the associated Mumford curve. In this section we recall the structure of $H^1_{\mathrm{dR}}(X,\mathcal{V}_n)$ as a $(\varphi,N)$-module following \cite{IovitaSpiess} and \cite{MasdeuCMcycles}.
\begin{equation}
    \Hdr(X_{\Gamma},\mathcal{V}_n),\quad \Hdr(U,\mathcal{V}_n),\quad\Hdr(X_{\Gamma},Z,\mathcal{V}_n),\quad\Hdr(U,Z,\mathcal{V}_n)
\end{equation} where $U\subseteq X_{\Gamma}$ is an open set and $Z\hookrightarrow X_{\Gamma} $ is a closed subscheme contained in $U$. 
When $\Gamma$ contains torsion, these groups are defined as follows: pick a normal subgroup $\Gamma' \subset \Gamma$ which is torsion-free. Let $\pi: X_{\Gamma'} \longrightarrow X_{\Gamma}$ be the projection, $U' = \pi^{-1}(U)$ and $ Z' = \pi^{-1}(Z)$, and define \begin{align} 
   \Hdr(U,Z , \mathcal{V}_n)  &\vcentcolon = \Hdr(U', Z',\mathcal{V}_n)^{\Gamma/\Gamma'}. \end{align}
   These groups do not depend on the choice of $\Gamma'.$
For the remainder of the paper, fix the choice of the Iwasawa branch of the $p$-adic logarithm $\log_p: \mathbb{C}_p^{\times} \longrightarrow \mathbb{C}_p.$
\subsection{The $(\varphi,N)$-module structure of $H^1_{dR}$}
 Assume for now that $\Gamma$ is torsion-free. Then the Mumford curve $X_{\Gamma}$ over $\mathbb{Q}_p^{\mathrm{ur}}$ is a smooth projective curve with a semistable model $\mathfrak{X}_{\Gamma}$. 
Let $C_1,\dots,C_r$ be the irreducible components of the special fiber $C$ of $\mathfrak{X}_{\Gamma}$. Let $\mathfrak{G}=(\mathfrak{V}(\mathfrak{G}),\mathfrak{E}(\mathfrak{G}))$ be the oriented intersection graph of $C$. Consider the reduction map
\begin{equation}
    \mathrm{red}:X_{\Gamma}^{\mathrm{an}}\rightarrow C(\overline{\mathbb{F}}_p)
\end{equation}
and define the admissible cover $\{U_v\}_{v\in\mathfrak{V}}$ where $U_{v}=\mathrm{red}^{-1}(C_v)$. For every edge $e\in \mathfrak{E}$ denote by $s(e)$ and $t(e)$ the source and target of $e$. We can associate to each edge $e$ a wide open annulus $A_e$ given by
\begin{equation}
    A_e=\mathrm{red}^{-1}(x_e)
\end{equation}
where $x_e\in C_{s(e)}\cap C_{t(e)}$ is the point associated to $e$. 

 Let $ D = (\tilde{z}_1) + \cdots + (\tilde{z}_r)$ and $Z = (\tilde{w}_1) + \cdots+ (\tilde{w}_s)$ be disjoint divisors in $X_{\Gamma}$ such that each of the points $\tilde{z}_i$ and $\tilde{w}_j$ reduces to a smooth point in $\mathfrak{X}_{\Gamma}.$ We will denote by $U$ the open subscheme $X_{\Gamma} - D,$ and by 
 \begin{equation}
 i: Z\hookrightarrow X_{\Gamma}
 \end{equation}
 the closed subscheme associated with $Z$. Our aim is to describe the $(\varphi,N)$-module structure on the relative de Rham cohomology group $\Hdr(U,Z, \mathcal{V}_n)$.

Recall that $\Hdr(U,Z,\mathcal{V}_n)$ is defined as follows: Let $\Omega_{(U,Z)}^\bullet(\mathcal{V}_n)[1]$ be the cone associated to the morphism of complexes 
\begin{equation}
i^*: \Omega_{X_{\Gamma}}^\bullet(\log(D)) \otimes \mathcal{V}_n\rightarrow i_*(\Omega_Z^\bullet\otimes i^*\mathcal{V}_n).
\end{equation}
Then $\Hdr(U,Z,\mathcal{V}_n)$ is the hypercohomology of the complex of sheaves $\Omega_{(U,Z)}^\bullet(\mathcal{V}_n).$ 

For each $v\in \mathfrak{V},$ let $U_{v,D}$ denote the wide open $U_v\backslash |D|$. The collection $(U_{v,D})_{v\in \mathfrak{V}}$ is an admissible covering of $U$. Computing $\Hdr(U,Z,\mathcal{V}_n)$ by \v{C}ech hypercohomology with this choice of covering, each cohomology class is represented by a cocycle 
\begin{equation}
\left((\omega_v)_{v\in \mathfrak{V}},\alpha, (f_e)_{e\in \mathfrak{E}} \right),
\end{equation}
for $\omega_v\in H^0(U_{v}, \Omega_{U_v}^1(\log(D))\otimes \mathcal{V}_n), \alpha \in H^0(Z, i^*\mathcal{V}_n), f_{e}\in H^0(A_e, \mathcal{V}_n)$ which satisfy \begin{equation}\omega_{v_1}\vert_{A_e} - \omega_{v_2}\vert_{A_e} = df_e \quad \text{ for every } e=(v_1,v_2)\in \mathfrak{E}.\end{equation} A representative cocycle for a cohomology class is well defined up to the addition of
\begin{equation} \label{eqn: rel cohomology relation} \left((dg_v)_{v\in \mathfrak{V}}, (g_v)\vert_Z, (g_{s(e)} - g_{t(e)})_{e\in \mathfrak{E}} \right)\quad \text{for } g_v\in H^0(U_{v,D},\mathcal{V}_n). \end{equation} This implies that the map \begin{equation}\gamma_{U,Z} : \Hdr(U,Z,\mathcal{V}_n) \longrightarrow \ker(H^1_{\mathfrak{V},D}\rightarrow H^1_{\mathfrak{E}}) \end{equation} given by \begin{equation}\left((\omega_v)_{v\in \mathfrak{V}},\alpha, (f_e)_{e\in \mathfrak{E}} \right) \mapsto (\omega_v)_{v\in \mathfrak{V}} \end{equation} is well-defined and surjective, where \begin{equation}H_{\mathfrak{V},D}^i = \bigoplus_{v\in \mathfrak{V}}H_{dR}^i(U_{v,D},\mathcal{V}_n),\quad H^i_{\mathfrak{E}} = \bigoplus_{e\in \mathcal{E}}H_{dR}^i(A_e,\mathcal{V}_n).\end{equation} The group $\ker(\gamma_{U,Z})$ is generated by elements of the form \begin{equation} \left((0)_{v\in \mathfrak{V}}, \alpha, (f_e)_{e\in \mathfrak{E}} \right) \quad \text{such that } df_e = 0,\end{equation} modulo elements of the form in (\ref{eqn: rel cohomology relation}), under the condition that $dg_v = 0$ for all $v\in \mathfrak{V}.$ Hence the kernel of $\gamma_{U,Z}$ is naturally identified with the quotient \begin{equation}\left( (H^0_{\mathfrak{E}})^- \oplus H^0(Z, i^*\mathcal{V}_n)\right)/H^0_{\mathfrak{V},D}.\end{equation}
Here $(H^0_{\mathfrak e})^-$ denotes the edge cochains which change sign when the orientation of an edge is reversed. We will denote this identification by $\iota_{U,Z}$ and note that we have an exact sequence 
\begin{equation}\label{eqn: general Meyer-Vietoris}
    0 \rightarrow \left( (H^0_{\mathfrak{E}})^- \oplus H^0(Z, i^*\mathcal{V}_n)\right)/H^0_{\mathfrak{V},D} \xrightarrow{\iota_{U,Z}} \Hdr(U,Z,\mathcal{V}_n) \xrightarrow{\gamma_{U,Z}}  \ker(H^1_{\mathfrak{V},D}\rightarrow H^1_{\mathfrak{E}}) \rightarrow 0.
\end{equation}
Consider the retraction map \begin{equation}P_{U,Z}:\Hdr(U,Z,\mathcal{V}_n) \longrightarrow  \left((H^0_{\mathfrak{E}})^- \oplus H^0(Z, i^*\mathcal{V}_n)\right)/H^0_{\mathfrak{V},D} \end{equation} defined on representatives by \begin{equation}\left((\omega_v)_{v\in \mathfrak{V}},\alpha, (f_e)_{e\in \mathfrak{E}} \right) \mapsto \left( (f_e - (F_{s(e)} - F_{t(e)}))_{e\in \mathfrak{E}}, \alpha - (F_v)\vert_Z \right),\end{equation} where $F_v$ is a choice of Coleman primitive of $\omega_v$ on $U_{v,D}$ with respect to the fixed choice of $p$-adic logarithm, which is well-defined up to constant sections of $\mathcal{V}_n\vert_{U_{v,D}}.$ This defines a section \begin{equation}T_{U,Z} : \ker\left(H^1_{\mathfrak{V},D} \rightarrow H^1_{\mathfrak{E}} \right) \longrightarrow \Hdr(U,Z,\mathcal{V}_n)\end{equation} by \begin{equation}\alpha \mapsto \beta - \iota_{U,Z}(P_{U,Z}(\beta)),\end{equation} where $\beta\in \Hdr(U,Z,\mathcal{V}_n)$ is any element satisfying $\gamma_{U,Z}(\beta) = \alpha. $\\ Denote by \begin{equation} \varphi_1 :\ker(H^1_{\mathfrak{V}}\rightarrow H^1_{\mathfrak{E}})  \longrightarrow  \ker(H^1_{\mathfrak{V}}\rightarrow H^1_{\mathfrak{E}})\end{equation} and \begin{equation}\varphi_2: \left( (H^0_{\mathfrak{E}})^- \oplus H^0(Z, i^*\mathcal{V}_n)\right)/H^0_{\mathfrak{V},D} \longrightarrow \left( (H^0_{\mathfrak{E}})^- \oplus H^0(Z, i^*\mathcal{V}_n)\right)/H^0_{\mathfrak{V},D}\end{equation} the respective natural Frobenius actions. The Frobenius action on $\Hdr(U,Z,\mathcal{V}_n)$ is defined by \begin{equation}\varphi(\omega) = \iota_{U,Z}(\varphi_2(P_{U,Z}(\omega))) + T_{U,Z}(\varphi_1(\gamma_{U,Z} (\omega))) \quad \text{for } \omega\in \Hdr(U,Z,\mathcal{V}_n).\end{equation}
Given $e\in \mathfrak{E}$, there is a natural residue map \begin{equation}\mathrm{Res}_e: \Hdr(A_e,\mathcal{V}_n^{an}) \longrightarrow H_{dR}^0(A_e,\mathcal{V}_n^{an}).\end{equation} The monodromy operator is defined as \begin{equation} \label{eqn: monodromy def}N(\omega) \vcentcolon =  \iota_{U,Z}\left(\left((\mathrm{Res}_e(\omega\vert_{A_e}))_{e\in \mathfrak{E}}, 0 \right)\right) \quad \text{for } \omega \in \Hdr(U,Z,\mathcal{V}_n).\end{equation}
\begin{prop}\label{Prop: slope decomposition de Rham cohomology}
    The $(\varphi,N)$-module $\Hdr(U,Z,\mathcal{V}_n)$ admits a slope decomposition \begin{equation}
    \Hdr(U,Z,\mathcal{V}_n) =  \Hdr(U,Z,\mathcal{V}_n)_m \oplus  \Hdr(U,Z,\mathcal{V}_n)_{m+1}
    \end{equation} and $\mathrm{im}(\iota_{U,Z}) =  \Hdr(U,Z,\mathcal{V}_n)_{m}$, $\mathrm{im}(T_{U,Z}) =  \Hdr(U,Z,\mathcal{V}_n)_{m+1}$.

\end{prop}
\begin{proof}
See \cite[Appendix 10]{IovitaSpiess}.
\end{proof}

\subsection{Pulling back to $\mathcal{H}_p$}

By pulling back to $\mathcal{H}_p$, the decomposition of $ \Hdr(U,Z,\mathcal{V}_n)$ takes a more explicit combinatorial form, which allows us to define a $(\varphi, N)$-module for $\Gamma$ containing torsion. For now, assume as before that $\Gamma$ is torsion-free. 

Let $\mathcal{H}_p \vcentcolon = \mathbb{P}^1(\mathbb{C}_p) \backslash \mathbb{P}^1(\mathbb{Q}_p)$ denote the $p$-adic upper half-plane. It is a rigid analytic space with an action of $\mathrm{GL}_2(\mathbb{Q}_p)$ by M\"obius transformations. 

Denote by $\mathcal{T}_p  = (\mathcal{T}_p^0, \mathcal{T}_p^1)$ the Bruhat--Tits tree with vertex and oriented edge sets $\mathcal{T}_p^0$ and $\mathcal{T}_p^1,$ respectively. It is equipped with the usual action of $\mathrm{GL}_2(\mathbb{Q}_p)$, and there is a $\mathrm{GL}_2(\mathbb{Q}_p)$-equivariant reduction map \begin{equation}\mathrm{red}_p: \mathcal{H}_p\longrightarrow \mathcal{T}_p.\end{equation} Let $C^0(V_n)$ (resp. $C^1(V_n)$) denote the $\mathrm{GL}_2(\mathbb{Q}_p)$-module of maps $f:\mathcal{T}_p^0\rightarrow V_n$ (resp. $f:\mathcal{T}_p^1 \rightarrow V_n$ such that $f(e) = - f(\overline{e})$ for every oriented edge $e\in  \mathcal{T}_p^1$).
Define the map \begin{equation}\Delta: C^0(V_n) \longrightarrow C^1(V_n)\end{equation} by
\begin{equation} \Delta(f)(e) = f(s(e)) - f(t(e))\quad \text{ for } e\in \mathcal{T}_p^1,\end{equation} where $s(e)$ and $t(e)$ are the source and target of $e$. This map sits in a short exact sequence 
\begin{equation}\label{eqn: del ses}
    0 \longrightarrow V_n \longrightarrow C^0(V_n) \longrightarrow C^1(V_n) \longrightarrow 0.
\end{equation}
Let $\nabla: C^1(V_n) \longrightarrow C^0(V_n)$ be the $\mathrm{GL}_2(\mathbb{Q}_p)$-equivariant map obtained by \begin{equation} \nabla(f)(v) = \sum_{s(e) = v} f(e)\quad \text{ for } f\in C^1(V_n), \;v\in \mathcal{T}^0_p ,\end{equation} where the sum runs over all edges starting at the vertex $v$. Let $C_{har}^1$ denote the kernel of $\nabla$. It sits in the exact sequence 
\begin{equation*}\label{eqn: Char exact sequence}
    0 \longrightarrow C^1_{har}(V_n) \longrightarrow C^1(V_n) \longrightarrow C^0(V_n)\longrightarrow 0.
\end{equation*}

The oriented intersection graph, $\mathfrak{G}$, is canonically identified with $\Gamma \backslash\mathcal{T}_p.$ For each vertex $v\in \mathcal{T}_p^0$, let $N(v)$ be the neighborhood of $v$ in $\mathcal{T}_p$. The reduction maps and the quotient by the action of $\Gamma$ fit into the commutative diagram
\begin{center}
\begin{tikzcd}
    \mathcal{H}_p \ar[r,"\mathrm{red}_p"] \ar[d] & \mathcal{T}_p\ar[d] \\
    X_{\Gamma}^{\mathrm{an}} \ar[r,"\mathrm{red}"] & \mathfrak{G}.
\end{tikzcd}
\end{center}
It follows that for each vertex $v \in \mathfrak{V}(\mathfrak{G}$), the wide open $U_v$ is isomorphic to $\mathbb{P}^1$ minus a set of disjoint disks, and for each edge $e\in \mathfrak{E}(\mathfrak{G})$, the preimage $A_e$ is indeed a wide open annulus. Therefore, there are compatible isomorphisms 
\begin{equation} C^0(V_n)^{\Gamma} \cong H_{\mathfrak{V}}^0 \end{equation}
and 
\begin{equation}C^1(V_n)^{\Gamma} \cong \left(H_{\mathfrak{E}}^0\right)^-.\end{equation}
Let $w_i\in \mathcal{H}_p$ be any choice of lift of $\tilde{w}_i\in X_{\Gamma}(\mathbb{C}_p) \cong \mathcal{H}_p/\Gamma.$ It follows that there is an isomorphism \begin{equation}\mathrm{Func}\left(\bigcup_{i=1}^s \Gamma\cdot w_i, V_n \right)^{\Gamma} \cong H^0(Z, i^*\mathcal{V}_n).\end{equation} Note then that $ \left( (H^0_{\mathfrak{E}})^- \oplus H^0(Z, i^*\mathcal{V}_n)\right)/H^0_{\mathfrak{V},D}$ is identified with the first cohomology of the total complex of the bi-complex 
\begin{center}
\begin{equation}\label{eqn: double complex}
\begin{tikzcd}
    C^1(V_n)^{\Gamma}\ar[r] & 0\\
    C^0(V_n)^{\Gamma} \ar[u] \ar[r] & \mathrm{Func}(\bigcup_i \Gamma \cdot w_i, V_n)^{\Gamma}.\ar[u]
\end{tikzcd}
\end{equation}
\end{center}
Since the complex \begin{equation} V_n \longrightarrow C^0(V_n) \longrightarrow C^1(V_n) \longrightarrow 0\end{equation} is a resolution of $V_n$ by coinduced, hence $\Gamma$-acyclic, modules, the cohomology of (\ref{eqn: double complex}) computes the $\Gamma$-hypercohomology of the complex \begin{equation} \mathcal{K}_Z(V_n) = \left(V_n \longrightarrow \mathrm{Func}\left(\bigcup_i \Gamma\cdot w_i, V_n \right) \right),\end{equation} where the arrow indicates the map \begin{equation}\alpha \mapsto (w \mapsto \alpha). \end{equation}
There is an isomorphism \begin{equation}H^1(\Gamma, \mathcal{K}_Z(V_n)) \cong  \left( (H^0_{\mathfrak{E}})^- \oplus H^0(Z, i^*\mathcal{V}_n)\right)/H^0_{\mathfrak{V},D}.\end{equation}

\begin{defi}
Let $\{z_1,\dots, z_r\}\subset \mathcal{H}_p$ be a fixed choice of lifts of the points $\tilde{z}_i$ to $\mathcal{H}_p,$  and write \begin{equation}\mathcal{H}_U \vcentcolon = \mathcal{H}_p- \bigcup_{i=1}^r \Gamma\cdot z_i.\end{equation} Let $\mathcal{T}_U$ be the tree whose set of vertices is $\mathcal{T}_p^0\cup \bigcup_{i=1}^r \Gamma \cdot  z_i$, and whose set of edges is the set of edges of $\mathcal{T}_p$ along with an edge $e_w$ for each $w\in \bigcup_{i=1}^r \Gamma \cdot z_i$, where the edge $e_w$ connects the vertex associated with $w$ and the vertex $\mathrm{red}_p(w).$ \\
Let $\mathcal{T}_U^1$ denote the set of oriented edges of $\mathcal{T}_U,$ and let $C_U^1(V_n)$ be the set of functions \begin{equation}c: \mathcal{T}_U^1 \longrightarrow V_n\end{equation} satisfying \begin{equation} c(\overline{e}) = -c(e) \quad \text{for all } e\in \mathcal{T}_U^1, \end{equation} and 
\begin{equation}\label{eq: harmonic condition C_U^1}
    \sum_{s(e) = v} c(e) = 0 \quad \text{for all } v\in \mathcal{T}_p^0,
\end{equation}
where the sum in (\ref{eq: harmonic condition C_U^1}) runs over all edges in $\mathcal{T}_U^1$ whose starting vertex is $v$.
\end{defi}
\begin{prop}
    There is a natural identification \begin{equation}C_U^1(V_n)^{\Gamma} \cong \ker(H^1_{\mathfrak{V},D}\rightarrow H^1_{\mathfrak{E},D}).\end{equation}
\end{prop}
\begin{proof}
   The group $\mathrm{ker}\left( H_{\mathfrak{V},D}^1 \rightarrow H_{\mathfrak{E}}^1\right)$ is isomorphic to 
\begin{equation} \label{eqn: big ker}
\mathrm{ker}\left(\left(\prod_{v\in \mathcal{T}_p^0} \Hdr((\mathrm{red}_p\vert_{\mathcal{H}_U})^{-1}(N(v)), \mathcal{V}_n^{an})\right)^{\Gamma} \rightarrow \left(\prod_{e\in \mathcal{T}_p^1} \Hdr(\mathrm{red}_p^{-1}(e), \mathcal{V}_n^{an})\right)^{\Gamma}\right).
\end{equation} For every $v\in \mathcal{T}_p^{0}$, the preimage \begin{equation}\left(\mathrm{red}_p\vert_{\mathcal{H}_U}\right)^{-1}(N(v))\end{equation} is $\mathbb{P}^1(\mathbb{C}_p)$ minus a set of $(p+1)$ disjoint disks and minus a finite set of points. Each disk corresponds to an edge in $N(v)$ and each removed point corresponds to some $w\in \bigcup_{i=1}^r\Gamma\cdot z_i$ with $\mathrm{red}_p(w) = v. $ It follows that an element of the de Rham cohomology group \begin{equation} \Hdr\left(\left(\mathrm{red}_p\vert_{\mathcal{H}_U}\right)^{-1}(N(v)) , \mathcal{V}_n^{an} \right)\end{equation} is determined by the residues on the removed disks and on the removed points, with the restriction that the sum of residues is $0$.
\end{proof}

It follows that we have an exact sequence 
\begin{equation} 
0 \rightarrow H^1(\Gamma, \mathcal{K}_Z(V_n)) \xrightarrow{\iota_{U,Z}'} \Hdr(U,Z,\mathcal{V}_n) \xrightarrow{\gamma_{U,Z}'} C_U^1(V_n)^{\Gamma} \rightarrow 0
\end{equation}
The natural restriction map \begin{equation} C_U^1(V_n)^{\Gamma}\longrightarrow C^1(V_n)^{\Gamma}\end{equation} defines a map 
\begin{equation}\mathrm{res}: C_U^1(V_n)^{\Gamma} \longrightarrow H^1(\Gamma, \mathcal{K}_Z(V_n))\end{equation} and the monodromy operator can be described as the composition 
\begin{equation}N: \Hdr(U,Z,\mathcal{V}_n) \xrightarrow{\gamma_{U,Z}'} C_{U}^1(V_n)^{\Gamma} \xrightarrow{\mathrm{res}}H^1(\Gamma, \mathcal{K}_Z(V_n)) \xrightarrow{\iota_{U,Z}'}\Hdr(U,Z,\mathcal{V}_n).\end{equation}

\subsection{Filtration}

\begin{defi}
    The filtration on $\Hdr(U;Z,\mathcal{V}_n)$ is given by \begin{equation} \Fil^j\Hdr(U;Z,\mathcal{V}_n) = \mathrm{im}\left[H^1\left(X_{\Gamma} , F^j\mathcal{V}_n\xrightarrow{(\nabla,i^*)} F^{j-1}\mathcal{V}_n\otimes \Omega^1_{X_{\Gamma}}(\log (D))  \oplus i_{*}i^*F^j\mathcal{V}_n\right) \rightarrow \Hdr(U;Z,\mathcal{V}_n) \right].\end{equation}
\end{defi}

\begin{prop}\label{Prop: residue sequence filtration}
    The residue exact sequence \begin{equation}
     0 \rightarrow \Hdr(X_{\Gamma},\mathcal{V}_n) \rightarrow \Hdr(U,\mathcal{V}_n) \rightarrow \bigoplus_{z\in D} (V_n)_z^{\Gamma_z}[1] \rightarrow 0,    \end{equation}
     and its dual \begin{equation} 0\rightarrow \bigoplus_{w\in Z}(V_n)_w^{\Gamma_w} \rightarrow \Hdr(X_{\Gamma},Z,\mathcal{V}_n) \rightarrow \Hdr(X_{\Gamma},\mathcal{V}_n) \rightarrow 0\end{equation}
     are exact sequences of filtered $(\varphi,N)$-modules.
    Furthermore, for all $1 \leq j \leq n+1$, we have \begin{equation}\Fil^j\Hdr(X_{\Gamma},\mathcal{V}_n)  = \Fil^{n+1}\Hdr(X_{\Gamma},\mathcal{V}_n) = H^0(X_{\Gamma},\Omega_{X_{\Gamma}}^1\otimes F^n\mathcal{V}_n),\end{equation} and \begin{equation} \Hdr(X_{\Gamma},\mathcal{V}_n) = \Fil^j \Hdr(X_{\Gamma},\mathcal{V}_n)\oplus \Hdr(X_{\Gamma},\mathcal{V}_n)_m. \end{equation}

\end{prop}
\begin{proof}
    See \cite[Appendix 10]{IovitaSpiess}.
\end{proof}

\subsection{Removing the restriction on $\Gamma$}
If $\Gamma$ is not torsion-free, choose a torsion-free normal subgroup $\Gamma'\subset \Gamma$ of finite index and let $G = \Gamma/\Gamma'.$ Let \begin{equation}r: X_{\Gamma'} \longrightarrow X_{\Gamma}\end{equation} be the natural projection. Let $D' = r^*D, Z' = r^*Z,$ and $U' = r^{-1}(U).$ We define \begin{equation}\Hdr(U, Z, \mathcal{V}_n)\vcentcolon =\Hdr(U',Z',\mathcal{V}_n)^G. \end{equation}
The group $G$ also acts on $H^1(\Gamma, \mathcal{K}_{Z'}(V_n))$ and $C_{U'}^1(V_n).$ It is clear that the action of $G$ commutes with the Frobenius action and with the maps $\iota_{U',Z'}', \gamma_{U,Z}', P_{U,Z}', T_{U,Z}'$ and therefore also the monodromy operator $N$ on $\Hdr(U',Z',\mathcal{V}_n)$.

\begin{prop}
    There is an exact sequence \begin{equation} 0\rightarrow H^1(\Gamma ,\mathcal{K}_Z(V_n)) \xrightarrow{\iota_{U,Z}'} \Hdr(U,Z,\mathcal{V}_n) \xrightarrow{\gamma_{U,Z}'} C_U^1(V_n)^\Gamma \rightarrow 0 . \end{equation}
\end{prop}
\begin{proof}
    We begin with the analogous exact sequence for $\Gamma'$ and take $G$-invariants to obtain  \begin{equation} 0\rightarrow H^1(\Gamma' ,\mathcal{K}_{Z'}(V_n))^G \xrightarrow{\iota_{U',Z'}'} \Hdr(U',Z',\mathcal{V}_n)^G \xrightarrow{\gamma_{U',Z'}'} (C_{U'}^1(V_n)^{\Gamma'})^G \rightarrow H^1(G,H^1(\Gamma' ,\mathcal{K}_Z'(V_n))) . \end{equation} Since $G$ is a finite group, and $H^1(G,H^1(\Gamma' ,\mathcal{K}_Z'(V_n)))$ is a vector space over a field of characteristic zero, and hence is uniquely divisible, it follows that \begin{equation}H^1(G,H^1(\Gamma' ,\mathcal{K}_{Z'}(V_n)))= 0.\end{equation} We remark that here $\mathcal{K}_{Z'} = \mathcal{K}_Z$ and $C_U^1(V_n) = C_{U'}^1(V_n).$ It follows by definition that \begin{equation}\Hdr(U',Z',\mathcal{V}_n)^G  = \Hdr(U, Z, \mathcal{V}_n)\end{equation} and it is immediate that \begin{equation}(C_{U'}^1(V_n)^{\Gamma'})^G = C_U^1(V_n)^{\Gamma}.\end{equation} 
    By the inflation-restriction sequence for group hypercohomology we obtain an exact sequence \begin{equation} 0 \rightarrow H^1(G, H^0(\Gamma',\mathcal{K}_{Z'}))\rightarrow H^1(\Gamma, \mathcal{K}_Z(V_n)) \rightarrow H^1(\Gamma', \mathcal{K}_Z'(V_n))^{G} \rightarrow H^2(G, H^0(\Gamma', 
    \mathcal{K}_{Z'}(V_n))).\end{equation} Again, we note that $G$ is a finite group and $H^0(\Gamma', 
    \mathcal{K}_{Z'}(V_n))$ is a divisible group, and so it follows that \begin{equation}H^1(\Gamma, \mathcal{K}_Z(V_n)) \cong H^1(\Gamma', \mathcal{K}_Z'(V_n))^{G},\end{equation} and the result holds. 
\end{proof}

\begin{prop} \label{prop: general Hdr}
    For $\Gamma$ not necessarily torsion-free, $\Hdr(U, Z, \mathcal{V}_n)$ admits a filtered $(\varphi,N)$-module structure that is independent of the choice of $\Gamma'$, and there is a slope decomposition \begin{equation} \Hdr(U,Z,\mathcal{V}_n) = \Hdr(U, Z, \mathcal{V}_n)_m \oplus \Hdr(U, Z, \mathcal{V}_n)_{m+1},\end{equation} where \begin{equation}\Hdr(U, Z, \mathcal{V}_n)_m \cong H^1(\Gamma, \mathcal{K}_Z(V_n)),\end{equation} and \begin{equation} \Hdr(U, Z, \mathcal{V}_n)_{m+1} \cong C_U^1(V_n)^{\Gamma}.\end{equation} There is also a decomposition \begin{equation}\Hdr(X_{\Gamma},\mathcal{V}_n) = \Fil^{i} \Hdr(X_{\Gamma'},  \mathcal{V}_n)^G \oplus\Hdr(X_{\Gamma'},\mathcal{V}_n)_{m}^G, \quad \text{for } 1\leq i \leq n+1.\end{equation}  Here $\Fil^{i} \Hdr(X_{\Gamma'},  \mathcal{V}_n)^G$  is identified with the space of differentials $f(z)(X-zY)^ndz$ for $f$ a rigid analytic modular form on $X_{\Gamma}$ of weight $k$. 
\end{prop}
\begin{proof}
    See \cite[Appendix 10]{IovitaSpiess}.
\end{proof}
\subsection{Poincar\'e duality}\label{Subsec: Poincare duality}
As before, let $D_1 = (\tilde{z}_1) + \cdots + (\tilde{z}_r)$ and $D_2 = (\tilde{w}_1) + \cdots+ (\tilde{w}_s)$ be two divisors on $X_{\Gamma}$ defined over a field $K$. Let $U_j$ denote the open subscheme $X_{\Gamma}- |D_j|$ for $j\in \{1,2\}$ and \begin{equation}i_j: Z_j \longrightarrow X_{\Gamma}\end{equation} denote the closed subscheme associated to the divisor $D_j$ for $j\in \{1,2\}$. Let $j,l\in \{1,2\}$ be two distinct elements. We remark that the complex $\Omega_{(U_j,Z_l)}^{\bullet}(\mathcal{V}_n)$, whose hypercohomology computes
$\Hdr(U_j,Z_l,\mathcal{V}_n)$, is easily seen to be quasi-isomorphic to its subcomplex \begin{equation} [\mathcal{O}_{U_j}(-D_l)\otimes \mathcal{V}_n \rightarrow \Omega_{U_j}^1\otimes \mathcal{V}_n].\end{equation} It follows that $\Hdr(U_j,Z_l, \mathcal{V}_n)$ is computed as the hypercohomology of the complex \begin{equation}
\mathcal{O}_{X_{\Gamma}}(-D_l) \otimes \mathcal{V}_n \rightarrow \Omega_{X_{\Gamma}}^1(\log(D_j))\otimes \mathcal{V}_n.
\end{equation} Using this complex, we have the usual cup product in de Rham cohomology \begin{equation}\label{eq: Poincare pairing}
    \langle\cdot, \cdot \rangle_{D_1,D_2}: \Hdr(U_1,Z_2,\mathcal{V}_n) \times \Hdr(U_2,Z_1,\mathcal{V}_n) \xrightarrow{\cup}  H^2_{\mathrm{dR}}(X_{\Gamma},\mathcal{V}_n\otimes\mathcal{V}_n)  \xrightarrow{tr} K[2m+1]
\end{equation} 
compatible with the $(\varphi,N)$-structure. 
In particular, from the slope decomposition of Proposition \ref{prop: general Hdr} we have that \eqref{eq: Poincare pairing} induces a perfect pairing
\begin{equation}
    \langle\cdot, \cdot \rangle_{D_1,D_2}: \Hdr(U_1,Z_2,\mathcal{V}_n)_m \times \Hdr(U_2,Z_1,\mathcal{V}_n)_{m+1} \rightarrow K[2m+1].
\end{equation}
By the identifications of Proposition  \ref{prop: general Hdr}, this is the perfect pairing 
\begin{equation}
    (-,-)_\Gamma :C_{U_j}^1(V_n)^{\Gamma} \times H^1(\Gamma, \mathcal{K}_{Z_j}(V_n)) \rightarrow K
\end{equation}
described in \cite[Section 10.2]{IovitaSpiess}. We recall briefly its explicit description. Fix a free subgroup $\Gamma'\subseteq \Gamma$ of finite index, with free generators $\gamma_1,\dots,\gamma_t$. Let $\mathcal{F}$ be a good fundamental domain for $\mathcal{T}_p/\Gamma'$ and $b_1,\cdots,b_t,c_1,\cdots,c_t$ its free edges in the sense of de Shalit \cite{Shalit1989}. The pairing of $\mathfrak{f}=(f,f_1,\cdots,f_r)\in C^1_{U_1}(V_n)^\Gamma$ and $\mathfrak{g}=[(g,g_1,\cdots,g_r)]\in H^1(\Gamma,\mathcal{K}_{D_1}^\bullet(V_n))$ is given by
    \begin{equation}\label{eq: pairing on cocycles}
        (\mathfrak{f},\mathfrak{g})_\Gamma=\frac{1}{[\Gamma:\Gamma']}\sum_{i=1}^t(f(c_i),g(\gamma_i))_{\Gamma}+\sum_{i=1}^r\frac{(f_i,g_i)_{\Gamma}}{\#\Gamma_{z_i}}
    \end{equation}
where $\Gamma_{z_i}$ denotes the stabilizer of $z_i$.

\begin{lemm}\label{Lemm: decomposition IP Poincare pairing}
    For all $\omega\in H^1_{\mathrm{dR}}(U_1,Z_2,\mathcal{V}_n)$ and $\eta\in H^1_{\mathrm{dR}}(U_2,Z_1,\mathcal{V}_n)$ we have 
    \begin{equation}
        (\omega,\eta)=(P_{D_2}(\omega),I_{U_2}(\eta))_{\Gamma}-(I_{U_1}(\omega),P_{D_1}(\eta))_{\Gamma}.
    \end{equation}
\end{lemm}
\begin{proof}
    This follows from the orthogonality of the slope decomposition and the identifications
    \begin{equation}
        H^1_{\mathrm{dR}}(U_i,Z_j,\mathcal{V}_n)_m\cong H^1(\Gamma,\mathcal{K}_{Z_j}^\bullet(V_n)),\quad H^1_{\mathrm{dR}}(U_i,Z_j,\mathcal{V}_n)_{m+1}\cong C^1_{U_i}(V_n)^{\Gamma}.
    \end{equation}
    See \cite[Theorem 10.6]{IovitaSpiess}.
\end{proof}

\begin{prop}\label{Prop: duality filtration}
The pairing $\langle\cdot, \cdot \rangle_{D_1,D_2}$ is non-degenerate.
\end{prop}
\begin{proof}
    The key input is Serre duality which implies that the cup products \begin{equation} H^1(X_{\Gamma}, \mathcal{O}_{X_{\Gamma}}(-D_j)\otimes{\mathcal{V}_n}) \times H^0(X_{\Gamma},\Omega^1_{X_{\Gamma}}(\log(D_j))\otimes{\mathcal{V}_n}) \xrightarrow{\cup} H^1(X_{\Gamma}, \Omega_{X_{\Gamma}}^1) \xrightarrow{tr} K\end{equation} are non-degenerate for each $j\in \{1,2\}.$ The proof follows, \textit{mutatis mutandis}, the proof of Poincar\'e duality. See \cite{Stacks_project_50.20}.
\end{proof}

\begin{prop}\label{Prop: orthogonality filtration}
For each $1\leq j\leq n$, the filtered pieces \begin{equation} \Fil^j\Hdr(U_1,Z_2,\mathcal{V}_n), \text{ and } \Fil^{n+2-j}\Hdr(U_2,Z_1,\mathcal{V}_n)\end{equation} are orthogonal complements under the pairing $\langle \cdot, \cdot \rangle_{D_1,D_2}.$
\end{prop}

\begin{proof}
    The orthogonality of the two filtered pieces is due to the orthogonality of $F^jV_n$ and $F^{n+1-j}V_n.$ The fact that they are complementary follows by dimension count.
\end{proof}

\section{Neková\v{r}'s $p$-adic heights}\label{Sec_Nekovarheight}

In this section, we first recall the construction of Neková\v{r}'s $p$-adic height pairing in the semistable case \cite{nekovavr1993p}. In \cite[Theorem 1]{BESSER2022273}, Besser proves that on semistable curves the Neková\v{r} height of divisors of degree 0 coincides with the Vologodsky integral of a Coleman--Gross differential attached to the divisor as defined in \cite{ColemanGross1989}.
\begin{theo}[Besser] \label{theorem: Besser result}
    Let $C$ be a complete smooth curve over a number field $K$ and suppose that $C$ has semistable reduction at a place $v$ over $p$. Then for any two divisors $y,z\in \mathrm{div}_0(C)$ with disjoint support the local height at $v$ is 
   \begin{equation}
    h_{\mathrm{Nek}}(y,z)=\mathrm{tr}\left(\int_{z}\omega_{y}\right)
\end{equation}
where $\omega_y\in H^0(C,\Omega^1_{C/K}(\log(|y|)))$ is the \textit{Coleman--Gross differential} associated to $y$ (see \cite{ColemanGross1989} and Definition \ref{def: Coleman-Gross differential}), which is a particular choice of differential with residue divisor $y$ and $\int_z$ is the Vologodsky integral associated with the divisor $z$.
\end{theo}

This integral can be explicitly computed using the results of \cite{BesserZerbes23} by considering the covering obtained by the inverse image under the reduction map of the irreducible components of the special fiber and applying Coleman integration locally.

Using the description of the filtered $(\varphi,N)$-modules of the previous section, we then give an explicit formula for the local heights above $p$ in terms of the Coleman integral of vector-valued meromorphic differentials called \emph{Coleman--Gross differentials}. These computations extend the results of \cite{BESSER2022273,BesserZerbes23} by admitting nontrivial coefficients. From now on we focus on the case $k=n+2>2$.

The local heights away from $p$ are then classically related to the intersection theory of the higher cycles as in \cite{Bry89} and \cite{Nekovar1995}. We conclude the section by explaining how the Hecke operators act explicitly on these height pairings.

\subsection{Global $p$-adic height pairing}

Let $K$ be a number field and let $G_K=\operatorname{Gal}(\overline{K}/K)$ be its absolute Galois group. Let $V$ be a $p$-adic Galois representation of $G_K$. We will denote by $V_v$ the local $p$-adic representation of $G_{K_v}=\operatorname{Gal}(\overline{K}_v/K_v)$ obtained by restriction from $V$. Suppose that 
\begin{itemize}
    \item $V$ is unramified for all but a finite set of places of $K$,
    \item $H^i(K_v,V)=H^i(K_v,V^\vee(1))=0$ for $i=0,1,2$ and for all places $v\nmid p$,
    \item $V_v$ is a semistable representation of $\operatorname{Gal}(\overline{K}_v/K_v)$ for all $v|p$,
    \item $D_{\mathrm{st}}(V_v)^{\varphi=1,N=0}=D_{\mathrm{st}}(V_v^\vee(1))^{\varphi=1,N=0}=0$.
\end{itemize}
The definition of the \emph{local $p$-adic height} will depend on the choice of the following two objects:
\begin{itemize}
    \item a continuous idele class character $l_K:\mathbb{A}_K^\times/K^\times\rightarrow\Qp$ such that for each $v|p$ we have a factorization
    \begin{equation}\label{eq: splitting logarithm assumption}
        \begin{tikzcd}
            \mathcal{O}_{K_v}^\times\arrow[rr,"l_v"] \arrow[rd,"\log_v"]& & \Qp\\
            &K_v\arrow[ur,"\mathrm{tr}"]&
        \end{tikzcd}
    \end{equation}
    \item for each $v|p$ a choice of a subspace $W_v\subset DR(V_v)$ complementary to the filtered piece $\mathrm{Fil}^0$, i.e. a decomposition $DR(V_v)=W_v\oplus \mathrm{Fil}^0(\mathrm{DR}(V_v))$.
\end{itemize}

For the remainder of the paper we fix the continuous \emph{cyclotomic character} $l_K^{\mathrm{cyc}}$ defined as follows:
\begin{equation}
l_{K}^{\mathrm{cyc}}:\mathbb{A}_K^\times/K^\times\xrightarrow{\mathrm{rec}_K}\Gal(K^{\mathrm{ab}}/K)\xrightarrow{ \chi_{p}^{\mathrm{cyc}}}\ZZ_p^\times \xrightarrow{\log_p}\Qp
\end{equation}
where $\mathrm{rec}_K$ is the usual reciprocity map and $\log_p$ is the Iwasawa branch of the $p$-adic logarithm, i.e. normalized such that $\log_p(p)=0$.
This character satisfies the property $l_K^\mathrm{cyc}=l_\QQ^\mathrm{cyc}\circ N_{K/\QQ}$ and in particular we have the following description place by place
\begin{equation}
    l_{K,v}^\mathrm{cyc}(x)=\begin{cases}
        \log_p(N_{K_v/\Qp}(x))&v|p,\\
        -\operatorname{ord}_v(x)\log_p(\#k_v) &v\nmid p.
    \end{cases}
\end{equation}
We will refer to $l_K^\mathrm{cyc}$ simply as $l_K$.

Neková\v{r} \cite[Theorem 2.2]{nekovavr1993p} constructed a family of continuous bilinear pairings
\begin{equation}\label{global height pairing}
    h:H^1_f(K,V)\times H^1_f(K,V^\vee(1))\rightarrow \Qp.
\end{equation}
Let $e_1\in H^1_f(K,V)$ and $e_2\in H^1_f(K,V^\vee(1))$ be two Selmer classes; these correspond to semistable extensions of Galois representations
\begin{equation}
    \begin{tikzcd}
    e_1:&0\arrow{r} &V \arrow{r} &E_1\arrow{r} &\Qp\arrow{r} &0\\
   e_2:&0\arrow{r} &V^\vee(1) \arrow{r} &E_2\arrow{r} &\Qp\arrow{r} &0.
\end{tikzcd}
\end{equation}
There exist Galois representations, called \emph{biextensions}, which fit into a diagram with exact rows and columns

\begin{equation}\label{biextension_diagram}
\begin{tikzcd}
        &                                                        &                                                           0\arrow[d] & 0 \arrow[d]                                                            &   \\
           0 \arrow[r]     &     {\Qp(1)} \arrow[r] \ar[equal]{d}                                                    &    {E_2^\vee(1)} \arrow[r]  \arrow[d]                                                         & {V} \arrow[d] \arrow[r]                          &  0 \\
0 \arrow[r] & {\Qp(1)} \arrow[r] & {E} \arrow[r] \arrow [d]& {E_1} \arrow[r] \arrow[d] & 0 \\
            &                                                         &                                                          {\Qp} \arrow[d]  \ar[equal]{r} & {\Qp} \arrow[d]                &   \\
            &                                                         &                                                            0  & 0                                                                      &  .
\end{tikzcd}
\end{equation}
Every choice of such a biextension $E$ determines a decomposition of the height pairing into \emph{local components}
\begin{equation}
    h(e_1,e_2)=\sum_{v}h(e_1,e_2)_{E,v}.
\end{equation}

\subsubsection{$p$-adic heights at $v\nmid p$}\label{subsubsec: general heights away from p}
First observe that, by continuity, the restriction of the idele class character to $K_v^\times$
\begin{equation}
    l_v:K_v^\times\rightarrow \Qp
\end{equation}
is unramified, i.e. it factors through $ \operatorname{ord}_v:K_v^{\times}\rightarrow \ZZ$. Under the Kummer isomorphism, the map $l_v$ induces an isomorphism
\begin{equation}
l_v:H^1(K_v,\Qp(1))\xrightarrow{\sim}K_v^\times\hat{\otimes}\Qp\xrightarrow{\sim}\Qp 
\end{equation}
Furthermore, the assumption $H^1(K_v,V)=H^1(K_v,V^\vee(1))=0$ simplifies the biextension diagram because it implies that the extensions $e_1,e_2$ split locally at $v$ and consequently the biextension $E_v$ can be written as $E_v=V_v\oplus U_v$ where $U_v$ is an extension of $p$-adic representations of $G_{K_v}$
\begin{equation}
    [0\rightarrow \Qp(1)\rightarrow U_v\rightarrow \Qp\rightarrow 0]\in H^1(K_v,\Qp(1)).
\end{equation}
The \emph{local height pairing} is then defined to be
\begin{equation}
    h(e_1,e_2)_{E,v}=
\log_p(\#k_v)\operatorname{ord}_v([U_v]).
\end{equation}

\subsubsection{$p$-adic heights at $v|p$}\label{Subsec: Local $p$-adic heights of biextensions}

The case of local heights at places dividing $p$ is more involved and uses the structure of $(\varphi,N)$-modules.
The top short exact sequence of the local version of the biextension diagram \eqref{biextension_diagram} induces a commutative diagram (\cite[3.5]{nekovavr1993p}) with exact rows and columns

\begin{equation}\label{exactdiagram_stselmer}
    \begin{tikzcd}[scale cd=0.75]
            &                                         & 0 \arrow[d]                                                                        & 0 \arrow[d]                                                            &   \\
            &                                         & D_{\mathrm{st}}(E^\vee_{2,v}(1))^{\varphi=1} \arrow[r, "\sim"] \arrow[d,"{(0,N,-i)}"]                       & D_{\mathrm{st}}(V_v)^{\varphi=1} \arrow[d,"{(N,-i)}"]                               &   \\
0 \arrow[r] & \Qp\oplus K_v \arrow[r] \arrow[d]                  & \Qp\oplus D_{\mathrm{st}
}(V_v(-1))^{\varphi=1}\oplus DR(E^\vee_{2,v}(1))/\mathrm{Fil}^0 \arrow[r] \arrow[d] & D_{\mathrm{st}}(V_v(-1))^{\varphi=1}\oplus DR(V_v)/\mathrm{Fil}^0 \arrow[r] \arrow[d] & 0 \\
0 \arrow[r] & {H^1_{\mathrm{st}}(K_v,\Qp(1))} \arrow[r] & {H^1_{\mathrm{st}}(K_v,E^\vee_{2,v}(1))} \arrow[r] \arrow[d]                                     & {H^1_{\mathrm{st}}(K_v,V_v)} \arrow[r] \arrow[d]                           & 0 \\
            &                                         & 0                                                                                  & 0                                                                      &  
\end{tikzcd}
\end{equation}
where we have denoted by $i$ the inclusion map $D_{\mathrm{st}}(V_v)\hookrightarrow DR(V_v)$ and the same for $E^\vee_{2,v}(1)$. Recall that this map depends on the choice of a branch of the $p$-adic logarithm.

Under the assumption \begin{equation}
    D_{\mathrm{st}}(V_v)^{\varphi=1,N=0}=D_{\mathrm{st}}(V_v^\vee(1))^{\varphi=1,N=0}=0
\end{equation} 
the embeddings of the $DR$ components give isomorphisms 
\begin{align}
    DR(E^\vee_{2,v}(1))/\mathrm{Fil}^0&\cong \coker (D_{\mathrm{st}}(E^\vee_{2,v}(1))^{\varphi=1}\rightarrow D_{\mathrm{st}}(V_v(-1))^{\varphi=1}\oplus DR(E^\vee_{2,v}(1))/\mathrm{Fil}^0)\\
    DR(V_v)/\mathrm{Fil}^0&\cong \coker (D_{\mathrm{st}}(V_v)^{\varphi=1}\rightarrow D_{\mathrm{st}}(V_v(-1))^{\varphi=1}\oplus DR(V_v)/\mathrm{Fil}^0).
\end{align}
This implies that from the exact diagram \eqref{exactdiagram_stselmer}, one can extract the following commutative diagram with exact rows
\begin{equation}\label{comm_diagram_extension_BlochKato}
    \begin{tikzcd}
0 \arrow[r] & \Qp\oplus K_v \arrow[r] \arrow[d, "\sim"] & \Qp\oplus DR(E^\vee_{2,v}(1))/\mathrm{Fil}^0 \arrow[r] \arrow[d, "\sim"] & DR(V_v)/\mathrm{Fil}^0 \arrow[r] \arrow[d, "\sim"] & 0 \\
0 \arrow[r] & {H^1_{\mathrm{st}}(K_v,\Qp(1))} \arrow[r] & {H^1_{\mathrm{st}}(K_v,E^\vee_{2,v}(1))} \arrow[r]              & {H^1_{\mathrm{st}}(K_v,V_v)} \arrow[r]    & 0
\end{tikzcd}
\end{equation}
where the vertical isomorphisms are often referred to as \emph{Bloch--Kato exponential maps}. These isomorphisms are explicitly given by Lemma \ref{extension_phiN_modules} and Lemma \ref{extension_phiN_modules_general}. It is important to recall that the $\Qp$ summands are mapped isomorphically under the first horizontal map, which simplifies the diagram to 
\begin{equation}\label{eq: commutative diagram crystalline extension BlochKato}
    \begin{tikzcd}
0 \arrow[r] &  K_v \arrow[r] \arrow[d, "\sim"] & DR(E^\vee_{2,v}(1))/\mathrm{Fil}^0 \arrow[r] \arrow[d, "\sim"] & DR(V_v)/\mathrm{Fil}^0 \arrow[r] \arrow[d, "\sim"] & 0 \\
0 \arrow[r] & {H^1_{\mathrm{f}}(K_v,\Qp(1))} \arrow[r] & {H^1_{\mathrm{f}}(K_v,E^\vee_{2,v}(1))} \arrow[r]              & {H^1_{\mathrm{f}}(K_v,V_v)} \arrow[r]    & 0.
\end{tikzcd}
\end{equation}

Recall that the definition of the \emph{$p$-adic height} depends on the choice of the following two objects: the continuous homomorphism $l_v:K_v^\times\rightarrow \Qp$  and a choice of a subspace $W_v\subset DR(V_v)$ complementary to the filtered piece $\mathrm{Fil}^0$.
In particular, the choice of the subspace $W_v$ induces a splitting of the top exact sequence as follows
\begin{equation}\label{eq: construction splitting p-adic height}
w':DR(V_v)/\mathrm{Fil}^0(V_v)\xrightarrow{W_v}DR(V_v)\xrightarrow{\alpha}DR(E^\vee_{2,v}(1))\rightarrow DR(E^\vee_{2,v}(1))/\mathrm{Fil}^0(E^\vee_{2,v}(1))
\end{equation}
where the leftmost map is induced by the decomposition $DR(V_v)=W_v\oplus \mathrm{Fil}^0$ and $\alpha$ denotes the unique $(\varphi,N)$-equivariant splitting 
\begin{equation}\label{eq: comm_diagram_extension_BlochKato}
    \begin{tikzcd}
0 \arrow[r] & K_v \arrow[r]  & DR(E^\vee_{2,v}(1))/\mathrm{Fil}^0 \arrow[r] & DR(V_v)/\mathrm{Fil}^0 \arrow[r] \arrow[l, dotted, bend right, "w'"]& 0. 
\end{tikzcd}
\end{equation}
The splitting of the exact sequence induces a retraction in the bottom exact sequence of \eqref{comm_diagram_extension_BlochKato}
\begin{equation}
    w:\Hst(K_v,E_{2,v}^\vee(1))\rightarrow \Hst(K_v,\Qp(1)).
\end{equation}
Recall that the \emph{Kummer map} determines a canonical isomorphism 
\begin{equation}\label{eq: Kummer isomorphism}
\Hst(K_v,\Qp(1))=K_v^\times\hat{\otimes}\Qp.
\end{equation}
Under this identification, the inverse of the leftmost vertical map of the diagram \eqref{comm_diagram_extension_BlochKato} is given by the \emph{Bloch--Kato logarithm map}
\begin{align}
\Hst(K_v,\Qp(1))&\rightarrow\Qp\oplus K_v \nonumber \\
    x&\mapsto (v(x),\log_p(x))
\end{align}
for the given fixed choice of the branch of the $p$-adic logarithm used to define $B_{\mathrm{st}}\subset B_{\mathrm{dR}}$ (see \cite[1.35]{nekovavr1993p}).
We are now ready to give the definition of the $p$-adic height.
\begin{defi}
    The \emph{local $p$-adic height} of the biextension $[E_v]\in \Hst(K_v,E_{2,v}^\vee(1))$ as in \eqref{biextension_diagram} is defined to be 
    \begin{equation}
        h(e_1,e_2)_{E,v}=-l_v(w([E_v])).
    \end{equation}
\end{defi}
In the next section we will specialize this to the case of biextensions arising from Heegner cycles and we will provide an explicit formula for the local $p$-adic height.

\subsection{$p$-adic heights on the Shimura curve}

We now want to study the extensions of filtered $(\varphi,N)$-modules obtained from the extensions of $p$-adic Galois representations considered in Section \ref{Subsec_biextensions}. Recall that by Theorem \ref{Theo: Faltings comparison} we have the following isomorphism
 \begin{equation}
        D_{\mathrm{st}}(\Het(X_M\otimes \overline{\QQ},\mathbb{L}_n)^G)=\Hdr(X_M\otimes\Qp,\mathcal{V}_n)^G.
    \end{equation}
This isomorphism is defined over the field of definition $\QQ$ of $X_M$. From the discussion and results of Section \ref{Subsec_Fisoc_on_Xgamma}, we can explicitly describe the $F$-isocrystal $\mathcal{V}_n=\mathbb{D}(\mathbb{L}_n)$ after base changing to $\QQ_{p^{\mathrm{unr}}}$. In order to construct the $p$-adic height of a biextension we need, as explained in the previous section, to describe the unique splitting of \eqref{eq: commutative diagram crystalline extension BlochKato}. We will later characterize this splitting after base change to $\QQ_{p^{\mathrm{unr}}}$, so we need not keep track of the field of definition of all the objects. Under this assumption we can transfer the de Rham cohomology computation to the curve $X_{\Gamma}$.

Let $K$ be a number field unramified at $p$ and fix a place $v$ above $p$, with completion $K_v$.
Let $D$ be a divisor on $X_M$ defined over $K$ such that $D$ is the pull-back of a reduced effective divisor on $X$ under the map $q:X_M\rightarrow X$. Then we have an extension

\begin{equation}
    e_{\mathrm{\Acute{e}t}}:0\rightarrow\Het(X_M\otimes\overline{\QQ},\mathbb{L}_n(m+1))^G\rightarrow\Het((X_M-|D|)\otimes\overline{\QQ},\mathbb{L}_n(m+1))^G\rightarrow\left(\bigoplus_{x\in D}(\mathbb{L}_n)_x(m)\right)^G\rightarrow 0.
\end{equation}
Applying the functor $D_{\mathrm{st}}$ corresponding to the local representations at $v$, thanks to Theorem \ref{comparison_theorem_extension_sequence}, we get an extension in $\mathrm{MF}_{K_v}(\varphi,N)$

\begin{equation}
    e_{\mathrm{dR}}:0\rightarrow \Hdr(X_{\Gamma},\mathcal{V}_n)[-m-1]\rightarrow \Hdr(X_{\Gamma}-|D_{\Gamma}|,\mathcal{V}_n)[-m-1]\rightarrow\bigoplus_{z\in D_\Gamma}(\mathcal{V}_n)_z^{\Gamma_z}[-m]\rightarrow 0.
\end{equation}
Recall from \eqref{Tate_twist_Dstfunctor} the relation between the effect of the Tate twist in the two categories. By Theorem \ref{equivalence_categories_Representations_phinModules}, the equivalence of categories between semistable $p$-adic  representations and admissible filtered $(\varphi,N)$-modules given by Fontaine's functor $D_{\mathrm{st}}$ is compatible with exact sequences, tensor products, and duality. See in particular the discussion in Subsection \ref{Subsec_Fisoc_on_Xgamma} for the compatibility between the different pairings. Recall from Section \ref{Subsec_biextensions} that the dual exact sequence $e_{\mathrm{\Acute{e}t}}^{\vee}$ is given by 
\begin{equation}
       e_{\mathrm{\Acute{e}t}}^{\vee}: 0\rightarrow\bigoplus_{x\in D}(\mathbb{L}_n)^{G_x}_x(m)\rightarrow H^1_{\mathrm{\Acute{e}t}}(X_M\otimes\overline{\QQ},|D|,\mathbb{L}_n(m))^G\rightarrow\Het(X_M\otimes\overline{\QQ},\mathbb{L}_n(m))^G\rightarrow 0
    \end{equation}
while the corresponding dual sequence $e_{\mathrm{dR}}^{\vee}$ is given by
\begin{equation}
    e_{\mathrm{dR}}^{\vee}:0\rightarrow \bigoplus_{z\in D_\Gamma}(\mathcal{V}_n)^{\Gamma_z}_z[-m]\rightarrow \Hdr(X_{\Gamma},D_{\Gamma},\mathcal{V}_n)[-m]\rightarrow\Hdr(X_{\Gamma},\mathcal{V}_n)[-m]\rightarrow 0.
\end{equation}
Considering two different reduced disjoint divisors $D_1,D_2$ satisfying the previous assumptions, we can consider the biextension diagram constructed in Section \ref{Subsec_biextensions} in the category $\mathrm{MF}_{K_v}(\varphi,N)$

\begin{equation}\label{eq: diagram biextension phiN 1}
\begin{tikzcd}[scale cd = 0.8]
        &                                                        &                                                           0\arrow[d] & 0 \arrow[d]                                                            &   \\
           0 \arrow[r]     &     {\bigoplus_{z\in D_2}(\mathcal{V}_n)_z^{\Gamma_z}[-m-1]} \arrow[r] \ar[equal]{d}                                                    &    {\Hdr(X_{\Gamma},D_{2},\mathcal{V}_n)[-m-1]} \arrow[r]  \arrow[d]                                                         & {\Hdr(X_{\Gamma},\mathcal{V}_n)[-m-1]} \arrow[d] \arrow[r]                          &  0 \\
0 \arrow[r] & {\bigoplus_{z\in D_2}(\mathcal{V}_n)^{\Gamma_z}_z[-m-1]} \arrow[r] & {\Hdr(X_{\Gamma}-|D_1|,D_{2},\mathcal{V}_n)[-m-1]} \arrow[r] \arrow [d]& {\Hdr(X_{\Gamma}-|D_1|,\mathcal{V}_n)[-m-1]} \arrow[r] \arrow[d] & 0 \\
            &                                                         &                                                          {\bigoplus_{z\in D_1}(\mathcal{V}_n)_z^{\Gamma_z}[-m]} \arrow[d]  \ar[equal]{r} & {\bigoplus_{z\in D_1}(\mathcal{V}_n)_z^{\Gamma_z}[-m]} \arrow[d]                &   \\
            &                                                         &                                                            0  & 0                                                                      &  .
\end{tikzcd}
\end{equation}

We now want to consider only simple extensions of $p$-adic Galois representations by $\Qp$ and $\Qp(1)$ and the corresponding simple extensions of filtered $(\varphi,N)$-modules. In Section \ref{Sec_Heegner_cycles} we recalled the construction of special Heegner classes $\mathrm{CH}^m(\mathcal{A}^m_{\tilde{P}},\epsilon_n)$ attached to a Heegner point $P$. Under the $p$-adic Abel--Jacobi map, these classes can be used to produce extension classes 
\begin{equation}\label{padic_Abel_Jacobi_sec8}
    cl_0:\mathrm{CH}^{m+1}(\mathcal{M}_n)\rightarrow \mathrm{Ext}_{\underline{\mathrm{Rep}}_{\mathrm{st}}(G_K)}^1(\Qp,\Het(X_M\otimes\overline{\QQ},\mathbb{L}_n(m+1))^G)
\end{equation} 
Applying the functor $D_{\mathrm{st}}$ this produces a simple extension class in \begin{equation}
\mathrm{Ext}^1_{\mathrm{MF}^{\mathrm{ad}}_{K_v}(\varphi,N)}(K_v,\Hdr(X_{\Gamma},\mathcal{V}_n)[-m-1]).    
\end{equation}

\subsection{$p$-adic heights as Poincaré pairing on de Rham cohomology} 
In this section we will study how the $p$-adic pairing described in Section \ref{Subsec: Local $p$-adic heights of biextensions} can be explicitly computed in terms of the Poincaré pairing of special classes in de Rham cohomology. As explained at the beginning of the previous section, we will work over the maximal unramified field extension $\QQ_{p}^\mathrm{unr}$.

We fix two disjoint effective reduced divisors $D_1,D_2$ on $X_\Gamma$. Assume that every closed point of $D_1,D_2$ is defined over $\QQ_{p^2}$.
A simple extension class of $\Hdr(X_{\Gamma},\mathcal{V}_n)[-m-1]$ by $\QQ_{p}^\mathrm{unr}$ can be constructed as the pullback along a map of filtered $\varphi$-modules $\mathrm{cl}_i:\QQ_{p}^\mathrm{unr}\hookrightarrow \bigoplus_{z\in D_i}(\mathcal{V}_n)_z^{\Gamma_z}[-m]$ of the residue exact sequence

\begin{equation}\label{eq: extension phiN module pullback}
    \begin{tikzcd}[scale cd = 0.9]
0 \arrow[r] & {\Hdr(X_{\Gamma},\mathcal{V}_n)[-m-1]} \arrow[r] \arrow[d, equal] & L_{i} \arrow[r] \arrow[d,"\iota_{L_i}"]                       & \QQ_{p}^\mathrm{unr} \arrow[r] \arrow[d, "\mathrm{cl}_i"]               & 0 \\
0 \arrow[r] & {\Hdr(X_{\Gamma},\mathcal{V}_n)[-m-1]} \arrow[r,"\iota"]                                & {\Hdr(X_{\Gamma}-D_i,\mathcal{V}_n)[-m-1]} \arrow[r,"\mathrm{Res}"] & {\bigoplus_{z\in D_i}(\mathcal{V}_n)_z^{\Gamma_z}[-m]} \arrow[r] & 0.
\end{tikzcd}
\end{equation}

The notation $\mathrm{cl}$ reflects the fact that we will later construct such extensions from the Heegner classes previously described. Generalizing the definition that Coleman--Gross \cite{ColemanGross1989} used in their work on $p$-adic heights on curves, we now define a special cohomological class.
\begin{defi}\label{def: Coleman-Gross differential}
    For every $Q\in \bigoplus_{z\in D_i} (\mathrm{Fil}^{r}\mathcal{V}_n)_z^{\Gamma_z}$ define the \emph{Coleman--Gross differential} associated to $Q$ to be the unique class
    \begin{equation}
        \Psi_{Q}\in \mathrm{Fil}^{r+1}H^1_{\mathrm{dR}}(X_{\Gamma}-D_i,\mathcal{V}_n)
    \end{equation}
     such that $\mathrm{Res}(\Psi_Q)=Q$ and $N(\Psi_Q)=0$. Let 
     \begin{equation}
         \eta_Q\in \Hdr(X_{\Gamma} - D_i,\mathcal{V}_n)_m,\quad \omega_Q\in \Hdr(X_{\Gamma} - D_i,\mathcal{V}_n)_{m+1}
     \end{equation} be the slope decomposition of $\Psi_Q=\omega_Q-\eta_Q$ such that \begin{equation}
         P(\eta_Q) = -P(\Psi_Q) \in H^1(\Gamma, V_n),\quad I(\omega_Q) = I(\Psi_Q) \in C^1_{U_i}(V_n)^\Gamma.
     \end{equation}
     In particular, it follows from the residue sequence that $\mathrm{Res}(\omega_Q)=Q$.
\end{defi}
The following lemma shows that $\omega_Q$ is obtained as a $(\varphi,N)$-equivariant lift of $Q$.
\begin{lemm}\label{Lemm: phiN equivariant splitting}
    The exact sequence of filtered $(\varphi,N)$-modules 
    \begin{equation}\label{eq: exact sequence filtered phiN module }
    \begin{tikzcd}[scale cd = 0.85]
0 \arrow[r] & {\Hdr(X_{\Gamma},\mathcal{V}_n)[-m-1]} \arrow[r,"\iota"]                                & {\Hdr(X_{\Gamma}-D_i,\mathcal{V}_n)[-m-1]} \arrow[r,"\mathrm{Res}"] & {\bigoplus_{z\in D_i}(\mathcal{V}_n)_z^{\Gamma_z}[-m]} \arrow[r] & 0.
\end{tikzcd}
\end{equation}
admits a unique Frobenius-monodromy equivariant splitting 
\begin{equation}\label{eq: Frobenius-monodromy splitting}
        s_i:\bigoplus_{z\in D_i}(\mathcal{V}_n)_z^{\Gamma_z}[1]\rightarrow \Hdr(X_{\Gamma}-D_i,\mathcal{V}_n)
    \end{equation}
    where $s_i(Q)=\omega_Q\in \Hdr(X_{\Gamma}-D_i,\mathcal{V}_n)$ is the unique element satisfying 
    \begin{enumerate}[(i)]
        \item $\omega_Q\in \Hdr(X_{\Gamma}-D_i,\mathcal{V}_n)_{m+1}$
        \item $\mathrm{Res}(\omega_Q)=Q$,
        \item $N(\omega_Q)=0$.
    \end{enumerate}
\end{lemm}

\begin{proof}
First of all observe that $\bigoplus_{z\in D_i}(\mathcal{V}_n)_z^{\Gamma_z}[1]$ is isotrivial of slope $m+1$ since Frobenius acts by $\det^{\otimes m}$ on $V_n\{m\}$ and has trivial monodromy. In particular, Frobenius acts on every element $Q$ by $(-1)^{m+1}p^{m+1}\sigma$. See Section \ref{Subsec: F-isocrystals}.
    By the description in Proposition \ref{prop: general Hdr} and the constructions of the Frobenius-stable maps $I,P$ in Section \ref{Sec_phiNmod_BTcocycles}, we have a commutative diagram with exact rows and columns:
    \begin{equation}
        \begin{tikzcd}
            &                                                          & 0 \arrow[d]                                                                                                                        & 0 \arrow[d]                                                     &   \\
0 \arrow[r] & {H^1(\Gamma,V_n)} \arrow[r] \arrow[d, equal] & {H^1_{\mathrm{dR}}(X_{\Gamma},\mathcal{V}_n)} \arrow[d, "\iota"] \arrow[r, "I"] \arrow[l, "P", dotted, bend left = 20]                                   & C_{\mathrm{har}}(V_n)^\Gamma \arrow[d] \arrow[r]                  & 0 \\
0 \arrow[r] & {H^1(\Gamma,V_n)} \arrow[r]                                & {H^1_{\mathrm{dR}}(X_{\Gamma}-D,\mathcal{V}_n)} \arrow[d,"\mathrm{Res}"] \arrow[r, "I_U"] \arrow[l, "P_U", dotted, bend left = 20] \arrow[u, dotted, bend right] & C_U(V_n)^\Gamma \arrow[d] \arrow[r] \arrow[u, dotted, bend right]\arrow[l,"T_U",dotted,bend left = 20] & 0 \\
            &                                                          & {\bigoplus_{z\in D}(\mathcal{V}_n)_{z}[1]} \arrow[d] \arrow[r] \arrow[u, dotted, bend right]                                                                               & \bigoplus_{z\in D}\mathrm{Ind}^\Gamma(V_n)^\Gamma \arrow[d]        &   \\
            &                                                          &                                                                                                                            0        & {H^1(\Gamma,C_{\mathrm{har}}(V_n)).}                               &  
\end{tikzcd}
    \end{equation}
     From the diagram we then see that the intersection of $\ker N$ with the slope-$(m+1)$ part is a nontrivial subspace. Indeed, $\ker N$ intersects non-trivially with $T_{U}(C_{U}(V_n)^\Gamma)$ where $T_U$ is the section of the middle row induced by $P_U$.
    If $\omega,\omega'$ both satisfy these properties, then their difference lies in
    \begin{equation*}
        \omega-\omega'\in \iota(H^1_{\mathrm{dR}}(X_{\Gamma},\mathcal{V}_n)_{m+1})^{N=0}=\{0\}
    \end{equation*}
    which proves uniqueness, since $N$ defines a bijection on the global cohomology decomposition $N:H^1_{\mathrm{dR}}(X_{\Gamma},\mathcal{V}_n)_{m+1}\rightarrow H^1_{\mathrm{dR}}(X_{\Gamma},\mathcal{V}_n)_{m}$.
\end{proof}
It is interesting to note that all the simple extension classes of the filtered $(\varphi,N)$-module $\Hdr(X_{\Gamma},\mathcal{V}_n)$ are parametrized by the dual space of modular forms of weight $k$.
\begin{lemm}\label{lemm: explicit Bloch-Kato exponential extension 1}
    Under the Bloch--Kato exponential map \eqref{eq: Bloch-Kato exponential 1} we have an isomorphism
    \begin{equation}\label{eq: simple extension BK modular forms}
    \mathrm{Ext}^1_{\mathrm{MF}^{\mathrm{ad}}_{\QQ_{p}^\mathrm{unr}}(\varphi,N)}(\QQ_{p}^\mathrm{unr},\Hdr(X_{\Gamma},\mathcal{V}_n)[-m-1])\cong (\mathrm{Fil}^{m+1}\Hdr(X_{\Gamma},\mathcal{V}_n))^{\vee}\cong M_{k}(X_{\Gamma})^\vee
    \end{equation}
    and the extension class $[L_i]$ of \eqref{eq: extension phiN module pullback} is identified with the element $(-,\eta_i)\in \mathrm{Fil}^{m+1}\Hdr(X_{\Gamma},\mathcal{V}_n)^\vee$ where $\eta_i\in \Hdr(X_{\Gamma},\mathcal{V}_n)$ is the unique element $\mod \mathrm{Fil^{m+1}}$ satisfying
    \begin{equation}
        \iota(\eta_i)\equiv s_i(\mathrm{cl}_i(1))\mod \mathrm{Fil}^{m+1}\Hdr(X_{\Gamma}-D_i,\mathcal{V}_n)
    \end{equation}
    where $s_i(\mathrm{cl}_i(1))\in \Hdr(X_{\Gamma}-D_i,\mathcal{V}_n)$ is the element defined by the unique $(\varphi,N)$-equivariant splitting of Lemma \ref{Lemm: phiN equivariant splitting}.
\end{lemm}
\begin{proof}
    First of all, by the Bloch--Kato exponential the LHS of \eqref{eq: simple extension BK modular forms} is identified with $\Hdr(X_{\Gamma},\mathcal{V}_n)/\mathrm{Fil}^{m+1}$ and by Proposition \ref{Prop: orthogonality filtration} it is isomorphic to $\mathrm{Fil}^{m+1}\Hdr(X_{\Gamma},\mathcal{V}_n)^\vee$. Furthermore we have the identification between the filtered piece and modular forms thanks to \cite[Proposition 6.1]{IovitaSpiess}. 
    
    Consider the pullback diagram \eqref{eq: extension phiN module pullback}. The construction in Lemma \ref{Lemm: phiN equivariant splitting} induces a Frobenius-monodromy splitting of the top row of the diagram
    \begin{align}\label{eq: phiN equivariant map E_i}
        s:\QQ_{p}^\mathrm{unr}&\rightarrow L_i\\
        1&\mapsto s_i(\mathrm{cl}_i(1)).\nonumber
    \end{align}
    From the explicit construction of the Bloch--Kato isomorphism discussed after Lemma \ref{extension_phiN_modules}, we have that $\iota$ induces an isomorphism 
    \begin{equation}
        \Hdr(X_{\Gamma},\mathcal{V}_n)/\mathrm{Fil}^{m+1}\cong L_i/\mathrm{Fil}^{0}L_i
    \end{equation}
    and $\eta_i$ is defined to be the corresponding element in $\Hdr(X_{\Gamma},\mathcal{V}_n)$ such that
    \begin{equation}
        \iota(\eta_i)\equiv s_i(\mathrm{cl}_i(1))\mod \mathrm{Fil}^{m+1}\Hdr(X_{\Gamma}-D_i,\mathcal{V}_n)
    \end{equation}
    concluding the description of the extension class $[L_i]$ under the isomorphism \eqref{eq: simple extension BK modular forms}.
\end{proof}

Similarly, we can describe the extension class of the middle column of \eqref{eq: diagram biextension phiN 1} using Lemma \ref{extension_phiN_modules_general}. Fix two classes $\mathrm{cl}_i:\QQ_{p}^\mathrm{unr}\rightarrow \bigoplus_{z\in D_i}(\mathcal{V}_n)_z^{\Gamma_z}[-m]$, and let $Q_1,Q_2$ be the images of $1$. Consider the dual shifted extension of $L_2$ that can be obtained as the push-out along the $\mathrm{cl}$ map

\begin{equation}
     \begin{tikzcd}
     0 \arrow[r] & {\bigoplus_{z\in D_2}(\mathcal{V}_n)_z^{\Gamma_z}}[-m-1] \arrow[r]  \arrow[d]& H^1_{\mathrm{dR}}(X_{\Gamma},D_2,\mathcal{V}_n)[-m-1]) \arrow[r] \arrow[d]                     & \Hdr(X_{\Gamma},\mathcal{V}_n)[-m-1]\arrow[r] \arrow[d,equal]               & 0 \\
0 \arrow[r] & {\QQ_{p}^\mathrm{unr} [-1]} \arrow[r]  & L_{2}^\vee[-1] \arrow[r]                      & \Hdr(X_{\Gamma},\mathcal{V}_n)[-m-1]\arrow[r]                & 0 
\end{tikzcd}
\end{equation}
In the previous top exact sequence we have used the fact that the relative de Rham cohomology is dual to the open cohomology under the Poincaré pairing described in Section \ref{Subsec: Poincare duality}.
Construct the biextension obtained from the two classes $\mathrm{cl}_i$ by pulling back and pushing out the diagram \eqref{eq: diagram biextension phiN 1}
\begin{equation}\label{eq: biextension phiN}
\begin{tikzcd}
        &                                                        &                                                           0\arrow[d] & 0 \arrow[d]                                                            &   \\
           0 \arrow[r]     &     {\QQ_{p}^\mathrm{unr}[-1]} \arrow[r] \ar[equal]{d}                                                    &    {L_2^{\vee}[-1]} \arrow[r]  \arrow[d]                                                         & {\Hdr(X_{\Gamma},\mathcal{V}_n)[-m-1]} \arrow[d] \arrow[r]                          &  0 \\
0 \arrow[r] & {\QQ_{p}^\mathrm{unr}[-1]} \arrow[r] & {L} \arrow[r] \arrow [d]& {L_1} \arrow[r] \arrow[d] & 0 \\
            &                                                         &                                                          {\QQ_{p}^\mathrm{unr}} \arrow[d]  \ar[equal]{r} & {\QQ_{p}^\mathrm{unr}} \arrow[d]                &   \\
            &                                                         &                                                            0  & 0                                                                      &  .
\end{tikzcd}
\end{equation}

 Lemma \ref{extension_phiN_modules_general} explicitly identifies the extension class $[L]$ as an element in 
\begin{equation}\label{eq: extension group relative cohomology}
\mathrm{Ext}^1_{\mathrm{MF}^{\mathrm{ad}}_{\QQ_{p}^\mathrm{unr}}(\varphi,N)}(\QQ_{p}^\mathrm{unr},L_2^{\vee}[-1])\cong \QQ_{p}\oplus L_2^{\vee}[-1]/\mathrm{Fil}^{0}(L_2^{\vee}[-1])
\end{equation}
where $L_2[-1]$ satisfies all of the assumptions of Lemma \ref{extension_phiN_modules_general}. Observe that, by the Poincaré pairing and the interplay with filtration (Proposition \ref{Prop: orthogonality filtration}), we can identify the group of extensions with
\begin{equation}
    L_2^{\vee}[-1]/\mathrm{Fil}^{0}(L_2^{\vee}[-1])\cong (\mathrm{Fil}^{0}L_2)^\vee.
\end{equation}

The extension class corresponding to $L$ in \eqref{eq: biextension phiN} can be determined as follows.

\begin{lemm}\label{lemm: explicit char element in extension group}
Let $\iota_{L_2}$ be the injection of $L_2$ in  $H^1_{\mathrm{dR}}(X_{\Gamma}-D_2,\mathcal{V}_n)$ \eqref{eq: extension phiN module pullback} and $\iota$ be the injection of $ \Hdr(X_{\Gamma},D_2,\mathcal{V}_n)$ in $\Hdr(X_{\Gamma}-D_1,D_2,\mathcal{V}_n)$.
     The element $[L]$ in the extension group of $L_2^\vee[-1]$ by $\QQ_{p}^\mathrm{unr}$ is given by
     \begin{equation}
         (N_L,(\eta_L,\iota_{L_2}(-)))\in \QQ_{p}\oplus (\mathrm{Fil}^{0}L_2)^\vee
     \end{equation}
     where $N_L\in\QQ_{p}$,  and $\eta_L\in H^1_{\mathrm{dR}}(X_{\Gamma},D_2,\mathcal{V}_n)_m$ satisfies the following properties 
    \begin{enumerate}[(i)]
    \item $\iota(\eta_L)\equiv \omega_{Q_1} \mod \mathrm{Fil}^{m+1}\Hdr(X_{\Gamma}-D_1,D_2,\mathcal{V}_n)\quad$ for $\omega_{Q_1}\in \Hdr(X_{\Gamma}-D_1,D_2,\mathcal{V}_n)_{m+1}$,
        \item $\mathrm{Res}(\omega_{Q_1})=Q_{1}$,
        \item $N(j(\omega_{Q_1}))=0\quad $ in $\Hdr(X_{\Gamma}-D_1,\mathcal{V}_n)$. 
    \end{enumerate}
    The cohomology class $\omega_{Q_1}$ is uniquely characterized by these properties. 
\end{lemm}

\begin{proof}
    This time we need to apply Lemma \ref{extension_phiN_modules_general}, the general version of Lemma \ref{extension_phiN_modules}. We start by constructing a $\varphi$-equivariant section of the central residue map of the following diagram
    \begin{equation}\label{eq: extension of relative and global cohomology}
        \begin{tikzcd}
            0 \arrow[d]& 0 \arrow[d]\\
            {\Hdr(X_{\Gamma},D_2,\mathcal{V}_n)[-m-1]} \arrow[r]\arrow[d] & {\Hdr(X_{\Gamma},\mathcal{V}_n)[-m-1]}\arrow[d] \\
            {\Hdr(X_{\Gamma}-D_1,D_2,\mathcal{V}_n)[-m-1]}\arrow[r]\arrow[d,"\mathrm{Res}"] & {\Hdr(X_{\Gamma}-D_1,\mathcal{V}_n)[-m-1]}\arrow[d,"\mathrm{Res}"] \\
            {\bigoplus_{z\in D_1}(\mathcal{V}_n)_z^{\Gamma_z}[-m]} \arrow[d]\arrow[r,equal]& {\bigoplus_{z\in D_1}(\mathcal{V}_n)_z^{\Gamma_z}[-m]} \arrow[d] \arrow[u,dotted,bend left ]\\
            0 & 0.
        \end{tikzcd}
    \end{equation}
    The dotted arrow is given by the $(\varphi,N)$-equivariant section constructed in Lemma \ref{Lemm: phiN equivariant splitting}. Consider the commutative diagram described by decomposing the cohomology according to Proposition \ref{prop: general Hdr}
    \begin{equation}\label{eq: commutative diagram relative open with decomposition cocycle}
        \begin{tikzcd}
C_{U_1}(V_n)^{\Gamma} \arrow[r,equal] \arrow[d,dotted,bend left]                                                   & C_{U_1}(V_n)^\Gamma \arrow[d,dotted,bend left]                                                         &   \\
{H^1_{\mathrm{dR}}(X_{\Gamma}-D_1,D_2,\mathcal{V}_n)} \arrow[r,"j"] \arrow[d,dotted,bend left]\arrow[u,"I_{U_1}"] & {H^1_{\mathrm{dR}}(X_{\Gamma}-D_1,\mathcal{V}_n)} \arrow[r] \arrow[u,"I_{U_1}"] \arrow[d,dotted,bend left]& 0 \\
{H^1(\Gamma,\mathcal{K}^{\bullet}_{D_2}(V_n))} \arrow[r] \arrow[u]        & {H^1(\Gamma,V_n)} \arrow[r] \arrow[u]                                 & 0.
\end{tikzcd}
    \end{equation}
    In this way, we can identify the following subspaces
    \begin{equation}
        H^1_{\mathrm{dR}}(X_{\Gamma}-D_1,D_2,\mathcal{V}_n)_{m+1}\cong H^1_{\mathrm{dR}}(X_{\Gamma}-D_1,\mathcal{V}_n)_{m+1}\cong C_{U_1}(V_n)^{\Gamma}
    \end{equation}
These identifications define a splitting of the map $j$ restricted to the slope-$(m+1)$ part. In this way we have constructed a $\varphi$-equivariant splitting of the central residue map in \eqref{eq: extension of relative and global cohomology} giving $\omega_{Q_1}\in \Hdr(X_{\Gamma}-D_1,D_2,\mathcal{V}_n)_{m+1}$,
       satisfying 
       \begin{equation}
           \mathrm{Res}(\omega_{Q_1})=Q_{1},\quad N(j(\omega_{Q_1}))=0 \text{ in }\Hdr(X_{\Gamma}-D_1,\mathcal{V}_n).
       \end{equation}
It is clear from the biextension diagram \eqref{eq: biextension phiN} that our construction gives, by abuse of notation, an element $\omega_{Q_1}\in L$. In order to obtain an element in $(\mathrm{Fil}^0L_2)^\vee$ corresponding to the extension class, following Lemma \ref{extension_phiN_modules_general}, there exists an element $\eta_L\in \Hdr(X_{\Gamma},D_2,\mathcal{V}_n)$ congruent  to $\omega_{Q_1}$ modulo filtration 
\begin{equation}
\iota(\eta_L)\equiv \omega_{Q_1} \mod \mathrm{Fil}^{m+1}\Hdr(X_{\Gamma}-D_1,D_2,\mathcal{V}_n).    
\end{equation}
Since $\mathrm{Fil}^{m+1}\Hdr(X_{\Gamma},D_2,\mathcal{V}_n)$ and $\Hdr(X_{\Gamma},D_2,\mathcal{V}_n)_m$ span the entire cohomology group by the results in Section \ref{Sec_phiNmod_BTcocycles}, we can then take $\eta_L$ of slope $m$. Under the Bloch--Kato exponential map we can then identify the class $[L]$ with 
    \begin{equation}
        [L]=(N_L, (\eta_L,\iota_{L_2}(-)))\in \QQ_{p}\oplus (\mathrm{Fil}^0L_2)^{\vee}
    \end{equation}
    where $\iota_{L_2}$ is the injection of $L_2$ in  $H^1_{\mathrm{dR}}(X_{\Gamma}-D_2,\mathcal{V}_n)$ \eqref{eq: extension phiN module pullback} and $N_L$ is the projection onto the $\mathbb{Q}_p^{\mathrm{unr}}[-1]$ component of $N(\omega_{Q_1})$ as discussed in Lemma \ref{extension_phiN_modules_general}.
\end{proof}

Recall from Proposition \ref{Prop: residue sequence filtration} the decomposition
\begin{equation}\label{eq: decomposition de Rham}
    \Hdr(X_{\Gamma},\mathcal{V}_n)=\mathrm{Fil}^{m+1}\oplus \Hdr(X_{\Gamma},\mathcal{V}_n)_m.
\end{equation}
This will be our choice of decomposition of the de Rham realization needed to define the $p$-adic height pairing.
\begin{theo}\label{Theo: local p-adic height as Coleman integral}
     The local $p$-adic height pairing of the biextension $[E]$ obtained from the class maps $\mathrm{cl}_i$ is given by
    \begin{equation}
        h(e_1,e_2)_{E,v}=-\mathrm{Tr}_{K_v/\Qp}(\eta_L,\Psi_{Q_2})
    \end{equation}
    where $\eta_L\in H^1_{\mathrm{dR}}(X_{\Gamma},D_2,\mathcal{V}_n)$ is the class described in Lemma \ref{lemm: explicit char element in extension group} and $\Psi_{Q_2}$ is the Coleman--Gross differential (Definition \ref{def: Coleman-Gross differential}) associated to $Q_2$. If we further assume that the divisor $D_2$ reduces to a single vertex in the special fiber and $\sum_{z\in D_2}Q_{2,z}/\#\Gamma_z=0$, then the local $p$-adic height of the biextension $[E]$ can be explicitly computed by
    \begin{equation}
        h(e_1,e_2)_{E,v}=\mathrm{Tr}_{K_v/\Qp}\left(\int_{D_2}(\Psi_{Q_1},Q_2)dz\right)=\mathrm{Tr}_{K_v/\Qp}\left(\sum_{z\in D_2}\frac{(F_{\Psi_{Q_1}}(z),Q_{2,z})_{\Gamma}}{\#\Gamma_z}\right)
    \end{equation}
    where $\Psi_{Q_1}$ is the Coleman--Gross differential associated to $Q_1$.
\end{theo}

\begin{proof}
    Recall from Section \ref{Subsec: Local $p$-adic heights of biextensions} that for a biextension $E$ defined over a number field $K$ where $p$ is unramified and a place $v|p$, the local $p$-adic height of the class $[E]\in H^1_{\mathrm{st}}(K_v,E_2)$ is defined by
    \begin{equation}
        h(e_1,e_2)_{E,v}=-l_v(w([E_v])).
    \end{equation}
    where $w$ is the splitting of the bottom exact sequence
\begin{equation}\label{eq: exact sequence selmer groups}
    \begin{tikzcd}[scale cd = 0.85]
0 \arrow[r] & \QQ_{p}\oplus K_v \arrow[r] \arrow[d, "\sim"] & \QQ_{p}\oplus DR(E_2)/\mathrm{Fil}^0 \arrow[r] \arrow[d, "\sim"] & DR(V)/\mathrm{Fil}^0 \arrow[r] \arrow[d, "\sim"] \arrow[l,dotted, bend left = 20 , "w'"{yshift = 0.4cm}]& 0 \\
0 \arrow[r] & {H^1_{\mathrm{st}}(K_v,\Qp(1))} \arrow[r] & {H^1_{\mathrm{st}}(K_v,E_2)} \arrow[r] \arrow[l,dotted,bend left = 25,"w"{yshift = 0.3cm}]             & {H^1_{\mathrm{st}}(K_v,V)} \arrow[r]    & 0
\end{tikzcd}
\end{equation}
where the $p$-adic Galois representations are given by
\begin{equation}
    V=\Het(X_M\otimes\overline{\QQ},\mathbb{L}_n)^G(m+1)
\end{equation}
and $E_2$ is the push-out of the dual of the extension
\begin{equation}
0\rightarrow\Het(X_M\otimes\overline{\QQ},\mathbb{L}_n(m+1))^G\rightarrow\Het((X_M-D_2)\otimes\overline{\QQ},\mathbb{L}_n(m+1))^G\rightarrow\bigoplus_{x\in D_2}(\mathbb{L}_n)_x^{G_x}(m)\rightarrow 0
\end{equation}
under the class map $\mathrm{cl}_2$.
The map $w$ is induced by an explicit splitting of the upper exact sequence. Recall that $K_v$ is mapped isomorphically to itself through the first horizontal map \eqref{eq: commutative diagram crystalline extension BlochKato}. Furthermore, we can identify, via Poincaré duality, the quotients in the upper exact sequence as
\begin{equation}\label{eq: top exact sequence selmer groups 1}
    \begin{tikzcd}
0 \arrow[r] & K_v \arrow[r] & (\mathrm{Fil}^0\mathrm{DR}(E_2))^{\vee} \arrow[r]  & (\mathrm{Fil}^{0}\mathrm{DR}(V))^\vee \arrow[r] & 0. 
\end{tikzcd}
\end{equation}
In order to study and explicitly describe the unique splitting of this exact sequence, we now pass to the maximal unramified extension $\QQ_{p^{\mathrm{unr}}}$. In this way, we can apply the explicit description in terms of the analytic quotient $X_{\Gamma}$.
In particular we obtain a sequence 
\begin{equation}\label{eq: top exact sequence selmer groups 2}
    \begin{tikzcd}
0 \arrow[r] & \QQ_{p}^\mathrm{unr} \arrow[r] & (\mathrm{Fil}^0L_2)^{\vee} \arrow[r]  & (\mathrm{Fil}^{m+1}\Hdr(X_{\Gamma},\mathcal{V}_n))^\vee \arrow[r] & 0. 
\end{tikzcd}
\end{equation}
inducing a dual exact sequence contained in the usual residue extension

\begin{equation}\label{eq: filtered extension phiN module pullback}
    \begin{tikzcd}[scale cd = 0.9]
0 \arrow[r] & {\mathrm{Fil}^{m+1}\Hdr(X_{\Gamma},\mathcal{V}_n)} \arrow[r] \arrow[d, equal] & \mathrm{Fil}^{0}L_{2} \arrow[r] \arrow[l,dotted,bend left = 20,"w'^\vee"{yshift = 0.4cm}]\arrow[d,"\iota_{L_2}"]                       & \QQ_{p}^\mathrm{unr} \arrow[r] \arrow[d,"\mathrm{cl}_2"]               & 0 \\
0 \arrow[r] & {\mathrm{Fil}^{m+1}\Hdr(X_{\Gamma},\mathcal{V}_n)} \arrow[r,"\iota"]                                & {\mathrm{Fil}^{m+1}\Hdr(X_{\Gamma}-D_2,\mathcal{V}_n)} \arrow[r,"\mathrm{Res}"] & {\bigoplus_{z\in D_2}\mathrm{Fil}^{m}(\mathcal{V}_n)_z^{\Gamma_z}} \arrow[r] & 0.
\end{tikzcd}
\end{equation}
By Lemma \ref{lemm: explicit char element in extension group} the class $[L]$, under the Bloch--Kato isomorphism, is sent to
\begin{equation}
    (N_L,(\eta_L,\iota_{L_2}(-)))\in \QQ_{p}\oplus (\mathrm{Fil}^{0}L_{2})^\vee
\end{equation}
with $\eta_{L}\in \Hdr(X_{\Gamma},D_2,\mathcal{V}_n)$ satisfying the properties prescribed in the lemma.
In Subsection \ref{Subsec: Local $p$-adic heights of biextensions} we have described a section of the top exact sequence that Neková\v{r} constructs in \cite{nekovavr1993p}.
Explicitly this is given by
\begin{equation}
\begin{tikzcd}
    w'^\vee:\mathrm{Fil}^{0}L_{2}\arrow[r] & L_2\arrow[r,"\alpha"]& H^1_{\mathrm{dR}}(X_{\Gamma},\mathcal{V}_n )\arrow[r]& \mathrm{Fil}^{m+1}H^1_{\mathrm{dR}}(X_{\Gamma},\mathcal{V}_n)
\end{tikzcd}
\end{equation}
where the first map is the canonical inclusion, $\alpha$ is the unique $(\varphi,N)$-equivariant splitting of the canonical inclusion and the last morphism is the projection according to the decomposition \eqref{eq: decomposition de Rham}. This map exists in more generality as the composition of the equivalent maps
\begin{equation}
\begin{tikzcd}
    \mathrm{Fil}^{0}L_{2}\arrow[r] \arrow[d,hook]& L_2\arrow[r,"\alpha"]\arrow[d,hook]& H^1_{\mathrm{dR}}(X_{\Gamma},\mathcal{V}_n )\arrow[r]\arrow[d,equal]& \mathrm{Fil}^{m+1}H^1_{\mathrm{dR}}(X_{\Gamma},\mathcal{V}_n)\arrow[d,equal]\\
    \mathrm{Fil}^{m+1}\Hdr(X_{\Gamma}-D_2,\mathcal{V}_n)\arrow[r] & \Hdr(X_{\Gamma}-D_2,\mathcal{V}_n)\arrow[r]&\Hdr(X_{\Gamma},\mathcal{V}_n)\arrow[r]&\mathrm{Fil}^{m+1}\Hdr(X_{\Gamma},\mathcal{V}_n).
\end{tikzcd}
\end{equation}
The Frobenius-monodromy equivariant splitting is given by Lemma \ref{Lemm: phiN equivariant splitting}. Let $\omega_{Q_2}\in \Hdr(X_{\Gamma}-D_2,\mathcal{V}_n)$ be the $(\varphi,N)$-equivariant lift of $Q_2$.
The splitting of the dual filtered exact sequence \eqref{eq: filtered extension phiN module pullback} can then be given as 
\begin{align}
\QQ_{p}^\mathrm{unr}&\rightarrow \mathrm{Fil}^{0}L_2\\
1&\mapsto \Psi_{Q_2}=\omega_{Q_2}-\eta_{Q_2}
\end{align}
where $\eta_{Q_2}\in \Hdr(X_{\Gamma}-D_2,\mathcal{V}_n)_m\cong H^1(\Gamma,V_n)$ is the unique slope-$m$ element such that 
\begin{equation}
    \omega_{Q_2}\equiv \eta_{Q_2}\mod \mathrm{Fil}^{m+1}\Hdr(X_{\Gamma}-D_2,\mathcal{V}_n).
\end{equation}
In particular, $\Psi_{Q_2}$ is the Coleman--Gross differential associated to $Q_2$.
We can then see that the splitting of the exact sequence \eqref{eq: exact sequence selmer groups} is given by
\begin{align}\label{eq: explicit splitting de rham realization theorem}
   \QQ_{p}\oplus DR(E_2)/\mathrm{Fil}^0&\rightarrow  \QQ_{p} \oplus K_v\\
   (N_L,(\eta_L,\iota_{L_2}(-)))&\mapsto (N_L,(\eta_L,\Psi_{Q_2}))\nonumber.
\end{align}
    Recall that we chose $l_v=\log_p\circ N_{K_v/\Qp}$ to be the cyclotomic logarithm along the Iwasawa branch $\log_p(p)=0$. Under the Kummer isomorphism \eqref{eq: Kummer isomorphism}, we conclude that the $p$-adic height is given by the projection of the second component of \eqref{eq: explicit splitting de rham realization theorem} composed with the trace map. By Lemma \ref{Lemm: decomposition IP Poincare pairing} we have 
    \begin{equation}\label{eq: initial pairing IP}
        (\eta_{L},\Psi_{Q_2})=(P_{D_2}(\eta_L),I_{U_2}(\Psi_{Q_2}))_{\Gamma}-(I(\eta_L),P(\Psi_{Q_2}))_{\Gamma}.
    \end{equation}
    Since $\eta_L\in H^1_{\mathrm{dR}}(X_{\Gamma},D_2,\mathcal{V}_n)_m=\ker(I)$
    we can simplify the previous expression to
    \begin{equation}\label{eq: initial pairing IP simplified}
        (\eta_{L},\Psi_{Q_2})=(P_{D_2}(\eta_L),I_{U_2}(\Psi_{Q_2}))_{\Gamma}.
    \end{equation}
     Let $\tilde{\Psi}_{Q_1}\in \mathrm{Fil}^{m+1}\Hdr(X_{\Gamma}-D_1,D_2,\mathcal{V}_n)$ be the element that, under condition $(i)$ of Lemma \ref{lemm: explicit char element in extension group}, is given by
    \begin{equation}
        \tilde{\Psi}_{Q_1}=\omega_{Q_1}-\iota(\eta_L).
    \end{equation}
    This element satisfies the following properties:
    \begin{itemize}
        \item $\mathrm{Res}(\tilde{\Psi}_{Q_1})=\mathrm{Res}(\omega_{Q_1})=Q_1$,
        \item $P_{D_2}(\tilde{\Psi}_{Q_1})=-P_{D_2}(\eta_L)\in H^1(\Gamma,\mathcal{K}_{D_2}(V_n))$,
        \item $I_{U_1}(\tilde{\Psi}_{Q_1})=I_{U_1}(\omega_{Q_1})\in C^1_{U_1}(V_n)$.
    \end{itemize}
    This element maps to the Coleman--Gross differential $\Psi_{Q_1}\in \Hdr(X_{\Gamma}-D_1,\mathcal{V}_n)$.
     Explicitly we have
     \begin{align}
         P_{D_2}(\tilde{\Psi}_{Q_1})&=([F_{\tilde{\Psi}_{Q_1}}],(F_{\tilde{\Psi}_{Q_1}}(z))_{z\in D_2}).
     \end{align}
    Fix $\Gamma'\subseteq \Gamma$ a free subgroup with generators $\gamma_1,\dots,\gamma_g$. Let $\mathcal{F}$ be a good fundamental domain for the action of $\Gamma'$ on $\mathcal{T}_p$ and $b_1,\cdots,b_g,c_1,\cdots,c_g$ its free edges in the sense of de Shalit \cite{Shalit1989}. The pairing is then given by the explicit formula \eqref{eq: pairing on cocycles}
    \begin{equation}\label{eq: height as pairing on cocycles}
        (\eta_{L},\Psi_{Q_2})=-\frac{1}{[\Gamma:\Gamma']}\sum_{i=1}^g([F_{\tilde{\Psi}_{Q_1}}](\gamma_i),(\mathrm{Res}_{c_i}(\omega_{Q_2})))_{\Gamma}-\sum_{z\in D_2}\frac{(F_{\tilde{\Psi}_{Q_1}}(z),Q_{2,z})_{\Gamma}}{\#\Gamma_z}.
    \end{equation}
    Observe now that under the condition that $D_2$ reduces to a single vertex and 
    \begin{equation}
        \sum_{z\in D_2}Q_{2,z}/\#\Gamma_{z}=\sum_{z\in D_2}\mathrm{Res}_z(\omega_{Q_2})/\#\Gamma_{z}=0,
    \end{equation}
    the element $(\mathrm{Res}_{e}(\omega_{Q_2}))_{e\in\mathcal{E}}\in C^1(V_n)$ lies in $C^1_{\mathrm{har}}(V_n)^\Gamma$ by \eqref{eq: harmonic condition C_U^1}. Since $N(\omega_{Q_2})=0$, the harmonic part is trivial, so $(\mathrm{Res}_{e}(\omega_{Q_2}))_{e\in\mathcal{E}}=0$. The first term of the pairing \eqref{eq: height as pairing on cocycles} then vanishes, giving the simplified expression
    \begin{equation}
        (\eta_{L},\Psi_{Q_2})=-\sum_{z\in D_2}\frac{(F_{\tilde{\Psi}_{Q_1}}(z),Q_{2,z})_{\Gamma}}{\#\Gamma_z}.
    \end{equation}
    As a sanity check, note that the formula is independent of the choice of Coleman integral of $\Psi_{Q_1}$ since the residues of $Q_2$ add up to 0. Furthermore observe that the pairing is independent of the choice of the lift $\tilde{\Psi}_{Q_1}$ since any two lifts differ by an element of $\bigoplus_{z\in D_2}(\mathrm{Fil}^{m+1}\mathcal{V}_n)_z^{\Gamma_z}$, which pairs to $0$ with $Q_2$. We can then compute the Coleman integral $F_{\tilde{\Psi}_{Q_1}}$ from the meromorphic modular forms defining $\Psi_{Q_1}$, concluding the proof.
\end{proof}

\begin{rema}
    It is important to point out that a different choice of branch of the $p$-adic logarithm will introduce a correction by the monodromy factor $N_L$.
\end{rema}
    \begin{rema}
        Assuming a similar degeneracy condition for the divisor $D_1$, the explicit computation in the previous proof shows that the height pairing is symmetric. This is the case for our Heegner biextensions. Indeed, we can consider a lift $\tilde{\Psi}_{Q_2}\in \Hdr(X_{\Gamma}-D_2,D_1,\mathcal{V}_n)$ of the Coleman--Gross differential of $Q_2$ satisfying the same properties. Since the Poincaré pairing is orthogonal with respect to the filtration $\mathrm{Fil}^{m+1}$ we obtain
     \begin{align}\label{eq: pairing Coleman-Gross differentials}
         0&=(\tilde{\Psi}_{Q_1},\tilde{\Psi}_{Q_2})=(P_{D_2}(\tilde{\Psi}_{Q_1}),I_{U_2}(\tilde{\Psi}_{Q_2}))_{\Gamma}-(I_{U_1}(\tilde{\Psi}_{Q_1}),P_{D_1}(\tilde{\Psi}_{Q_2}))_{\Gamma}=\\
         &=-(P_{D_2}(\eta_L),I_{U_2}(\tilde{\Psi}_{Q_2}))_{\Gamma}-(I_{U_1}(\omega_{Q_1}),P_{D_1}(\tilde{\Psi}_{Q_2}))_{\Gamma} \label{eq: pairing Coleman-Gross differentials 2}.
     \end{align}
     This turns \eqref{eq: initial pairing IP simplified} into
     \begin{equation}
         (\eta_{L},\Psi_{Q_2})=-(I_{U_1}(\omega_{Q_1}),P_{D_1}(\tilde{\Psi}_{Q_2}))_{\Gamma}.
     \end{equation}
    \end{rema}
    
\subsection{Local heights away from $p$}\label{Subsec: local heights away from p}
Let $V=\Het(X_M\otimes \overline{\QQ},\mathbb{L}_n)^G(m+1)$ be the $p$-adic Galois representation. We recall from \cite{Bry89}, \cite{MR1265545} and \cite{Nekovar1995} the known results on the local heights away from $p$.
\begin{lemm}
    Let $F$ be a finite extension of $\QQ_l$ with $l\neq p$. Then 
    \begin{equation}
        H^i(F,V)=0\quad \text{for }i=0,1,2.
    \end{equation}
\end{lemm}
\begin{proof}
    Let $\mathbb{T}$ be the subalgebra of $\mathrm{End}(M_k(X,\QQ))$ generated by the Hecke operators $T_l$ for $l\nmid N$ and $U_l$ for $l\mid N$. The $p$-adic representation $V$ is a free $\mathbb{T}_{\Qp}$-module of rank 2 that decomposes into eigenspaces $V_{\mathfrak{p}}(f)$, for eigenforms $f\in M_k(X,\QQ)$. Under the Jacquet--Langlands correspondence, Iovita and Spie{\ss} \cite[Lemma 5.8]{IovitaSpiess} proved that these eigenspaces are isomorphic to $p$-adic representations $V_{\mathfrak{p}}(f_\infty)$ attached to the associated elliptic modular form $f_{\infty}$. The lemma then follows from \cite[Lemma 2.12]{Nekovar1995} in the elliptic modular case.
\end{proof}

Now let $\mathcal{X}$ be a model for $X_M\otimes K_v^{\mathrm{unr}}$, i.e., a proper flat scheme over $\mathcal{O}_{K_v}^{\mathrm{unr}}$ such that 
\begin{equation}
    \mathcal{X}\times\operatorname{Spec}(K_v^{\mathrm{unr}})\cong X_M\otimes  K_v^{\mathrm{unr}}.
\end{equation} 
We distinguish two cases: 
\begin{itemize}
    \item if $v\nmid \mathrm{disc}(B)$ then we take for $\mathcal{X}$ the regular model constructed by Buzzard \cite{IntegralModelsBuzzard};
    \item if $v\mid \mathrm{disc}(B)$ then we consider the algebraization of the formal model described by Boutot--Carayol \cite{Boutot1991UniformisationPD} of the $v$-adic uniformization of \v{C}erednik--Drinfeld.
\end{itemize}
In particular, if $v\nmid NM$ then the model is smooth over $\mathcal{O}_{K_v}^{\mathrm{unr}}$.
Consider once again two reduced effective divisors $D_1,D_2$ defined over $K_1,K_2$ with disjoint support. Let $\underline{D_1}$, $\underline{D_2}$ be the Zariski closures of $D_1,D_2$ in the model. Assume that both divisors are contained in the regular locus $\mathcal{X}_M^{\mathrm{reg}}\subset \mathcal{X}_M$. Consider two maps of Galois representations
\begin{equation}
    \mathrm{cl}_i:\Qp\rightarrow \oplus_{x\in D_i}(\mathbb{L}_n)_x^{G_x}(m)
\end{equation} and let $Q_i=\mathrm{cl}_i(1)$. 
The maps $\mathrm{cl}_i$ induce two extensions $e_1,e_2$ and the natural biextension $E$ splits locally at $v$ as $E_v=V_v\oplus U_v$ as explained in Section \ref{subsubsec: general heights away from p}. Assume now that there exist cohomology classes on the model $\mathcal{Q}_i\in H^2_{\mathrm{\acute{e}t},\underline{D_i}}(\mathcal{X},\mathbb{L}_n(m+1))^G$ restricting to 
\begin{equation}
    Q_i\in H^2_{\mathrm{\acute{e}t},D_i}(X\otimes K_v^{\mathrm{unr}},\mathbb{L}_n(m+1))^G\cong H^0_{\mathrm{\acute{e}t}}(D_i,\iota_{D_i*}\mathbb{L}_n(m))^G=\oplus_{x\in D_i}(\mathbb{L}_n)_x^{G_x}(m)
\end{equation}
under the pullback to the generic fiber. We can then express the height pairing in terms of these classes.
\begin{lemm}\label{lemm: local height pairing cup product}
    Assume that the class $\mathcal{Q}_i$ has image zero in $H^2_{\mathrm{\acute{e}t}}(\mathcal{X},\mathbb{L}_n(m+1))^G$ under the connecting morphism of the long exact sequence of relative cohomology. Then 
    \begin{equation}
        h(e_1,e_2)_{E,v}=-l_v(\pi_v)\cdot \mathrm{Tr}(\mathcal{Q}_1\cup\mathcal{Q}_2)
    \end{equation}
    where the cup product is an element of $H^4_{\mathrm{\acute{e}t},c}(\mathcal{X},\Qp(2))^G$ and $\operatorname{Tr}$ is the trace map
    \begin{equation}
        \operatorname{Tr}:H^4_{\mathrm{\acute{e}t},c}(\mathcal{X},\Qp(2))^G\rightarrow \Qp.
    \end{equation}
\end{lemm}
\begin{proof}
    See \cite[Proposition 4.10]{Bry89} and \cite{MR1265545}. As pointed out by \cite[II.2.16]{Nekovar1995}, there is a minus sign correction that does not appear in \cite{Bry89}.
\end{proof}

We would like to explicitly characterize the cup product of the extended cohomology class in terms of intersections of divisors. To do this, assume that $Q_i$ extends to sections
\begin{equation}
    \underline{Q_i}\in H^0_{\mathrm{\acute{e}t}}(\underline{D_i},\iota_{D_i,*}\mathbb{L}_n(m))^G.
\end{equation}
 If $y,z$ are two points of $\underline{D_1},\underline{D_2}$, following \cite{Nekovar1995}, we define the \emph{local intersection index} at a point $x$ in $\mathcal{X}$ to be
\begin{equation}
    (\underline{Q_1},\underline{Q_2})_x:=(\underline{y},\underline{z})_x(\underline{Q_1}_{x},\underline{Q_2}_{x})
\end{equation}
where $(\underline{y},\underline{z})_x$ denotes the usual intersection number on $\mathcal{X}^{\mathrm{reg}}$. 

\begin{theo}\label{Theo: intersection theory away from p}
     Assume that the cohomology classes
     \begin{equation}\label{eq: extension divisor tate vector heigh pairing}
         \mathcal{Q}_i=\underline{Q_i}\cup \mathrm{cl}(\underline{D_i})\in H^2_{\mathrm{\acute{e}t},\underline{D_i}}(\mathcal{X},\mathbb{L}_n(m+1))^G
     \end{equation}
     satisfy the assumption of Lemma \ref{lemm: local height pairing cup product}. The local height pairing is given by
    \begin{equation}\label{eq: explicit local height away from p}
        h(e_1,e_2)_{E,v}=-l_v(\pi_v)\cdot\sum_{x\in \underline{D_1}\cap \underline{D_2}}(\underline{Q_1},\underline{Q_2})_x
    \end{equation}
\end{theo}
\begin{proof}
    See \cite[II.2.16]{Nekovar1995} and \cite{MR1265545}, \cite[Theorem 4.3]{Bry89}.
\end{proof}
\begin{rema}\label{rem: smoothnes vanishing H2}
    The picture simplifies when the global cohomology group $H^2_{\mathrm{\acute{e}}t}(\mathcal{X},\mathbb{L}_n(m+1))=0$. In this case, the assumption of Lemma \ref{lemm: local height pairing cup product} is satisfied, so that the local height computation simplifies to the expression \eqref{eq: explicit local height away from p}. Under smooth proper base change, this is always the case when $v$ is a place of good reduction. The non-vanishing of the global $H^2$ is the same obstacle that the explicit local height with trivial coefficients has when dealing with bad reduction. In that case, a correction by a vertical divisor needs to be introduced.
\end{rema}

\subsubsection{Local intersection on the $v$-adically uniformized curve}\label{subsubsec: Local intersection on $v$-adic uniformized curve} To study the global cohomology we will adapt some of the arguments from \cite[14.5.5]{KM85}.
Let $l|\operatorname{disc}(B)$ be a prime different from $p$ and let $v$ be a place above $l$. By the \v{C}erednik--Drinfeld theorem (Theorem \ref{CerednikDrinfeld_padic_uniformization_2}), we can explicitly characterize the bad reduction of the special fiber $\overline{C}=\mathcal{X}\times \operatorname{Spec}(\overline{\mathbb{F}_l})$
\begin{equation}
    \begin{tikzcd}
        \overline{C} \arrow[r,"j",hook]\arrow[d,"f"] & \mathcal{X}\arrow[d,"g"] \\
        \operatorname{Spec}(\overline{\mathbb{F}_l}) \arrow [r,hook] & \operatorname{Spec}(\mathcal{O}_v^{\mathrm{unr}}). 
    \end{tikzcd}
\end{equation}
In particular, the irreducible components $C_i$ of $\overline{C}$ are isomorphic to $\mathbb{P}^1_{\overline{\mathbb{F}}_l}$. By the proper base change theorem and the property of strictly henselian bases, we have
\begin{equation}
    H^2_{\mathrm{\acute{e}}t}(\mathcal{X},\mathbb{L}_n(m+1))\cong (R^2g_*\mathbb{L}_n(m+1))_v\cong  H^2_{\mathrm{\acute{e}}t}(\overline{C},j^*\mathbb{L}_n(m+1)).
\end{equation}
Consider now the normalization of the special fiber
\begin{equation}
    \nu: \coprod_j C_j\rightarrow \overline{C}.
\end{equation}
This gives a long exact sequence in cohomology that identifies the second étale cohomology
\begin{equation}
    H^2_{\mathrm{\acute{e}}t}(\overline{C},\mathbb{L}_n(m+1))\cong \bigoplus_j H^2_{\mathrm{\acute{e}}t}(C_j,\mathbb{L}_n(m+1)).
\end{equation}
Under Poincaré duality, the last term can be identified with
\begin{equation}
    \bigoplus_{j}H^0_{\mathrm{\acute{e}}t}(C_j,\mathbb{L}_n(m))\cong \bigoplus_j \mathbb{L}_n(m)_{z_j}
\end{equation}
where $z_j$ is a point of the component $C_j$. The following proposition will help us simplify the computation of the local height pairing in the case of Heegner cycles.

\begin{prop}\label{prop: vanishing of H2 on v-adic uniformization}
    Let $\underline{Q_i}\in H^0_{\mathrm{\acute{e}t}}(\underline{D_i},\iota_{D_i,*}\mathbb{L}_n(m))^G$ be the extended cohomology class supported on the divisor $\underline{D_i}$. Suppose that the specialization to every irreducible component $C_j$ satisfies the property
    \begin{equation}
        \sum_{\overline{x}\in C_j}\underline{Q_i}_{x}/\#\Gamma_{z_j}=0.
    \end{equation}
    Then the cohomology class $\mathcal{Q}_i$ defined by \eqref{eq: extension divisor tate vector heigh pairing} satisfies the assumption of Lemma \ref{lemm: local height pairing cup product}.
\end{prop}
\begin{proof}
    Under the previous characterization the connecting map in relative cohomology is given by
    \begin{equation}
        H^1_{\mathrm{\acute{e}t}}(\mathcal{X}-\underline{D}_i,\mathbb{L}_n(m+1))^G\rightarrow H^2_{\mathrm{\acute{e}t},\underline{D_i}}(\mathcal{X},\mathbb{L}_n(m+1))^G\rightarrow  H^2_{\mathrm{\acute{e}t}}(\mathcal{X},\mathbb{L}_n(m+1))^G\cong \bigoplus_j \mathbb{L}_n(m)_{z_j}^{\Gamma_{z_j}}
    \end{equation}
    where the rightmost map sends 
    \begin{equation}
        \mathcal{Q}_i\mapsto \left(\sum_{\overline{x}\in C_j}\underline{Q_i}_{x}/\#\Gamma_{z_j}\right)_j.
    \end{equation}
    From this we deduce that the cohomology class is mapped to zero exactly when the weighted sum of the stalks is 0.
\end{proof}
\subsubsection{Intersection of Heegner cycles} Recall the Heegner hypothesis described in Section \ref{Sec_Heegner_cycles}.
The imaginary quadratic field $K$ of discriminant $D_K$ satisfies the following properties:
    \begin{itemize}
        \item $(D_K,N)=1$,
        \item all prime divisors of $N^-p$ are \emph{inert} in $K$,
        \item all prime divisors of $N+$ are \emph{split} in $K$.
    \end{itemize}
This in particular implies that the fake elliptic curve $A$ associated with a Heegner point is given by the product of two copies of an elliptic curve $E$ with complex multiplication by $\mathcal{O}_K$. The fake elliptic curve $A$ has then ordinary reduction for every $l\mid N^+$ and supersingular reduction for every $l|N^-p$. Recall that two CM elliptic curves associated with two different imaginary quadratic fields can reduce modulo $v$ to the same elliptic curve only if their reduction is supersingular. This implies that if we want to compute the intersection of two Heegner cycles $\mathrm{cl}_{\psi_1},\mathrm{cl}_{\psi_2}$, we only need to consider the cases $l\nmid pN^-N^+$ and $l\mid N^-$. 
\begin{enumerate}
    \item[-] In the first case, for a suitable choice of $M$, $\mathcal{X}$ is smooth and, by Remark \ref{rem: smoothnes vanishing H2}, the cycles $\mathcal{Q}_i$ described in Theorem \ref{Theo: intersection theory away from p} satisfy the hypothesis of Lemma \ref{lemm: local height pairing cup product} giving us the explicit formula of Theorem \ref{Theo: intersection theory away from p}.
    \item[-] 
In the case $l\mid N^-$ we can use once again the $l$-adic uniformization described by Boutot--Carayol \cite{Boutot1991UniformisationPD} and the description of Section \ref{subsubsec: Local intersection on $v$-adic uniformized curve}.
\end{enumerate}
Consider the latter case. Let $\mathrm{cl}_{\psi_1},\mathrm{cl}_{\psi_2}$ be the Heegner cycle class maps defined by the cycle class map $\eqref{eq: cycle class heegner divisors}$ and supported on the divisors $D_1,D_2$
\begin{equation}
    D_i=(P_{\psi_i})+(P_{\overline{\psi}_i}).
\end{equation} Let $\underline{D}_1,\underline{D}_2$ be the Zariski closures of the divisors on the model $\mathcal{X}$. These divisors are supported on the regular locus $\mathcal{X}^\mathrm{reg}$ since $l$ is inert in $K_i$, so that their points are $\mathbb{Q}_{l^2}$-points. Proposition \ref{prop: vanishing of H2 on v-adic uniformization} tells us that the classes $\mathcal{Q}_i\in H^2_{\mathrm{\acute{e}t},\underline{D_i}}(\mathcal{X},\mathbb{L}_n(m+1))^G$ defined in Theorem \ref{Theo: intersection theory away from p} reduce to
\begin{equation}
    \left(\delta_j\cdot\underline{Q_i}_{z_j}\right)_j\in H^2_{\mathrm{\acute{e}}t}(\overline{C},\mathbb{L}_n(m+1))\cong \bigoplus_j \mathbb{L}_n(m)_{z_j}
\end{equation}
where $\delta_j$ is equal to 0  if $\underline{D_i} $ reduces to a single component $C_j$ or it does not intersect it at all and it is equal to 1 otherwise.
The classes $\mathcal{Q}_1$, $\mathcal{Q}_2$ can be constructed by modifying the divisors $\underline{D}_1,\underline{D}_2$ by vertical divisors supported on the irreducible components containing the reduction modulo $v$ of $D_1,D_2$ such that $\mathcal{Q}_i$ have trivial image in $H^2_{\mathrm{\acute{e}t}}(\mathcal{X},\mathbb{L}_n(m+1))^G$
\begin{equation}
    \mathcal{Q}_i=\underline{Q_i}\cup \mathrm{cl}(\underline{D_i})+\mathcal{V}_i,\quad \mathcal{V}_i\in H^2_{\mathrm{\acute{e}}t,\overline{C}}(\mathcal{X},\mathbb{L}_n(m+1))\cong \bigoplus_j \mathbb{L}_n(m)_{z_j}
\end{equation}
From this description we then have the explicit computation for the Heegner cycles summarized by the following theorem.

\begin{theo}\label{Theo: intersection theory away from p 2}
     Let $K_1,K_2$ be two imaginary quadratic fields which satisfy the Heegner hypothesis (Hypothesis \ref{hypo: heegner}) and let $\mathcal{Q}_i$ be the cycles on the model attached to $\mathrm{cl}_{\psi_i}$ defined above. The local height pairing is given by
    \begin{enumerate}[(i)]
        \item if $l\mid N^{+}$ then $h(e_1,e_2)_{E,v}=0$
        \item if $l\nmid pN^{-}N^+M$ then 
        \begin{equation}
            h(e_1,e_2)_{E,v}=-l_v(\pi_v)\frac{4^m(D_{K_1}D_{K_2})^{m/2}}{{{2m}\choose{m}}}\sum_{x\in \underline{D_1}\cap \underline{D_2}}(-1)^{m}P_{m}\left(\frac{n_x}{\sqrt{D_{K_1}D_{K_2}}}\right)(\underline{D_1},\underline{D_2})_x
        \end{equation}
        with $n_x=-\frac{1}{2}\mathrm{tr}(\psi_{1,x}(\sqrt{D_{K_1}})\psi_{2,x}(\sqrt{D_{K_2}}))$.
        \item if $l\mid N^-$ the same formula holds, plus a vertical term given by $l_v(\pi_v)\cdot \alpha_v$ with $\alpha_v\in\mathbb{Q}$.
    \end{enumerate}
\end{theo}
\begin{proof}
    The case $l|N^+$ follows trivially since the supports of the Heegner cycles do not intersect. In the case $(ii)$, the pairing formula follows from \cite[II.3.4]{Nekovar1995} and \cite[Proposition 3.3.1]{ZhangHeight97}. In the case $(iii)$, we need to correct the cycle classes by a vertical divisor. Recall that the Heegner cycles over the model $\mathcal{X}$ come from elements $\mathcal{Z}_i\in \epsilon \mathrm{CH}^{m+1}(\mathcal{A}^m)$ where $\mathcal{A}\rightarrow \mathcal{X}$ is the universal abelian scheme, which is regular of dimension $2m+2$. The vertical corrections $V_i$ come from $\mathrm{CH}^{m}(Y)$ with $Y=\mathcal{A}^m_v$ the special fiber. In particular we have
    \begin{align}
        \mathrm{cl}(\mathcal{Z}_i)\in \varepsilon H_{\mathrm{\acute{e}t}}^{2m+2}(\mathcal{A}^m,\mathbb{Q}_p(m+1))&\cong H^2_{\mathrm{\acute{e}}t}(\mathcal{X},\mathbb{L}_n(m+1)),\\ \mathrm{cl}(\mathcal{V}_i)\in \varepsilon H_{\mathrm{\acute{e}t},Y}^{2m+2}(\mathcal{A}^m,\mathbb{Q}_p(m+1))&\cong H^2_{\mathrm{\acute{e}}t,\overline{C}}(\mathcal{X},\mathbb{L}_n(m+1))\cong \bigoplus_j \mathbb{L}_n(m)_{z_j}. 
    \end{align}
    The height formula of Lemma \ref{lemm: local height pairing cup product} can then be rewritten as
    \begin{equation}
        h(e_1,e_2)_{E,v}=-l_v(\pi_v)(\mathcal{Z}_1+\mathcal{V}_1)\cdot(\mathcal{Z}_2+\mathcal{V}_2)=-l_v(\pi_v)\left((\mathcal{Z}_1\cdot \mathcal{Z}_2)+(\mathcal{V}_1\cdot \mathcal{Z}_2)\right).
    \end{equation}
    The first term is the one computed in $(ii)$. The rationality of the second product comes from the fact that the correction $\mathcal{V}_1$ can be picked with rational coefficients since $H^2_{\mathrm{\acute{e}}t,\overline{C}}(\mathcal{X},\mathbb{L}_n(m+1))$ is spanned by rational classes in $\mathrm{CH}^{m}(Y)_{\mathbb{Q}}$ and $\mathcal{V}_1$ is computed from the intersection matrix.
\end{proof}

\subsection{Hecke action on extensions}\label{Subsec: Hecke action on extensions}
Let us briefly recall the Hecke action on the motive $h(\mathcal{A}^m)$.  For an integer $l$ prime to $M$ and $N$, let $X_M(l)$ be the moduli space over $\QQ$ parametrizing tuples $(A,i,C,v,\lambda)$ where the underlying moduli data are parametrized by $X_M$ as in Definition \ref{definitionQM2} and $\lambda:A\rightarrow A'$ is an isogeny of false degree $l$. There are two finite maps
\begin{equation}
\begin{tikzcd}
        & X_M(l)\arrow[dl,"\pi_1"{xshift = -0.5cm,yshift = 0.35cm}] \arrow[dr,"\pi_2"]& \\
        X_M & & X_M
\end{tikzcd}
\end{equation}
given by the moduli interpretation
\begin{equation}
    \pi_1(A,i,C,v,\lambda)=(A,i,C,v),\quad \pi_2(A,i,C,v,\lambda)=(A',\lambda_*(i),\lambda_*(C),\lambda_*(v)).
\end{equation}
At the level of the universal abelian surface we have a commutative diagram of the form

\begin{equation}
    \begin{tikzcd}
        \mathcal{A}^m \arrow[d]& \mathcal{A}^m\times_{X_{M},\pi_1}X_{M}(l)\arrow[l,"\phi_1"{yshift=0.45cm}] \arrow[r,"\psi"]\arrow[d]&\mathcal{A}^m\times_{X_{M},\pi_2}X_{M}(l)\arrow[r,"\phi_2"] \arrow[d]&\mathcal{A}^m \arrow[d]\\
        X_{M} & X_{M}(l)\arrow[l,"\pi_1"{yshift=0.45cm}] \arrow[r,equal]&X_{M}(l)\arrow[r,"\pi_2"] &X_{M}
    \end{tikzcd}
\end{equation}
where the map $\psi$ is induced by the universal isogeny and the left and right squares are Cartesian.
We can then define the \emph{$m$-th Hecke correspondence} to be the graph $\Gamma_{\phi_1,\phi_2\psi}$ of 
\begin{equation}
    (\phi_1,\phi_2\circ\psi):\mathcal{A}^m\times_{X_{M},\pi_1}X_{M}(l)\rightarrow \mathcal{A}^m\times \mathcal{A}^m.
\end{equation}

Fix a reduced divisor $D$ on $X_M$ defined over a number field $K$ and a map $\mathrm{cl}:\Qp\rightarrow \left(\oplus_{x\in D}(\mathbb{L}_n)_x(m)\right)^G$. Consider now an extension of the $p$-adic Galois representation $V=\Het(X_M\otimes\overline{\QQ},\mathbb{L}_n(m+1))^G$ of $G_K=\operatorname{Gal}(\overline{K}/K)$
\begin{equation}
    0\rightarrow V\rightarrow\Het((X_M-|D|)\otimes\overline{\QQ},\mathbb{L}_n(m+1))^G\rightarrow\left(\bigoplus_{x\in D}(\mathbb{L}_n)_x(m)\right)^G\rightarrow 0
\end{equation}
A Hecke operator $T_l$ then sends this sequence to the exact sequence
\begin{equation}
    0\rightarrow V\rightarrow\Het((X_M-|D'|)\otimes\overline{\QQ},\mathbb{L}_n(m+1))^G\rightarrow\left(\bigoplus_{x\in D}(\mathbb{L}_n)_x(m)\right)^G\rightarrow 0
\end{equation}
with $D'=\pi_1\circ\pi_2^{-1}(D)$.
\begin{lemm}\label{lemm: action hecke on residues}
    Let $x$ be a closed point of $X_M$ and let $Q\in (\mathbb{L}_n)_x(m)$. Let $(A,i,C,v)$ be the data associated to $x$. Then the right action of the Hecke operator $T_l$ on $Q$ is given by
    \begin{equation}
        Q^{T_l}=\sum_{\substack{\mu:A'\rightarrow A\\ \mathrm{false}\deg(\mu)=l}}\mu^*(Q)\in \bigoplus_{y\in \pi_1\pi_2^{-1}\{x\}}(\mathbb{L}_n)_y(m).
    \end{equation}
\end{lemm}
\begin{proof}
    This follows verbatim from the modular curve computation treated by Nekov\'a\v{r} \cite[II.2.10]{Nekovar1995}.
\end{proof}
The previous lemma extends by linearity to a divisor $D$ and a class map $\mathrm{cl}:\Qp\rightarrow \left(\bigoplus_{x\in D}(\mathbb{L}_n)_x(m)\right)^G$. Fixing these data, let $T$ be a linear combination of Hecke operators acting as $0$ on the $p$-adic Galois representation $V$ of $G_K$. This gives a diagram
\begin{equation}\label{eq: diagram extension and T=0}
    \begin{tikzcd}
         0\arrow[r] & V\arrow[r]\arrow[d,"T=0"] &\Het((X_M-|D|)\otimes\overline{\QQ},\mathbb{L}_n(m+1))^G\arrow[r]\arrow[d]&\left(\bigoplus_{x\in D}(\mathbb{L}_n)_x(m)\right)^G\arrow[r]\arrow[ld,bend right = 5,dotted]\arrow[d] &0\arrow[d]\\
         0\arrow[r] & V\arrow[r] &\Het((X_M-|D'|)\otimes\overline{\QQ},\mathbb{L}_n(m+1))^G\arrow[r]&\left(\bigoplus_{x\in D'}(\mathbb{L}_n)_x(m)\right)^G\arrow[r] &0
    \end{tikzcd}
\end{equation}
and since the action of $T$ on $V$ is 0, this means that the central vertical map factors through
\begin{equation}\label{eq: factorization vertical map T=0}
    T:\bigoplus_{x\in D}(\mathbb{L}_n)_x^{G_x}(m)\rightarrow \Het((X_M-|D'|)\otimes\overline{\QQ},\mathbb{L}_n(m+1))^G.
\end{equation}
Let $e$ be the extension given by pulling back the top exact row of the previous diagram along the class map $\mathrm{cl}$
\begin{equation}
    \begin{tikzcd}
        e:& 0\arrow[r] & V\arrow[r]&E_1\arrow[r] &\Qp \arrow[r]&0
    \end{tikzcd}
\end{equation}
Applying $T$, we obtain a split extension $e^T$ given by the pullback of the bottom row of the diagram \eqref{eq: diagram extension and T=0} by the composition of the class map $\mathrm{cl}$ with the map T given by \eqref{eq: factorization vertical map T=0}
\begin{equation}\label{eq: extension from pullback along T=0}
\begin{tikzcd}[scale cd = 0.8]
0 \arrow[r] & V \arrow[r] \arrow[d,"T=0"{xshift =-1cm, yshift=5pt}] \arrow[dd,equal] & E_1 \arrow[r] \arrow[d] \arrow[dd]                                             & \Qp \arrow[r] \arrow[d,equal] \arrow[dd] \arrow[ld,dotted]                             & 0 \\
|[xshift = -1cm]|0 \arrow[r] & |[xshift = -1cm]|V \arrow[r] \arrow[dd,equal]           & |[xshift = -1cm]|E_1^T \arrow[r] \arrow[dd]                                                   & |[xshift = -1cm]|\Qp \arrow[r] \arrow[dd]                                        & |[xshift = -1cm]|0 \\
0 \arrow[r] & V \arrow[r] \arrow[d,"T=0"{yshift=4pt}]            & {\Het((X_M-|D|)\otimes\overline{\QQ},\mathbb{L}_n(m+1))^G} \arrow[r] \arrow[d] & \left(\bigoplus_{x\in D}(\mathbb{L}_n)_x(m)\right)^G \arrow[r] \arrow[d] \arrow[ld,dotted]& 0 \\
|[xshift = -1cm]|0 \arrow[r]& |[xshift = -1cm]|V \arrow[r] & |[xshift = -1cm]|{\Het((X_M-|D'|)\otimes\overline{\QQ},\mathbb{L}_n(m+1))^G} \arrow[r]          & |[xshift = -1cm]|\left(\bigoplus_{x\in D'}(\mathbb{L}_n)_x(m)\right)^G \arrow[r]          & |[xshift = -1cm]|0
\end{tikzcd}
\end{equation}
where we have a canonical decomposition of $p$-adic Galois representations $E^T_1=V\oplus \Qp$.
This picture extends to the biextension setting. Fix now two reduced divisors $D_1,D_2$ with two corresponding class maps $\mathrm{cl}_i$. Instead of using the divisor $D_1$, we consider the biextension given by the divisors $D_1'$ and $D_2$
and take the push-out along the dual of $\mathrm{cl_2}$ and the pullback along the composition $T\circ\mathrm{cl}_1$ as described in the previous extension \eqref{eq: extension from pullback along T=0}, obtaining 
\begin{equation}
\begin{tikzcd}
        &                                                        &                                                           0\arrow[d] & 0 \arrow[d]                                                            &   \\
           0 \arrow[r]     &     {\Qp(1)} \arrow[r] \ar[equal]{d}                                                    &    {E_2^\vee(1)} \arrow[r]  \arrow[d]                                                         & {V} \arrow[d] \arrow[r]                          &  0 \\
0 \arrow[r] & {\Qp(1)} \arrow[r] & {E^T} \arrow[r] \arrow [d]& {E^T_1} \arrow[r] \arrow[d] & 0 \\
            &                                                         &                                                          {\Qp} \arrow[d]  \ar[equal]{r} & {\Qp} \arrow[d] \arrow[u,dotted, bend right = 40]               &   \\
            &                                                         &                                                            0  & 0                                                                      &  .
\end{tikzcd}
\end{equation}
Pulling back the central horizontal map under the dotted section gives us a simple extension
\begin{equation}\label{eq: simple Kummer extension}
    u:\quad 0\rightarrow \Qp(1)\rightarrow U\rightarrow \Qp\rightarrow 0.
\end{equation}
We conclude by observing that, under the exact sequence of global Selmer groups,
\begin{equation}
    0\rightarrow H^1_{\mathrm{st}}(K,\Qp(1))\rightarrow H^1_{\mathrm{st}}(K,E_2^{\vee}(1))\rightarrow H^1_{\mathrm{st}}(K,V)\rightarrow 0
\end{equation}
the class $[E^T]\in H_{\mathrm{st}}^1(K,E_2^{\vee}(1))$ is sent to the class $[E^T_1]=[V\oplus\Qp]=0$, which means that the class $[E^T]$ comes from $[U]\in H^1_{\mathrm{st}}(K,\Qp(1))$ as defined in equation \eqref{eq: simple Kummer extension}.
Let $D_1'=\pi_1\pi_2^{-1}D_1$ and let $Q^T_1:=(T\circ \mathrm{cl})(1)\in \bigoplus_{z\in D_1'}(\mathcal{V}_n)_z^{\Gamma_z}$ be the class of Lemma \ref{lemm: action hecke on residues}. We assume furthermore that $|D_1'|\cap |D_2|=\emptyset$; this holds, for example, if $D_1,D_2$ arise from a Heegner biextension with coprime discriminants.

\begin{lemm}\label{lemm: hecke action on Coleman Gross}
    $Q_1^T\in \bigoplus_{z\in D_1'}(\mathrm{Fil}^{m}\mathcal{V}_n)_z^{\Gamma_z}$ and the Coleman--Gross differential satisfies
    \begin{equation}
        \Psi_{Q^T_1}=\Psi_{Q_1}\vert T\quad\text{in }H^1_{\mathrm{dR}}(X_{\Gamma}-D_1',\mathcal{V}_n)
    \end{equation}
\end{lemm}
\begin{proof}
The correspondence $T$ induces a morphism of filtered $(\varphi,N)$-modules $H^1_{\mathrm{dR}}(X_{\Gamma}-D_1,\mathcal{V}_n)\rightarrow H^1_{\mathrm{dR}}(X_{\Gamma}-D_1',\mathcal{V}_n)$. This morphism is compatible with residue maps where it acts by Lemma \ref{lemm: action hecke on residues}. In particular $T$ preserves the filtration, the residues and commutes with $N$, which implies that $\Psi_{Q_1}\vert T$ is the Coleman--Gross differential of $Q_1^T$.
\end{proof}

\begin{prop}\label{proposition: Hecke action on local heights}
    Suppose that $D_2$ reduces to a single vertex and $\sum_{z\in D_2}Q_{2,z}/\#\Gamma_z=0$.
    The local $p$-adic height of the biextension $[E^T]$ can be computed by
    \begin{equation}
        h(e^T_1,e_2)_{E^T,v}=\mathrm{Tr}_{K_v/\Qp}\left(\int_{D_2}(\Psi_{Q_1}\vert T,Q_2)dz\right)=\mathrm{Tr}_{K_v/\Qp}\left(\sum_{z\in D_2}\frac{(F_{\Psi_{Q_1}\vert T}(z),(Q_{2})_z)_{\Gamma}}{\#\Gamma_z}\right).
    \end{equation}
\end{prop}
\begin{proof}
    The result follows from Theorem \ref{Theo: local p-adic height as Coleman integral} and Lemma \ref{lemm: hecke action on Coleman Gross}.
\end{proof}

\section{Higher $p$-adic Green functions}\label{Sec_HigherGreen}

In this section, we explicitly compute the contribution at $v\vert p$ of the $p$-adic height pairing of two Heegner cycles. This is done by introducing certain Poincar\'e series $\Psi_{\Gamma}^{i,j}$ whose periods can be explicitly calculated and can be shown to be equal to this local height contribution. The higher Green functions are defined as the periods of $\Psi_{\Gamma}^{i,j}.$
\subsection{Poincaré series}
In this section, following \cite{brown2025singlevaluedperiodsmeromorphicmodular}, we define Poincar\'e series whose periods compute heights of Heegner cycles.

Fix $w_1,w_2\in \mathcal{H}_p$ with disjoint $\Gamma$-orbits such that $\mathrm{Stab}_{\Gamma}(w_1) = \mathrm{Stab}_{\Gamma}(w_2)$ and $i,j\in \mathbb{N}$ such that $i+j= n,$ and recall that $m = n/2 = (k-2)/2.$  Define the \emph{Poincar\'e series} 
\begin{equation}\label{equation: Poincare infinite sum}\Psi^{i,j}_{\Gamma}(z;w_1,w_2)  \vcentcolon = \sum_{\gamma \in \Gamma} \frac{1}{j(\gamma, z)^{k}}\cdot \frac{(w_1-w_2)^{m+1}}{(\gamma z-w_1)^{i+1}(\gamma z-w_2)^{j+1}}.
\end{equation}
    To prove convergence of this series, we introduce some preliminary definitions. For $z\in \mathcal{H}_p,$ define \begin{equation}
        \mathrm{Im}(z) = \inf \{ |z-t|_p\, \vert\, t\in \mathbb{Q}_p \}.
    \end{equation} Given two points $x,y\in \mathcal{H}_p,$ let $d_{\mathcal{T}_p}(x,y)$ denote the distance on $\mathcal{T}_p$ between the reduction vertices $\mathrm{red}_p(x)$ and $\mathrm{red}_p(y)$.  
    \begin{lemm}
        If $x,y\in \mathcal{H}_p$ reduce to different vertices of $\mathcal{T}_p$, then \begin{equation} \mathrm{d}_{\mathcal{T}_p}(x,y) = v_p\left( \frac{|x-y|_p^2}{\mathrm{Im}(x)\mathrm{Im}(y)} \right)\end{equation}
    \end{lemm}
    \begin{proof}
        This is \cite[Lemma 2.4]{WeiGreens}.
    \end{proof}

    \begin{lemm}
        If $x\in \mathcal{H}_p$, then for every $\gamma \in \mathrm{GL}_2(\mathbb{Q}_p),$ we have \begin{equation}\mathrm{Im}(\gamma \cdot x)= |\mathrm{det}|_p(\gamma) \frac{\mathrm{Im}(x)}{|j(\gamma,x)|_p^2}.\end{equation}
    \end{lemm}
    \begin{proof}
    This is \cite[Lemma (1.1.5)]{Gekeler1996}.
    \end{proof}

\begin{prop}
    For $z\in \mathcal{H}_p\backslash \left(\Gamma w_1 \cup \Gamma w_2 \right)$ the infinite sum $\Psi_{\Gamma}^{i,j}(z;w_1,w_2)$ converges to a rigid meromorphic modular form of weight $k$ for $\Gamma.$
\end{prop}
\begin{proof}
    Fix $z\in \mathcal{H}_p$. The lemmas above imply that  
    \begin{align}v_p(j(\gamma,z)^{k} (\gamma z-w_1)^{i+1}(\gamma z - w_2)^{j+1}) &=\\\frac{-1}{2}(  (i+1)\mathrm{d}_{\mathcal{T}_p}(\gamma z,w_1) &+  (j+1)\mathrm{d}_{\mathcal{T}_p}(\gamma z, w_2) + v_p(\mathrm{Im}(w_1)^{i+1} \cdot \mathrm{Im}(w_2)^{j+1}\cdot \mathrm{Im}(z)^{k}))\end{align}
     for all but finitely many $\gamma \in \Gamma$ (namely those for which $\gamma z$ does not reduce to the same vertex as $w_1$ or $w_2$).  Since $\Gamma$ acts discretely on $\mathcal{H}_p$, it follows that for each $c \in \mathbb{N}$ there exist only finitely many $\gamma \in \Gamma$ such that 
    \begin{equation}
    v_p(j(\gamma,z)^{k} (\gamma z-w_1)^{i+1}(\gamma z - w_2)^{j+1}) \geq - c. 
    \end{equation}
    Hence, the sum converges uniformly on affinoids of $\mathcal{H}_p$. The modularity of the resulting function is automatic by its definition as a Poincar\'e series.
\end{proof}

The calculation of the residues of the differential $\Psi_{\Gamma}^{i,j}(z)(X-zY)^n \; dz $ follows exactly as in \cite[Corollary 3.11]{brown2025singlevaluedperiodsmeromorphicmodular}.
\begin{lemm} \label{lemma: Poincare residue}
    For all $i,j\geq 0 $ with $i+j = n,$ let $\Gamma_{w_1,w_2}$ be the stabilizer in $\Gamma$ of the pair $(w_1,w_2)$ and \begin{equation} \kappa_{\Gamma,w_1,w_2}^{i,j} \vcentcolon = \sum_{\gamma\in \Gamma_{w_1,w_2}} \frac{1}{j(\gamma, w_1)^i j(\gamma, w_2)^j}.\end{equation} Then \begin{equation} \mathrm{Res}_{z=w_1} \left(\Psi_{\Gamma}^{i,j}(z; w_1,w_2)(X-zY)^{n}\;dz \right) = \frac{(-1)^i \kappa_{\Gamma,w_1,w_2}^{i,j}}{(w_1 - w_2)^m} \binom{n}{i} (X-w_2Y)^i(X-w_1Y)^j,\end{equation} and  \begin{equation} \mathrm{Res}_{z=w_2} \left(\Psi_{\Gamma}^{i,j}(z; w_1,w_2)(X-zY)^{n}\;dz \right) = \frac{(-1)^{i+1} \kappa_{\Gamma,w_1,w_2}^{i,j}}{(w_1 - w_2)^m} \binom{n}{i} (X-w_2Y)^i(X-w_1Y)^j. \end{equation}

\end{lemm} 
\begin{rema}
    The value $\kappa_{\Gamma,w_1,w_2}^{i,j}$ is either equal to $0$ or $|\Gamma_{w_1,w_2}|.$ If $i=j=m$, then $\kappa_{\Gamma,w_1,w_2}^{m,m} =  |\Gamma_{w_1,w_2}|. $
\end{rema}

Let $\tilde{w}_1,\tilde{w}_2$ be any two points belonging to $X_{\Gamma}(\mathbb{Q}_{p^2})$ and define the divisor $D_2 = (\tilde{w}_1) + (\tilde{w}_2)$. Let $U_2 = X_{\Gamma} - \{\tilde{w}_1,\tilde{w}_2 \}$. Assume further that both $\tilde{w}_1$ and $\tilde{w}_2$ reduce modulo $p$ to smooth points lying on the same irreducible component of the special fiber of $\mathfrak{X}_{\Gamma}$. It follows that there exist lifts $w_1, w_2\in \mathcal{H}_p \cap \mathbb{Q}_{p^2}$ of $\tilde{w}_1$ and $\tilde{w}_2$, respectively, such that \begin{equation}\mathrm{red}_{p}(w_1) = \mathrm{red}_p(w_2)\end{equation} are both equal to a vertex of $\mathcal{T}_p$. We fix such lifts. 

The differential $\Psi^{i,j}_{\Gamma}(z;w_1,w_2)(X-zY)^{n}\;dz$ descends to a cohomology class in the filtration 
\begin{equation}
    \mathrm{Fil}^{\mathrm{min}(i,j)+1}\Hdr(U_2, \mathcal{V}_n)\subset \Hdr(U_2, \mathcal{V}_n).
\end{equation}

\begin{lemm}\label{lemma: Coleman--Gross Poincare}
    The differential \begin{equation}\Psi_{\Gamma}^{i,j}(z)(X-zY)^{n}\; dz\end{equation} is a Coleman--Gross differential (Definition \ref{def: Coleman-Gross differential}). 
\end{lemm}
\begin{proof}
    It suffices to show that \begin{equation} N\left( (\Psi_{\Gamma}^{i,j}(z)(X-zY)^n\;dz)\right) = 0.\end{equation}
    Let $\Gamma^{\leq d}$ be the set of elements of $\Gamma$ that send the standard vertex $v_0$ to a vertex of distance at most $d$ steps away. Observe that $\Psi_{\Gamma}^{i,j}$ can be written as a limit of truncations \begin{equation} \Psi_{\Gamma}^{i,j}(z;w_1,w_2) = \lim_{d \to \infty} \left(\sum_{\gamma\in \Gamma^{\leq d}}\frac{1}{j(\gamma,z)^k}\frac{(w_1-w_2)^{m+1}}{(\gamma z-w_1)^{i+1}(\gamma z - w_2)^{j+1}}\right).\end{equation} Each of the sums inside the limit is a finite sum. Note that \begin{equation}\begin{split}&\frac{1}{j(\gamma,z)^k}\frac{1}{(\gamma z-w_1)^{i+1}(\gamma z - w_2)^{j+1}}\\ = &\frac{1}{j(\gamma^{-1},w_1)^{i+1}j(\gamma^{-1},w_2)^{j+1}} \frac{1}{(z-\gamma^{-1}w_1)^{i+1}(z-\gamma^{-1}w_2)^{j+1}}. \end{split}\end{equation} Since $\gamma^{-1}w_1$ and $\gamma^{-1}w_2$ both reduce to the same vertex of $\mathcal{T}_p$ and the differential has opposite residues at these points by Lemma \ref{lemma: Poincare residue}, it follows that for every edge $e\in \mathcal{T}_p^1, $ \begin{equation}\mathrm{res}_e\left( \frac{1}{(z-\gamma^{-1}w_1)^{i+1}(z-\gamma^{-1}w_2)^{j+1}}(X-zY)^n\; dz \right) = 0.\end{equation} 
    Therefore, \begin{equation} \mathrm{res}_e(\Psi_{\Gamma}^{i,j}(z)(X-zY)^n\;dz) = 0,\end{equation} and so the result follows.
\end{proof}

\begin{rema}\label{remark: theta is colemangross}
    For $k=2$ we get \begin{equation}\Psi_{\Gamma}^{0,0}(z;w_1,w_2) = \sum_{\gamma\in \Gamma}\frac{1}{j(\gamma,z)^2} \frac{(w_1-w_2)}{(\gamma z -w_1)(\gamma z-w_2)}  = \mathrm{dlog}\left( \prod_{\gamma \in \Gamma}\frac{z-\gamma w_1}{z-\gamma w_2}\right) = \mathrm{dlog}(\Theta(w_1,w_2;z)).\end{equation} Therefore $\mathrm{dlog}(\Theta(w_1,w_2;z))$ is the Coleman--Gross differential for the divisor $(w_1)-(w_2).$
\end{rema}
It follows from Lemmas \ref{lemma: Poincare residue} and \ref{lemma: Coleman--Gross Poincare} that \begin{equation}\Psi_{\Gamma}^{i,j}(z;w_1,w_2)(X-zY)^ndz  = \Psi_{Q_1^{i,j}},\end{equation} where $Q^{i,j}_1 \in (\mathcal{V}_n)_{w_1}^{\Gamma_{w_1}} \oplus (\mathcal{V}_n)_{w_2}^{\Gamma_{w_2}}$ is the divisor class given by \begin{equation} \frac{(-1)^{i}\kappa_{\Gamma,w_1,w_2}^{i,j}}{(w_1-w_2)^m}\binom{n}{i}\left((X-w_2Y)^i(X-w_1Y)^j, -(X-w_2Y)^i(X-w_1Y)^j \right) .\end{equation}
\subsection{Periods of Poincar\'e series}
To obtain an explicit description of a primitive of \begin{equation}\Psi_{\Gamma}^{i,j}(z;w_1,w_2) (X - zY)^n\;dz,\end{equation} we describe here how to relate such a primitive to a primitive of the weight $k$ meromorphic modular form $\Psi_{\Gamma}^{i,j}(z).$

Recall that $\mathcal{P}_n$ has a non-degenerate pairing defined in Section \ref{Subsec: F-isocrystals}. This induces a non-degenerate pairing on $V_n$, which we denote by $\langle - ,- \rangle$. For each $a\in \mathbb{C}_p$, it satisfies \begin{equation}\langle P(X,Y), (X-aY)^n \rangle = P(a,1).\end{equation}
\begin{lemm}
    Let $F$ be a locally meromorphic function on $\mathcal{H}_p$, and let $F^{(l)}(z)$ denote the $l$-th derivative of $F$, and let \begin{equation}\beta(F)(z)\vcentcolon = n!\sum_{l=0}^n\frac{F^{(l)}(z)}{l!}(X-zY)^lY^{n-l}.\end{equation} It holds that \begin{equation}\frac{d}{dz}\beta(F)(z)  = F^{(n+1)}(z) (X-zY)^{n}.\end{equation} 
\end{lemm}
\begin{proof}
    The left-hand side is a telescoping sum that reduces to the right-hand side.
\end{proof}

\begin{rema}\label{remark: recovering the function}
    Note that one can recover $F$ from $\beta(F)$ by ``plugging in $X=z, Y =1,$'' or equivalently through the pairing \begin{equation} F(z) =  \frac{1}{n!}\left\langle \beta(F)(z), (X-zY)^n \right\rangle.\end{equation} 
\end{rema}

Let \begin{equation}\log_p:\mathbb{C}_p^\times \longrightarrow \mathbb{C}_p\end{equation} denote the Iwasawa branch of the $p$-adic logarithm satisfying $\log_p(p) = 0.$
\begin{lemm}
    For $i,j \geq 0 $ and $n = i+j$, let \begin{equation}F_{i,j}(z; w_1,w_2) = \frac{(-1)^{j}}{i!j!}\frac{(z-w_1)^j(z-w_2)^i}{(w_1 - w_2)^m}\log_{p}\left(\frac{z-w_1}{z-w_2}\right),\end{equation}

    then \begin{equation}\frac{d^{n+1}}{dz^{n+1}}F_{i,j}(z;w_1,w_2) =\frac{(w_1- w_2)^{m+1} }{(z-w_1)^{i+1}(z-w_2)^{j+1}}. \end{equation}
\end{lemm}
\begin{proof}
    This statement holds by induction on $i+j = n.$
\end{proof}

\begin{rema}\label{remark: expl Coleman primitive}It follows that a Coleman primitive of \begin{equation}\frac{(w_1 - w_2)^{m+1}}{(z-w_1)^{i+1}(z-w_2)^{j+1}}(X-zY)^n\; dz\end{equation} is given by $\beta(F_{i,j}(z;w_1,w_2)).$
\end{rema}

Following this remark, a primitive of the infinite sum $\Psi_{\Gamma}^{i,j}(z;w_1,w_2)$ can be obtained by integrating term by term; one has to adjust each term by a polynomial to ensure that the resulting infinite sum converges.
\begin{prop}
    Let $\xi\in\mathcal{H}_p\backslash\left(\Gamma\cdot\{w_1,w_2\}\right)$ be arbitrary. Then the infinite sum \begin{equation} F^{\Gamma}_{i,j}(z; w_1,w_2)=\sum_{\gamma \in \Gamma}\left(j(\gamma ,z)^{n}F_{i,j}(\gamma z; w_1,w_2) - \sum_{l=0}^n \frac{d^l}{dx^l}\left[ j(\gamma, x )^nF_{i,j}(\gamma x;w_1,w_2)\right]_{x = \xi} \frac{(z-\xi)^l}{l!}\right)\end{equation} converges and satisfies \begin{equation} \frac{d^{n+1}}{dz^{n+1}}F_{i,j}^{\Gamma}(z;w_1,w_2) = \Psi_{\Gamma}^{i,j}(z;w_1,w_2) .\end{equation} 
    Hence $\beta(F^{\Gamma}_{i,j})$ is a Coleman primitive of $\Psi_{\Gamma}^{i,j}(z)(X-zY)^n\; dz,$ i.e. \begin{equation}\beta(F_{i,j}^{\Gamma})(z)  =\int_{\xi}^z \Psi_{\Gamma}^{i,j}(x;w_1,w_2)(X-xY)^n\;dx.\end{equation} 
\end{prop}
\begin{proof}
    By Remark \ref{remark: recovering the function}, an $(n+1)$-fold iterated primitive of $\Psi_{\Gamma}^{i,j}(z;w_1,w_2)$ is given by \begin{equation} \label{equation: P611.1}\frac{1}{n!}\left\langle \int_{\xi}^{z}\Psi_{\Gamma}^{i,j}(x;w_1,w_2)(X-xY)^n\; dx, (X-zY)^n   \right\rangle .\end{equation}
    Since Coleman integration commutes with uniformly convergent infinite sums, the expression in \eqref{equation: P611.1} equals 
    \begin{align}
        \frac{1}{n!}\sum_{\gamma \in \Gamma}\left\langle \int_\xi^{z}\frac{1}{j(\gamma,x)^k} \cdot \frac{(w_1-w_2)^{m+1}}{(\gamma x-w_1)^{i+1}(\gamma x - w_2)^{j+1}} (X-xY)^n\;  dx,\; (X-zY)^n\right\rangle \\ 
        =\frac{1}{n!}\sum_{\gamma \in \Gamma}\Bigl\langle \beta\left(j(\gamma,x)^nF_{i,j}(\gamma x;w_1,w_2)\right)\vert_{x=z} - \beta\left(j(\gamma,x)^nF_{i,j}(\gamma x;w_1,w_2)\right)\vert_{x=\xi} ,(X-zY)^n \Bigr\rangle
    \end{align}
\end{proof}

\begin{prop}\label{prop: local height is sum}
    Given any two points $z_1,z_2\in \mathcal{H}_p\backslash (\Gamma\cdot\{w_1,w_2\}),$ and some $Q(X,Y)\in \mathcal{V}_n$, the pairing \begin{equation}\langle\beta(F^{\Gamma}_{i,j}(z;w_1,w_2))\vert_{z=z_1} - (\beta(F_{i,j}^{\Gamma}(z;w_1,w_2))\vert_{z=z_2},Q(X,Y)\rangle\end{equation} is equal to \begin{equation} \sum_{\gamma\in \Gamma}\left\langle \beta(j(\gamma,z)^nF_{i,j}(\gamma z;w_1,w_2))\vert_{z = z_1} - \beta(j(\gamma,z)^nF_{i,j}(\gamma z;w_1,w_2))\vert_{z =  z_2}, Q (X,Y) \right\rangle.\end{equation}
\end{prop}
\begin{proof}
    Exactly as before, note that both sides are computing \begin{equation}\left\langle \int_{z_2}^{z_1}\Psi_{\Gamma}^{i,j}(x;w_1,w_2)(X-xY)^n\;dx, Q(X,Y)\right\rangle,\end{equation} since integration commutes with uniformly convergent infinite sums. 
\end{proof}
\begin{defi}
Given any points $w_1,w_2, z_1,z_2\in \mathcal{H}_p$ with distinct $\Gamma$-orbits and $i,j,r,s\in \mathbb{N}$ such that $i+ j = r+s = n$, define \begin{equation}g_{r,s}^{i,j}(z_1,z_2;w_1,w_2) = \left\langle \beta(F_{i,j}(z;w_1,w_2))\vert_{z=z_1} -  \beta(F_{i,j}(z;w_1,w_2))\vert_{z=z_2},  \frac{(X-z_1Y)^r(X-z_2Y)^s}{(z_1-z_2)^{m}}\right\rangle.\end{equation}
\end{defi}

\begin{coro}\label{coro: Green sum as period}
    The sum \begin{equation} \mathcal{G}_{r,s}^{i,j}(z_1,z_2; w_1,w_2) \vcentcolon= \sum_{\gamma\in \Gamma}j(\gamma,w_1)^{j-m}j(\gamma,w_2)^{i-m}g_{r,s}^{i,j}(z_1, z_2; \gamma w_1,\gamma w_2)\end{equation} converges for any $z_1,z_2,w_1,w_2\in \mathcal{H}_p$ with distinct $\Gamma$ orbits ,and  \begin{equation}\mathcal{G}_{r,s}^{i,j}(z_1,z_2;w_1,w_2) = \left\langle \int_{z_2}^{z_1}\Psi_{\Gamma}^{i,j}(x;w_1,w_2)(X-xY)^n\;dx, \frac{(X-z_1Y)^r(X-z_2Y)^s}{(z_1-z_2)^{m}}\right\rangle. \end{equation}
\end{coro}
\begin{proof}
This follows from Proposition \ref{prop: local height is sum} and the definition of $g_{r,s}^{i,j}.$
\end{proof}
\begin{defi}\label{def: p-adic Legendre function}
For $x\in \mathbb{C}_p$, define \begin{equation} F_x(z) = \frac{(-1)^{m}}{(m!)^2}(z - x)^{m}\log_{p}(z-x).\end{equation}
    Define the $p$-adic Legendre function of the second kind by \begin{equation}Q_{m}^{(p)}(x) =\frac{1}{2}  \left\langle \beta(F_x)\vert_{z =- 1} - \beta(F_x)\vert_{z=1}\; , \frac{(X^2-Y^2)^{m}}{2^{m}}\right\rangle. \end{equation}
\end{defi}
\begin{rema}
    In the appendix we show that \begin{equation} Q_{m}^{(p)}(x) = \frac{1}{2}\mathcal{P}_{m}(x)\log_{p}\left(\frac{x+1}{x-1} \right) + W_{m-1}(x),\end{equation} where $\mathcal{P}_{m}$ and $W_{m-1}$ are the polynomials appearing in the complex Legendre functions of the second kind.
\end{rema}
\begin{exam}
    The first few Legendre functions of the second kind are
    \begin{align*}Q^{(p)}_0(x) = &\frac{1}{2}\log_p\left(\frac{x+1}{x-1} \right)\\
    Q^{(p)}_1(x) =& \frac{x}{2}\log_p\left( \frac{x+1}{x-1}\right) - 1\\
    Q^{(p)}_2(x) =& \frac{3x^2-1}{4}\log_p\left( \frac{x+1}{x-1}\right) - \frac{3x}{2}.
    \end{align*}
\end{exam}
\begin{lemm}
    Given $z_1, z_2, w_1,w_2$ distinct in a finite extension $L/\mathbb{Q}_p$, there exists a unique element $\gamma \in\mathrm{GL}_2(L)$ (up to scalars) that satisfies \begin{equation}\gamma(z_1) = 1,\; \gamma(z_2) = -1, \text { and }\gamma(w_1) = \infty.\end{equation} The transformation by $\gamma$ also satisfies \begin{equation}\gamma w_2 = 2 \frac{(z_1 - w_1)(z_2 - w_2)}{(z_1 - z_2)(w_1-w_2)} -1 .\end{equation}
\end{lemm}
\begin{proof}
    The action of $\mathrm{GL}_2$ on any four points preserves their cross-ratio. Therefore any such $\gamma$ must satisfy that \begin{equation}\frac{(z_2-w_1)(z_1-x)}{(z_2-x)(z_1-w_1)} = \frac{\gamma x - 1}{\gamma x +1}.\end{equation} By re-arranging, one obtains an explicit expression for $\gamma $ and the result follows by plugging in $x = w_2$.
\end{proof}
\begin{prop}\label{prop: g as Legendre} 
Let $z_1,z_2,w_1,w_2\in \mathcal{H}_p$ be distinct. Then \begin{equation}g_{m,m}^{m,m}(z_1,z_2;w_1,w_2) = -2Q_{m}^{(p)}\left( 1 -2\frac{(z_1-w_1)(z_2-w_2)}{(z_1-z_2)(w_1-w_2)}\right).\end{equation}
\end{prop}
\begin{proof}
Let $\gamma\in \mathrm{GL}_2(\mathbb{C}_p)$ be such that $\gamma \cdot(z_1,z_2,w_1) = (1,-1,\infty),$ and let $x = \gamma w_2$ as above. Then \begin{equation}\frac{(X^2-Y^2)^{m}}{2^{m}} = \frac{(X-Y)^{m}(X+Y)^{m}}{(1- (-1))^{m}}\end{equation} satisfies 
\begin{equation} \frac{(X^2-Y^2)^{m}}{2^{m}} \vert_{\gamma} = \frac{(X-z_1Y)^{m}(X-z_2Y)^{m}}{(z_1 - z_2)^{m}}.\end{equation} Similarly \begin{equation}\left(\beta(F_x)\vert_{z=-1} - \beta(F_x)\vert_{z =1} \right)\vert_{\gamma} = \beta(F_{m,m}(z; w_2,w_1)) \vert_{z=z_2} - \beta(F_{m,m})(z; w_2,w_1))\vert_{z = z_1}.\end{equation} Since the pairing on polynomials is $\mathrm{GL}_2$-equivariant, it follows that \begin{align} \left\langle \beta(F_{m,m}(z; w_2,w_1)) \vert_{z=z_1} - \beta(F_{m,m})(z; w_2,w_1))\vert_{z = z_2},\frac{(X-z_1Y)^{m}(X-z_2Y)^{m}}{(z_1 - z_2)^{m}} \right\rangle \\ = -2Q_{m}^{(p)}\left( 2 \frac{(z_1 - w_2)(z_2 - w_1)}{(z_1 - z_2)(w_2-w_1)} -1 \right)= -2Q_{m}^{(p)}\left(1 -2\frac{(z_1-w_1)(z_2-w_2)}{(z_1-z_2)(w_1-w_2)} \right).\end{align}
\end{proof}
It follows that \begin{equation}\mathcal{G}_{m,m}^{m,m}(z_1,z_2;w_1,w_2) = -2\sum_{\gamma\in\Gamma} Q_{m}^{(p)}\left(1 -2\frac{(z_1-w_1)(z_2-w_2)}{(z_1-z_2)(w_1-w_2)}\right).\end{equation}
\begin{defi}\label{def: p-adic Green functions}
    For $z,w\in \mathbb{Q}_{p^2}\backslash \mathbb{Q}_p$, we define the higher $p$-adic Green function by \begin{equation}\mathcal{G}_{k/2}(z,w) = \mathcal{G}_{m,m}^{m,m}(z,\overline{z}; w, \overline{w}),\end{equation} where the overline denotes the action of Frobenius. 
\end{defi}
\begin{rema} \label{remark: wt2 greens}    For $m=0,$ we have \begin{equation}Q_0^{(p)}\left(  1-2\frac{(z_1 - w_1)(z_2 - w_2)}{(z_1 - z_2)(w_1-w_2)}  \right) = \frac{1}{2}\log_p\left(\frac{( z_1 - w_1)( z_2 - w_2)}{(z_1 - w_2)( z_2-w_1)} \right),\end{equation}
    \begin{equation}\mathcal{G}_1(z,w) = \log_p\left(\prod_{\gamma \in \Gamma}\frac{(\gamma z - w)(\gamma \overline{z} - \overline{w})}{(\gamma z - \overline{w})(\gamma \overline{z}-w)} \right) = \log_p \left( \frac{\Theta(z,\overline{z}; w)}{\Theta(z,\overline{z}; \overline{w})}\right),\end{equation} where $\Theta$ is the $p$-adic theta function of Manin and Drinfeld \cite{ManinDrinfeld}. 
\end{rema}

\subsection{Explicit local height pairing at $p$}
We will now specialize the results above to compute the local height pairing between the differences of two Heegner cycles. Let $K_1, K_2$ be imaginary quadratic fields of discriminants $D_{K_1}, D_{K_2},$ and Hilbert class fields $H_1,H_2$ respectively and set $D = D_{K_1}D_{K_2}$ and $H = H_1H_2$. For $i\in \{1,2\},$ let \begin{equation}
    \psi_i:K_i\longrightarrow B
\end{equation} 
be an optimal embedding. Let $w,\overline{w}$ be the two points on $\mathcal{H}_p$ fixed by the embedding $\psi_1$, and $z,\overline{z}$ be the two points fixed by $\psi_2$. We assume that $z,\overline{z},w,\overline{w}$ are all distinct. Fix an embedding of $H$ into $\mathbb{Q}_{p^2}$. This identifies $w$ with a Heegner point $P_{\psi_1}\in X_{\Gamma}(H)$; similarly $\overline{w},z $ and $\overline{z}$ are associated to $P_{\overline{\psi}_1}$, $P_{\psi_2}$ and $P_{\overline{\psi}_2}$, respectively. Let $\mathrm{cl}_{\psi_i}$ be the cycle class map associated with the Heegner cycles \eqref{eq: cycle class heegner divisors} and let $E=E_{\psi_1,\psi_2}$ be the biextension associated to these cycle class maps of Section \ref{sec: Heegner biextension}. The fixed embedding of $H$ into $\mathbb{Q}_{p^2}$ determines a place $v \vert p$ of $H$. 

\begin{theo}\label{theo: height pairings and green functions} The local height at the fixed place $v\vert p$ is given by 
    \begin{equation}
        h(e_1,e_2)_{E,v} = \frac{(-1)^m2^{n+1}D^{m/2}}{\binom{n}{m}|\Gamma_z| \cdot |\Gamma_w|}\mathcal{G}_{k/2}(z,w) = \frac{(-1)^{m+1}2^{n+2}D^{m/2}}{\binom{n}{m}|\Gamma_z| \cdot |\Gamma_w|}  \sum_{\gamma\in \Gamma} Q_{m}^{(p)}\left(1-2 \frac{(\gamma z - w)(\gamma \overline{z} - \overline{w})}{(\gamma z - \gamma \overline{z})(w - \overline{w})} \right).
        \end{equation}
\end{theo}
\begin{proof}
This theorem follows from the computations above and the explicit description of the height pairing. For $k = 2$, this is a consequence of Besser's result (Theorem \ref{theorem: Besser result}) and Remarks \ref{remark: theta is colemangross} and \ref{remark: wt2 greens}. Now for $k>2$, the class $Q_1 = \mathrm{cl}_{\psi_1}(1)$ is equal to \begin{equation} (P_{\psi_1}^m(X,Y) , - P_{\psi_1}^m(X,Y)) \in (V_n)_w \oplus (V_n)_{\overline{w}},\end{equation}
where \begin{equation} P_{\psi_1}(X,Y) = -\frac{2D_{K_1}^{1/2}}{w - \overline{w}}(X-wY)(X-\overline{w}Y).\end{equation} It follows that \begin{equation}\Psi_{Q_1} = \frac{2^m(D_{K_1})^{m/2}}{|\Gamma_w| \binom{n}{m}}\Psi_{\Gamma}^{m,m}(z;w,\overline{w})(X-zY)^{n}\;dz.\end{equation} Therefore a choice of primitive is given by \begin{equation} F_{\Psi_{Q_1}} =\frac{2^m(D_{K_1})^{m/2}}{|\Gamma_w| \binom{n}{m}} \beta(F_{m,m}^{\Gamma}).\end{equation} On the other hand, the class $Q_2 = \mathrm{cl}_{\psi_2}(1)$ is equal to \begin{equation} (P_{\psi_2}^m(X,Y) , - P_{\psi_2}^m(X,Y)) \in (V_n)_z \oplus (V_n)_{\overline{z}}.\end{equation} By Theorem \ref{Theo: local p-adic height as Coleman integral}, we have \begin{equation}h(e_1,e_2)_{E,v} = \frac{1}{|\Gamma_{z}|}\mathrm{Tr}_{\mathbb{Q}_{p^2}/\mathbb{Q}_p}\left( \left(F_{\Psi_{Q_1}}(z) - F_{\Psi_{Q_1}}(\overline{z}), P_{\psi_2}^{m}(X,Y)\right)\right).\end{equation} This is equal to \begin{equation} \frac{(-1)^m 2^m D_{K_2}^{m/2}}{|\Gamma_z|}\cdot \frac{2^m D_{K_1}^{m/2}}{\binom{n}{m}|\Gamma_w|}\mathrm{Tr}_{\mathbb{Q}_{p^2}/\mathbb{Q}_p} \left(\left(\beta(F^{\Gamma}_{m,m})(z) - \beta(F^{\Gamma}_{m,m})(\overline{z}), \frac{(X-zY)^m(X-\overline{z}Y)^m}{(z-\overline{z})^m}\right)\right),\end{equation} which, by Proposition \ref{prop: g as Legendre} and Corollary \ref{coro: Green sum as period}, equals \begin{equation}\frac{(-1)^m2^nD^{m/2}}{\binom{n}{m}|\Gamma_z| \cdot |\Gamma_w|} \mathrm{Tr}_{\mathbb{Q}_{p^2}/\mathbb{Q}_p}\left(\mathcal{G}_{k/2}(z,w) \right) .\end{equation} The result follows by noting that $\mathcal{G}_{k/2}(z,w)$ already belongs to $\mathbb{Q}_p$.
\end{proof}

The Hecke operators $T_l$ of subsection \ref{Subsec: Hecke action on extensions} can be described explicitly as follows: recall that $\Gamma$ is the group of norm-one units of a $\mathbb{Z}[1/p]$-order $R$. Let $R_l$ denote the elements of $R$ of reduced norm $l$. There exists a finite set of elements $\{g_{l,i}\}_i\subset R_l$ such that \begin{equation}R_l = \bigsqcup_{i}\Gamma g_{l,i}.\end{equation} The operator $T_l$ is then the finite formal sum \begin{equation} T_l = \sum_{i}g_{l,i}.\end{equation} It follows for example that \begin{equation}\label{equation: Hecke action on psi} \Psi_{\Gamma}^{m,m}(z;w,\overline{w})\vert_k T_l = \sum_{i} \Psi_{\Gamma}^{m,m}(z;w,\overline{w})\vert_k g_{l,i} = \sum_{i}\Psi_{\Gamma}^{m,m}(z;g_{l,i}w,g_{l,i}\overline{w}).\end{equation}
Furthermore, for a divisor class $Q$ given by \begin{equation}(P_z(X,Y)) \in \bigoplus_{z\in D} (V_n)_{z},\end{equation} the Hecke operator $T_l$ acts by \begin{equation}Q^{T} = \left(\sum_{i}(P_{z}(X,Y)\vert g_{l,i})\right)_z \in \bigoplus_{i,z} (V_n)_{g_{l,i}z}.\end{equation}
Finally, we will write \begin{equation}T_l \cdot \mathcal{G}_{k/2}(z,w) = \sum_{i} \mathcal{G}_{k/2}(z,g_{l,i}w),\end{equation} and we extend the actions of Hecke operators above by linearity to any $T = \sum_{l\geq 1} a_lT_l.$
\begin{coro}\label{coro: relation height hecke operator green function}
    Let $T = \sum_{l\geq 1} a_l T_l$ be any Hecke operator, and let $e_1,e_2$ be as above. Then \begin{equation} h(e_1^T,e_2)_{E,v} =\frac{(-1)^m2^{n+1}D^{m/2}}{\binom{n}{m}|\Gamma_z| \cdot |\Gamma_w|}T\cdot\mathcal{G}_{k/2}(z,w). \end{equation}
\end{coro}
\begin{proof}
By Proposition \ref{proposition: Hecke action on local heights}, \begin{equation} h(e_1^T,e_2)_{E,v} = \frac{1}{|\Gamma_z|} \mathrm{Tr}_{\mathbb{Q}_{p^2}/\mathbb{Q}_p}\left( (F_{\Psi_{Q_1}}\vert T)(z) -  (F_{\Psi_{Q_1}}\vert T)(\overline{z}), P_{\psi_2}^m(X,Y) \right).\end{equation} By $\mathrm{GL}_2$-equivariance of Coleman integration and \eqref{equation: Hecke action on psi}, it follows that \begin{equation} F_{\Psi_{Q_1}}\vert T = F_{ \Psi_{Q_1}\vert T} = F_{\Psi_{ Q_1^T}},\end{equation} where the second equality follows from 
Lemma \ref{lemm: hecke action on Coleman Gross}. Therefore \begin{align} h(e_1^T, e_2)_{E,v} &= \frac{1}{|\Gamma_z|} \mathrm{Tr}_{\mathbb{Q}_{p^2}/\mathbb{Q}_p}\left( F_{\Psi_{Q_1^T} }(z) - F_{\Psi_{Q_1^T}}(\overline{z}), P_{\psi_2}^m(X,Y) \right) \\&= \frac{(-1)^m2^{n+1}D^{m/2}}{\binom{n}{m}|\Gamma_z| \cdot |\Gamma_w|}T\cdot\mathcal{G}_{k/2}(z,w),\end{align} where the second equality follows by the same computation as in the proof of Theorem \ref{theo: height pairings and green functions}.
\end{proof}

\section{A $p$-adic Gross--Kohnen--Zagier result}\label{Sec_GKZConjecture}

 In this section, we present a $p$-adic analogue of the Gross--Kohnen--Zagier theorem \cite{GrossKohnenZagier1987} of the log-rationality of sums of higher Green functions evaluated at Heegner points.
 Let $B/\mathbb{Q}$ be a definite quaternion algebra of discriminant $N^{-}$. Let $R$ be an Eichler $\mathbb{Z}[1/p]$-order of level $N^{+}$ in $B$, and let $\Gamma\subset R^{\times}$ be the subgroup of units of norm one. Fix an embedding of $B$ into $M_2(\mathbb{Q}_p)$. Let $z_0,w_0\in \mathcal{H}_p$ be CM points, i.e. points which are fixed by embeddings \begin{equation}\psi_1\in \mathrm{emb}(\mathcal{O}_{K_1}, R), \text{ and } \psi_{2}\in \mathrm{emb}(\mathcal{O}_{K_2},R),\end{equation} for $K_1,K_2$ imaginary quadratic fields of coprime discriminants satisfying the Heegner hypothesis and the local hypotheses of  Section \ref{Sec_Nekovarheight}.
 Let $k\geq 2$ be an even integer and let $\mathcal{G}_{k/2}$ denote the  higher $p$-adic Green function of Definition \ref{def: p-adic Green functions}, the $p$-adic analytic function given by 
\begin{equation}
    \mathcal{G}_{k/2}(z,w)=-2\sum_{\gamma\in \Gamma}Q_{k/2-1}^{(p)}\left(1-2\frac{(\gamma z-w)(\gamma\overline{z}-\overline{w})}{(\gamma z-\gamma\overline{z})(w-\overline{w})}\right)
\end{equation}
with $Q_{k/2-1}^{(p)}$ the $p$-adic Legendre function of the second kind of Definition \ref{def: p-adic Legendre function}. Let $\pi\in R$ be an element of reduced norm $p$ that normalizes $\Gamma$ in $R^{\times}.$
\begin{theo}[$p$-adic Gross--Kohnen--Zagier]
   For any non-zero linear combination of Hecke operators $T = \sum_{l\geq 0}a_lT_l$ which annihilates the space $M_{k}(\Gamma)$ of modular forms on $\mathcal{H}_p$ of weight $k$ and level $\Gamma$, there exists a rational number $\alpha_T\in \mathbb{Q}^\times$ such that 
    \begin{equation}
       \sum_{\sigma,\tau}\left(T\cdot\mathcal{G}_{k/2}({}^\sigma z_0,{}^\tau w_0)-T\cdot \mathcal{G}_{k/2}({}^\sigma z_0,\pi({}^\tau w_0))\right)=C(D_{K_1}D_{K_2})^{(k-2)/4}\log_p(\alpha_T),
    \end{equation}
    where  the sum runs over $\sigma\in \Gal(H_1/K_1),$ $\tau\in \Gal(H_2/K_2)$, and $C$ is a rational constant. 
\end{theo}
\begin{proof}

Let $T$ be a combination of Hecke operators annihilating $M_k(\Gamma)$. Then $T$ annihilates the Galois representation $V=H^1_{\mathrm{\Acute{e}t}}(X_M\otimes\Bar{\QQ}_p,\mathbb{L}_n(m+1))^G$. Let $H=H_1H_2$ and let $E=E_{\psi_1,\psi_2}$ be the Heegner biextension defined in Section \ref{sec: Heegner biextension}. By Section \ref{Subsec: Hecke action on extensions}, the transformed biextension $[E^T]$ reduces to an element
\begin{equation}\label{eq: kummer extension p-adic}
    [U]\in\mathrm{Ext}_{\underline{\mathrm{Rep}}_{G_H}}^1(\QQ_p,\QQ_p(1))=H^1(H,\QQ_p(1))\cong H^\times \hat{\otimes} \Qp 
\end{equation}
where the last isomorphism is the Kummer isomorphism \eqref{eq: Kummer isomorphism}. Let $\alpha\in H^\times \hat{\otimes} \Qp$ denote the class corresponding to $[U]$. With the local sign convention fixed in Section \ref{Sec_Nekovarheight}, the height identity is
\begin{equation}\label{eq: identity local heights}
    \sum_{v|p}h(e^T_1,e_2)_{E,v}=-\sum_{v|p}l_v(\alpha)=\sum_{v\nmid p}l_v(\alpha)=-\sum_{v\nmid p}\operatorname{ord}_v(E^T)\log_p(N_{H/\QQ}(v)),
\end{equation}
where the second equality follows from the global relation among the local characters. 
Now observe that by the compatibility with the Galois action on the places we have
\begin{equation}
    h(e_1^{\sigma},e_2^{\sigma})_{\sigma(E),\sigma(v)}=h(e_1,e_2)_{E,v}\quad \text{for all }\sigma\in \operatorname{Gal}(H/\QQ).
\end{equation}
Since the discriminants are coprime, we obtain $H_1\cap H_2=\QQ$ and the Galois group is given by the product of the two generalized dihedral groups associated with $H_1,H_2$. Recall that $p$ is inert in $K_1$ and $K_2$, and $p\mathcal{O}_{K_i}$ splits completely in $H_i$; hence there are $[H:\QQ]/2$ places above $p$. Fix a place $v$  and let $\gamma\in\Gal(H/\QQ)$ be an automorphism that does not fix the totally real quadratic subfield $F$. We further assume that $\gamma$ acts nontrivially on $K_2$, and hence trivially on $K_1$. From the orbit decomposition \eqref{eq: orbit decomposition} we then obtain
\begin{equation}
     \sum_{v|p}h(e^T_1,e_2)_{E,v}=\sum_{\sigma\in \Gal(H/K)}h((e^T_1)^{\sigma},e_2^{\sigma})_{\sigma(E),v}+\sum_{\sigma\in \Gal(H/K)}h((e^T_1)^{\sigma\gamma},e_2^{\sigma\gamma})_{\sigma\gamma(E),v}.
\end{equation}
It is important to recall that $\Gal(H_i/K_i)\times \mathcal{W}$ acts transitively on the set of Heegner cycles in $\mathrm{emb}(\mathcal{O}_{K_i},R)$ under the compatibility of the Galois action described in Section \ref{Subsec: Heegner points}. The action of $\gamma$ gives a twist by the Atkin--Lehner involution $\omega_p$ as explained in Remark \ref{rem: atkin-lehner and complex conjugation}.
By the explicit analytic description of Corollary \ref{coro: relation height hecke operator green function}, we can then rewrite the previous expression as
\begin{equation}\label{eq: higher green functions and sum over places}
    \sum_{v|p}h(e^T_1,e_2)_{E,v}=C_{k,K_1,K_2}\sum_{\sigma,\tau}\left(T\cdot\mathcal{G}_{k/2}({}^\sigma z_0,{}^\tau w_0)-T\cdot \mathcal{G}_{k/2}({}^\sigma z_0,\pi({}^\tau w_0))\right)
\end{equation}
with $C_{k,K_1,K_2}$ the constant appearing in Theorem \ref{theo: height pairings and green functions}
\begin{equation}
    C_{k,K_1,K_2}=\frac{(-1)^m2^{n+1}(D_{K_1}D_{K_2})^{m/2}}{\binom{n}{m}|\Gamma_{z_0}| \cdot |\Gamma_{w_0}|}
\end{equation}
and the usual notation $n=2m=k-2$.
Now observe that by Theorem \ref{Theo: intersection theory away from p 2} the local contribution away from $p$ is given by
\begin{equation}\label{eq: local intersection and local heights}
h(e_1,e_2)_{E,v}=-\log_p(N_{H/\QQ}(\pi_v))\left(\frac{4^m(D_{K_1}D_{K_2})^{m/2}}{{{2m}\choose{m}}}\sum_{x\in \underline{D_1}\cap \underline{D_2}}(-1)^{m}P_{m}\left(\frac{n_x}{\sqrt{D_{K_1}D_{K_2}}}\right)(\underline{D_1},\underline{D_2})_x-\beta_{v,T}\right).
\end{equation} Here $\beta_{v,T}\in \mathbb{Q}$ is the additional contribution at the primes where $X_{\Gamma}$ has a $v$-adic uniformization as described in Theorem \ref{Theo: intersection theory away from p 2}. 
Note that $P_m(-t) = (-1)^mP_m(t)$, and $n_x$ is rational. It follows that the expression \begin{equation}
    (D_{K_1}D_{K_2})^{m/2} P_m\left( \frac{n_x}{\sqrt{D_{K_1}D_{K_2}}}\right)
\end{equation}  is rational.
Equation \eqref{eq: identity local heights} concludes the proof, by equating the sum of the higher $p$-adic Green functions \eqref{eq: higher green functions and sum over places} and the local intersection numbers away from $p$ \eqref{eq: local intersection and local heights}.
\end{proof}
\begin{rema}
The motivic approach of Brown and Fonseca \cite{brown2025singlevaluedperiodsmeromorphicmodular} suggests a direct conjectural route to prove the log-algebraicity of higher Green functions. Recall that by \eqref{eq: kummer extension p-adic} and Theorem \ref{theo: height pairings and green functions} the value of the local height is given by 
\begin{equation}
    C_{k,K_1,K_2}T\cdot\mathcal{G}_{k/2}(z_0,w_0)=h({}^Te_1,e_2)_{E,v}=-\log_p([U])\in H^\times \hat{\otimes} \Qp 
\end{equation}
for $[U]\in H^1(H,\QQ_p(1)).$
If we assume that $T$ annihilates not only the $p$-adic realization but also the entire motive $\mathcal{M}_n$, we could deduce that $[U]$ descends from a Kummer motive  
\begin{equation}
[U]\in\mathrm{Ext}_{DM}^1(\QQ,\QQ(1))=H^1(H,\QQ(1))\cong H^\times\otimes \QQ.
\end{equation}
with $DM$ the triangulated category of motives.
\end{rema}

\appendix
\section{Legendre functions}\label{appendix: Legendre functions}
Recall that \begin{equation}\beta(F) = n!\sum_{i=0}^{n} \frac{F^{(i)}(z)}{i!}(X-zY)^iY^{n-i},\end{equation} and $\langle \cdot, \cdot \rangle $ is the pairing on $P_n$, which satisfies the identity \begin{equation} \langle (X-xY)^iY^{n-i} , P(X,Y) \rangle = (-1)^{n-i}\frac{i!}{n!}\frac{d^{n-i}}{dx^{n-i}}P(x,1).\end{equation} For $x\in \mathbb{C}_p$, define \begin{equation} F_x(z) = \frac{(-1)^{m}}{(m!)^2}(z - x)^{m}\log_{p}(z-x).\end{equation}
\begin{defi}
    Define the $p$-adic Legendre function of the second kind by \begin{equation}Q_{m}^{((p))}(x) = \frac{1}{2} \left\langle \beta(F_x)\vert_{z = -1} - \beta(F_x)\vert_{z=1}\; , \frac{(X^2-Y^2)^{m}}{2^{m}}\right\rangle. \end{equation}
\end{defi}

The complex Legendre function $Q_{m}(x)$ is given by \begin{equation} Q_{m}^{(\infty)}(x) = \frac{1}{2}\mathcal{P}_{m}(x)\log\left(\frac{x+1}{x-1}\right) + W_{m-1}(x),\end{equation} where $\mathcal{P}_{m}$ and $W_{m -1}$ are polynomials of degrees $m$ and $m-1$, respectively. The polynomials $\mathcal{P}_{m}$ are the Legendre polynomials; they are given by \begin{equation}\mathcal{P}_{m}(x) = \frac{1}{2^{m}m!}\frac{d^{m}}{dx^{m}}\left( (x^2-1)^{m}\right).\end{equation} The polynomials $W_{m-1}$ are uniquely determined by the fact that $Q_{m}(x)$ is a locally analytic function that vanishes to order $m+1$ as $x \to \infty$. That is, $W_{m -1}$ is precisely equal to the polynomial part of the expansion of $\frac{-1}{2}\mathcal{P}_{m}(x)\log\left( \frac{x+1}{x-1}\right)$ in a neighborhood of $\infty.$

\begin{prop}
    We have \begin{equation}Q_{m}^{(p)}(x) = \frac{1}{2}\mathcal{P}_{m}(x) \log_{p}\left(\frac{x+1}{x-1} \right) + W_{m-1}.\end{equation}
\end{prop}
\begin{proof}
Since \begin{equation}\frac{d^{n+1}}{dz^{n+1}}\left((z-x)^{m}\log_{p}(z-x)\right) =\frac{(-1)^{m}(m!)^2}{(z-x)^{m+1}},\end{equation}
it follows that  \begin{equation}\frac{d}{dz}(\beta(F_x)(z)) =  \frac{(X-zY)^{n}}{(z-x)^{m+1}}\;.\end{equation} Integrating both sides yields the following equality (modulo polynomials constant in $z$) \begin{align*}\beta(F_x)(z) = &(-1)^{m}\binom{n}{m}\log_{p}(z-x)(X-xY)^{m}Y^{m} \\+ &\sum_{\substack{0\leq i\leq n\\i\neq {m}}}(-1 )^i\binom{n}{i}\frac{(z-x)^{i-m }}{i-m}(X-xY)^{n-i}Y^i  \end{align*}
So we get the following expression:
\begin{align}2Q_{m}^{(p)}(x) = &\frac{1}{2^{m}m!}\frac{d^{m}}{dx^{m}}\left((x^2-1)^{m} \right)\log_{p}\left(\frac{x+1}{x-1} \right) \\ \label{actually poly}+ \sum_{\substack{0\leq i\leq n\\i\neq {m}}}&\frac{1}{2^{m}i!(i-m)}\left[(-1-x)^{i-m}-(1-x)^{i-m}\right]\frac{d^i}{dx^i}\left( (x^2-1)^{m}\right) .\end{align}

Note that \eqref{actually poly} is in fact a polynomial of degree at most $m - 1.$ Therefore, it remains to show that $Q_{m}^{(p)}(x)$ is a locally analytic function in $x$ that vanishes to order $m+1$ as $x$ tends to $\infty$. This holds because $\frac{(X-zY)^n}{(z-x)^{m+1}}$ vanishes to order $m+1$ as $x$ tends to $\infty$, as is argued below.

For $x$ close enough to $\infty,$ there exists an open neighborhood $U\subset \mathbb{C}_p$ containing $1$ and $-1$, on which \begin{equation} \frac{(X-zY)^n}{(z-x)^{m+1}}\end{equation} is analytic and can be written as \begin{equation}\frac{(X-zY)^n}{(z-x)^{m+1}} =\frac{1}{x^{m+1}}\left( \sum_{j=0}^{\infty} 
\binom{-(m+1)}{j}(-1)^{m+1-j}\frac{z^j}{x^j}\right)  \left( \sum_{i=0}^{n}(-1)^{i}\binom{n}{i}(X)^{n-i}(zY)^i\right)\end{equation}
\begin{equation} =\frac{1}{x^{m+1}}\sum_{j=0}^n \sum_{i=0}^\infty c_{i,j } z^iX^jY^{n-j},\end{equation} where the coefficients $c_{i,j}$ are bounded. By formally integrating this power series, we have  \begin{equation}\beta(F_x) = \frac{1}{x{^{m+1}}} \sum  \frac{c_{i,j}}{i+1}z^{i+1}X^jY^{n-j},\end{equation} up to a constant. It follows that $\beta(F_x)\vert_{z=1} - \beta(F_x)\vert_{z=-1}$ vanishes to order $m+1$ as $x\to \infty$, and therefore so does $Q_{m}^{(p)}(x)$.
\end{proof}


\bibliographystyle{alpha}
\bibliography{Review/bibliography}

\end{document}